\pdfoutput=1
\documentclass[11pt]{amsart}
\usepackage{txfonts}
\usepackage{amsmath,amsthm,amscd,amssymb,mathtools}
\usepackage{graphicx}
\usepackage[margin=1.15in,heightrounded]{geometry}
\usepackage[colorlinks=true,linkcolor=blue,citecolor=blue,urlcolor=blue,backref=page]{hyperref}
\renewcommand*{\backrefalt}[4]{%
  \ifcase #1 \or $\uparrow$\,#2\else $\uparrow$\,#2\fi}

\usepackage{tikz}
\usetikzlibrary{cd, calc, arrows}
\usepackage[shortlabels]{enumitem}
\usepackage{orcidlink}

\numberwithin{equation}{section}

\newtheorem{theorem}{Theorem}[section]
\newtheorem{corollary}[theorem]{Corollary}
\newtheorem{lemma}[theorem]{Lemma}
\newtheorem{proposition}[theorem]{Proposition}
\newtheorem{theoremx}{Theorem}

\theoremstyle{definition}
\newtheorem{example}[theorem]{Example}
\newtheorem{remark}[theorem]{Remark}

\newcommand{\Z}{\mathbb{Z}}
\newcommand{\R}{\mathbb{R}}
\newcommand{\C}{\mathbb{C}}
\newcommand{\F}{\mathbb{F}}
\newcommand{\Q}{\mathbb{Q}}
\newcommand{\T}{\mathbb{T}}
\renewcommand{\H}{\mathbb{H}}
\newcommand{\V}{\mathcal{V}}

\newcommand{\la}{\langle}
\newcommand{\ra}{\rangle}
\newcommand{\bmu}{\bar\mu}

\renewcommand{\Re}{\operatorname{Re}}
\renewcommand{\Im}{\operatorname{Im}}
\DeclareMathOperator{\lk}{lk}
\newcommand{\sgn}{\operatorname{sgn}}
\DeclareMathOperator{\GL}{GL}
\DeclareMathOperator{\SL}{SL}
\DeclareMathOperator{\PSL}{PSL}
\DeclareMathOperator{\rank}{rank}
\DeclareMathOperator{\Hom}{Hom}
\DeclareMathOperator{\Newt}{Newt}
\DeclareMathOperator{\Trop}{Trop}
\DeclareMathOperator{\vol}{vol}
\DeclareMathOperator{\gr}{gr}
\DeclareMathOperator{\orb}{orb}
\DeclareMathOperator{\HFL}{HFL}
\DeclareMathOperator{\SFH}{SFH}
\DeclareMathOperator{\rk}{rk}
\DeclareMathOperator{\pr}{pr}
\DeclareMathOperator{\tr}{tr}

\newcommand{\inj}{\hookrightarrow}

\title[Generalized Borromean rings]
{Generalized Borromean rings as real algebraic links,
and the geometry of their complements}

\author[Alexander~I.~Suciu]{Alexander~I.~Suciu\,\orcidlink{0000-0002-5060-7754}}
\address{Department of Mathematics, Northeastern University, Boston, MA 02115, USA}
\email{\href{mailto:a.suciu@northeastern.edu}{a.suciu@northeastern.edu}}
\urladdr{\href{https://suciu.sites.northeastern.edu}{suciu.sites.northeastern.edu}}

\date{December 24, 2026}

\subjclass[2020]{%
Primary 32S55, 
57K10; 
Secondary 14P25, 
20F36, 
55N25, 
57K14, 
57K32.} 

\keywords{Real algebraic link, Borromean rings, isolated singularity,
semiholomorphic polynomial, strong Milnor condition, homogeneous braid,
Milnor fibration, open book, Hopf plumbing, Alexander polynomial,
characteristic variety, Thurston norm, BNS invariant,
hyperbolic $3$-manifold, pseudo-Anosov monodromy.}

\begin{document}
\begin{abstract}
The generalized Borromean rings $L_n$, $n\ge1$, are three-component links in
$S^3$ with vanishing pairwise linking numbers and triple Milnor invariant
$n$; $L_1$ is the classical Borromean rings.  We show that each $L_n$ is a
real algebraic link: it is the link of an isolated singularity of a semiholomorphic 
polynomial, monic of degree three in the holomorphic variable, which
satisfies the strong Milnor condition, whereas no radially weighted
homogeneous polynomial of this kind realizes any $L_n$.  The construction 
rests on a homogeneous braid representative of $L_n$ and on two Wronskian 
criteria, which govern the isolation of the singularity and the strong Milnor condition.  
We also compute the Alexander polynomials and the characteristic varieties of the
link groups, which are not quasi-projective, and show that the Thurston and
Alexander norms coincide, with every top-dimensional face of the unit ball
fibered.  Finally, the link complements are hyperbolic, with pseudo-Anosov
monodromies acting quasi-unipotently on homology; their volumes increase to
that of a double cover of the Borromean complement, whereas the
$0$-surgeries on the $L_n$ are Seifert fibered.
\end{abstract}

\maketitle
\setcounter{tocdepth}{1}
\tableofcontents

\section{Introduction}
\label{sec:intro}

\subsection{Real algebraic links}
\label{subsec:intro-real}
Let $f\colon(\R^4,0)\to(\R^2,0)$ be a real polynomial map with an
\emph{isolated singularity} at the origin; that is, $0$ is isolated in the
critical set of $f$, the locus where $\rank Df<2$.  Like a complex plane curve
singularity, $f$ has a link, the \emph{link of the singularity}: the
intersection $L_f=f^{-1}(0)\cap S^3_\epsilon$ with a sufficiently small
sphere, a link in $S^3$ whose type is independent of $\epsilon$ and whose
complement fibers over the circle, by a theorem of Milnor
\cite[\S11, Thm.~11.2]{Milnor-68}; the fibration is obtained from a vector
field, and need not be $f/|f|$.  Links arising in this way are called
\emph{real algebraic} \cite{Milnor-68, Benedetti-Shiota-bumi98, Bode-jktr19},
and Benedetti and Shiota conjectured that, conversely, every fibered link is
real algebraic \cite[Conj.~1.6]{Benedetti-Shiota-bumi98}.

The links of complex plane curve singularities form the classical subclass.
They are iterated torus links, any two of their components have positive
linking number, and their monodromies are periodic, or reducible with periodic
pieces.  Real singularities produce a much wider class of links.  Perron showed
that the figure-eight knot, whose complement is hyperbolic, is real algebraic,
and asserted the same for the Borromean rings \cite{Perron-inv81}.  Rudolph
realized the figure-eight knot by a polynomial that is holomorphic in one
complex variable \cite[Ex.~4.5]{Rudolph-cmh87}; combined with Perron's method,
his example also yields the Borromean rings
(Remark~\ref{rem:perron-attribution}).  Such \emph{semiholomorphic}
polynomials $f(u,v,\bar v)$, holomorphic in $u$ and polynomial in $v$ and
$\bar v$, are a systematic source of examples: over each small circle
$|v|=\varrho$ the roots in $u$ trace a braid, and the aim is to make the link
of the singularity the closure of this braid \cite{Bode-Dennis-jktr19,
Bode-jktr19}.  In this way Bode proved the Benedetti--Shiota conjecture for
closures of $T$-homogeneous braids, a class that contains the closures of
homogeneous braids \cite{Bode-agt25}.  For a homogeneous $3$-braid his
polynomial has degree $5$ in $u$ (\S\ref{sec:framework}), and the
\emph{strong Milnor condition}, that $f/|f|$ itself fibers the complement of
the link in small spheres (\S\ref{subsec:strong-milnor}), is not addressed.

The purpose of this paper is to carry out such a realization explicitly, and
in full, for one family of hyperbolic links, the generalized Borromean rings:
to realize them by isolated singularities of semiholomorphic polynomials of
degree $3$ in $u$ that satisfy the strong Milnor condition, to isolate the
features of these polynomials that produce the links, and to determine the
invariants of the links and the geometry of their complements that bear on the
comparison with complex plane curve singularities.

\subsection{The generalized Borromean rings}
\label{subsec:intro-Ln}
\begin{figure}[ht]
\centering
\tikzset{braidpic/.style={x=0.6cm, y=0.56cm, line width=1.1pt, line join=round,
    baseline=(current bounding box.south)},
  halo/.style={preaction={draw=white, line width=5pt}},
  c1/.style={black}, c2/.style={black!45},
  c3/.style={black, line width=0.45pt, double=white, double distance=1.3pt}}
\def\sA#1#2#3#4{\draw[#3] (#1,1) to[out=0,in=180] ++(1,1);
  \draw[halo,#2] (#1,2) to[out=0,in=180] ++(1,-1); \draw[#4] (#1,0) -- ++(1,0);}
\def\sB#1#2#3#4{\draw[#3] (#1,1) to[out=0,in=180] ++(1,-1);
  \draw[halo,#4] (#1,0) to[out=0,in=180] ++(1,1); \draw[#2] (#1,2) -- ++(1,0);}
\begin{tikzpicture}[braidpic]
  \draw[c2] (6,2) arc[start angle=-90, end angle=90, x radius=0.50, y radius=0.55] -- ++(-6,0) arc[start angle=90, end angle=270, x radius=0.50, y radius=0.55];
  \draw[c3] (6,1) arc[start angle=-90, end angle=90, x radius=0.95, y radius=1.45] -- ++(-6,0) arc[start angle=90, end angle=270, x radius=0.95, y radius=1.45];
  \draw[c1] (6,0) arc[start angle=-90, end angle=90, x radius=1.40, y radius=2.35] -- ++(-6,0) arc[start angle=90, end angle=270, x radius=1.40, y radius=2.35];
  \sA{0}{c2}{c3}{c1}
  \sB{1}{c3}{c2}{c1}
  \sA{2}{c3}{c1}{c2}
  \sB{3}{c1}{c3}{c2}
  \sA{4}{c1}{c2}{c3}
  \sB{5}{c2}{c1}{c3}
  \node at (3.0,-2) {$L_1$};
\end{tikzpicture}
\hspace{0.5cm}
\begin{tikzpicture}[braidpic]
  \draw[c2] (10,2) arc[start angle=-90, end angle=90, x radius=0.50, y radius=0.55] -- ++(-10,0) arc[start angle=90, end angle=270, x radius=0.50, y radius=0.55];
  \draw[c3] (10,1) arc[start angle=-90, end angle=90, x radius=0.95, y radius=1.45] -- ++(-10,0) arc[start angle=90, end angle=270, x radius=0.95, y radius=1.45];
  \draw[c1] (10,0) arc[start angle=-90, end angle=90, x radius=1.40, y radius=2.35] -- ++(-10,0) arc[start angle=90, end angle=270, x radius=1.40, y radius=2.35];
  \sA{0}{c2}{c3}{c1}
  \sA{1}{c3}{c2}{c1}
  \sA{2}{c2}{c3}{c1}
  \sB{3}{c3}{c2}{c1}
  \sA{4}{c3}{c1}{c2}
  \sB{5}{c1}{c3}{c2}
  \sB{6}{c1}{c2}{c3}
  \sB{7}{c1}{c3}{c2}
  \sA{8}{c1}{c2}{c3}
  \sB{9}{c2}{c1}{c3}
  \node[below] at (1.5,-0.1) {$\underbrace{\hspace{1.6cm}}_{2n-1}$};
  \node[below] at (6.5,-0.1) {$\underbrace{\hspace{1.6cm}}_{2n-1}$};
  \node at (5.0,-2) {$L_2$};
\end{tikzpicture}
\caption{The links $L_1$, the Borromean rings, and $L_2$, as the closures of the
homogeneous braids $\gamma_1=(\sigma_1\sigma_2^{-1})^3$ and
$\gamma_2=\sigma_1^3\sigma_2^{-1}\sigma_1\sigma_2^{-3}\sigma_1\sigma_2^{-1}$, read
from left to right.  At every crossing, an outer strand passes over the middle
one, so the diagrams alternate.  For $L_n$, each of the two marked blocks has
$2n-1$ crossings.  The conjugate braids $\beta_1$ and $\beta_2$ are drawn in
\cite[Fig.~1]{Porter-Suciu-arx26}.}
\label{fig:closed-braids}
\end{figure}
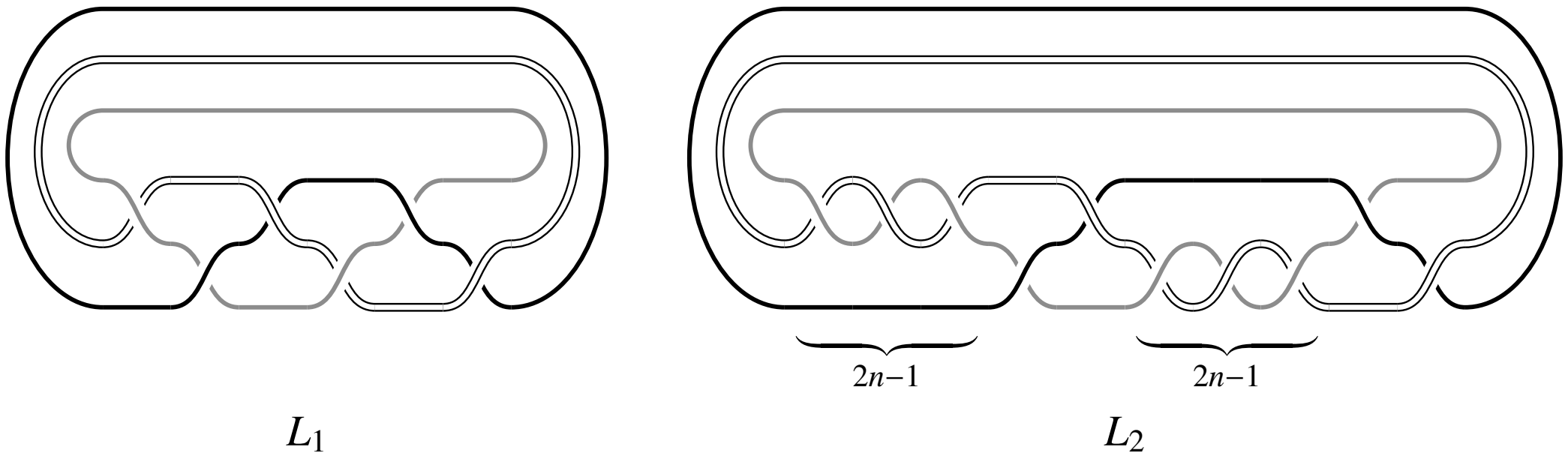

Write $B_3=\la\sigma_1,\sigma_2\mid
\sigma_1\sigma_2\sigma_1=\sigma_2\sigma_1\sigma_2\ra$ for the braid group
on three strands. We study the family of three-component links
\begin{equation}
\label{eq:Ln-def}
   L_n \coloneqq \widehat{\gamma_n},
   \qquad
   \gamma_n=\sigma_1^{\,2n-1}\,\sigma_2^{-1}\,\sigma_1\,
   \sigma_2^{-(2n-1)}\,\sigma_1\,\sigma_2^{-1}\ \in\ B_3
   \qquad(n\ge 1),
\end{equation}
the closures of an explicit family of \emph{homogeneous} $3$-braids
(every $\sigma_1$ positive, every $\sigma_2$ negative). All pairwise
linking numbers of $L_n$ vanish and the triple Milnor invariant is
$\bmu_{123}(L_n)=n$; the $L_n$ are Brunnian, and the triple invariant 
has no indeterminacy \cite{Habiro-Meilhan-ijm08, Cohen-Komendarczyk-Shonkwiler-pams15}. 
For $n=1$, $\gamma_1=(\sigma_1\sigma_2^{-1})^3$ and $L_1$ is the classical 
Borromean rings (see Figure~\ref{fig:closed-braids}).

The links $L_n$ were first considered by Porter \cite[Ex.~3, Fig.~3]{Porter-tams80},
where a diagram appears and the triple Milnor invariant is computed. They
reappear as a test family in the work of Porter and Suciu on integral
$1$-minimal models \cite{Porter-Suciu-agt26, Porter-Suciu-arx26}: drawn as
generalized Borromean rings in \cite{Porter-Suciu-agt26}, and realized as the
closures of the pure commutator braids $\beta_n=[\sigma_1^2,\sigma_2^{2n}]\in P_3$
in \cite{Porter-Suciu-arx26}. There the complements $M_n=S^3\setminus L_n$ have
isomorphic integral cohomology rings, yet are told apart by the surviving
triple Massey products --- the integer $n$ surfacing as a torsion group
$(\Z/n)^2$ that is invisible to the cohomology ring and to the rational
$1$-minimal model. The braids $\gamma_n$ and $\beta_n$ are conjugate
(Lemma~\ref{lem:homog}), so the two definitions agree.  The commutator
$\beta_n$ gives the Alexander polynomials, and a surgery description of the
complements; the homogeneous representative $\gamma_n$ is what makes the links
accessible from the singularity-theoretic side.

From that side, the $L_n$ are a natural test family.  Their pairwise linking
numbers vanish, which never happens for links of complex plane curve
singularities, and their complements, like that of Perron's figure-eight knot,
are hyperbolic (Theorem~\ref{thm:intro-geometry}); in both respects they lie
far from the complex world.

\subsection{Semiholomorphic realizations}
\label{subsec:intro-realizations}
Every $L_n$ is a real algebraic link, realized by polynomials of degree $3$
in $u$, the braid index of $L_n$.  By a \emph{semiholomorphic cubic} we mean a
semiholomorphic polynomial that is monic of degree $3$ in $u$.

\begin{theoremx}
\label{thm:intro-real}
For every $n\ge1$ the link $L_n$ is the link of an isolated singularity of a
semiholomorphic polynomial $f_n(u,v,\bar v)$, monic of degree $3$ in $u$ and
with rational coefficients, which satisfies the strong Milnor condition.  For
$n=1$ one may take
\[
   f_1=u^3-v\bar v\,u+\tfrac12\,v^3(u-1)-\tfrac12\,\bar v^3(u+1);
\]
for $n\ge2$ one may take $f_n$ of the form \eqref{eq:intro-F} below, with
$q=\tfrac B2\bigl(\cos\phi+\cos(4n-1)\phi\bigr)$ for a suitable rational $B>0$,
and with $r$ and $h$ of order at most $4n-1$, obtained from the zeros of
$q-\tfrac{2}{3\sqrt3}$ on the circle (Theorem~\ref{thm:Fn-all-n}).  For no $n$ is
$L_n$ the link of a radially weighted homogeneous semiholomorphic cubic.
\end{theoremx}

A semiholomorphic cubic 
with an isolated singularity whose link is the Borromean rings can be extracted 
from the work of Perron and Rudolph (Remark~\ref{rem:perron-attribution}); 
to our knowledge, $f_1$ is the first such polynomial shown to satisfy the strong 
Milnor condition.  The real-algebraicity of the links $L_n$ also follows from 
Bode's theorem, as $\gamma_n$ is homogeneous; 
Theorem~\ref{thm:intro-real} is independent of it, and adds the 
degree bound and the strong Milnor condition.  For $n=2$ we also give
an explicit polynomial (Example~\ref{ex:f2}).

One can write down explicit semiholomorphic cubics whose roots over the unit
circle trace a braid conjugate to $\gamma_n$ (Theorem~\ref{thm:braided}), but
they are regular at the origin, so they realize $L_n$ only as a braided link.
In view of the obstruction, the germs we construct consist of a weighted
homogeneous principal part, whose singularity is not isolated, and a resolving
term of higher weight.  For $n=1$, replacing the linear term $-u$ of the
braided cubic by $-v\bar v\,u$ yields $f_1$; for $n\ge2$ this substitution
fails, for a reason of weights (Remark~\ref{rem:f2sing}), and we develop the
underlying mechanism into a general criterion.

Let $k\ge1$ be odd, and let $q$, $r$, $h$ be real trigonometric polynomials
in $\phi=\arg v$, where $q$ and $r$ have only odd harmonics, of orders at most $3k$
and $2k+1$, and $h$ has only even harmonics, of order at most $3k+1$.
Extending them to real polynomials $Q$, $R$, $S$ in $(\Re v,\Im v)$,
homogeneous of degrees $3k$, $2k+1$, $3k+1$, we consider the 
semiholomorphic germ
\begin{equation}
\label{eq:intro-F}
   F=u^3-|v|^{2k}u-Q+i\,(Ru+S).
\end{equation}
The resolving term is $i(Ru+S)$; we call $(r,h)$ the \emph{resolver}.
On the circle $|v|=\varrho$, the substitution $u=\varrho^kU$ turns $F$ into
$\varrho^{3k}$ times the cubic
$U^3-U-q(\phi)+i\varrho\,\bigl(r(\phi)\,U+h(\phi)\bigr)$, a small perturbation
of a real cubic.  Two roots of the latter collide where
$q=\pm c$, the critical values of $U\mapsto U^3-U$, with $c=2/(3\sqrt3)$; 
over the arcs where $|q|>c$ they form a
complex conjugate pair, and the perturbation decides how this pair crosses.
The decisive quantities are two Wronskians of $Q_-=q-c$ and
$\psi_-=h-r/\sqrt3$:
\begin{equation}
\label{eq:intro-wronskians}
   c_-=(3k+1)\,Q_-'\psi_--3k\,Q_-\psi_-' ,
   \qquad
   W_-=Q_-'\psi_--Q_-\psi_-' .
\end{equation}

\begin{theoremx}
\label{thm:intro-wronskian}
Let $F$ be as in \eqref{eq:intro-F}, with $c_-$ and $W_-$ as in
\eqref{eq:intro-wronskians}.
\begin{enumerate}[label=\textup{(\roman*)}]
\item \label{b1}
If $c_-$ has no zero, then $F$ has an isolated singularity at the origin, and
its link is the closure of the homogeneous $3$-braid obtained by reading the
arcs of $\{q>c\}$ and of $\{q<-c\}$ in circular order, and writing
$\sigma_1^{\varepsilon}$ for each arc of the first kind and
$\sigma_2^{-\varepsilon}$ for each arc of the second, where
$\varepsilon=\sgn c_-$.  If $c_-$ has a simple zero, the singularity at the
origin is not isolated.
\item \label{b2}
If neither $c_-$ nor $W_-$ has a zero, then $F$ satisfies the strong Milnor
condition.  If $c_-$ has no zero and $W_-$ has a simple zero, then $F$ does
not satisfy the strong Milnor condition.
\end{enumerate}
\end{theoremx}

These are Theorems~\ref{thm:iso-homog} and~\ref{thm:dreg-Fk}; the strong
Milnor condition is obtained through $d$-regularity, a transversality property
that implies it by a theorem of Cisneros-Molina, Seade, and Snoussi
\cite{Cisneros-Seade-Snoussi-ijm10} (see Proposition~\ref{prop:dreg-implies-sm}).
To realize $\gamma_n$ we take for $q$ the polynomial
$\tfrac B2\bigl(\cos\phi+\cos(4n-1)\phi\bigr)$ of the braided cubics, 
whose arcs occur in the pattern of $\gamma_n$, and look for a
resolver $(r,h)$ that makes both Wronskians
positive; both conditions are linear in $(r,h)$.  For $n=1$ the function
$Q_-=\cos3\phi-c$ has all its zeros on the circle, $\psi_-$ is a multiple of
$Q_-'$, and the positivity of $W_-$ is Laguerre's inequality.  For $n\ge2$ we
apply the same inequality to the factor of $Q_-$ that carries its $4n+2$
zeros $z_i$ on the circle: the trigonometric polynomial
$\psi_0=\tfrac12Q_-\sum_i\cot\tfrac{\phi-z_i}{2}$, of order at most $4n-1$, has
positive Wronskian against $Q_-$, and $c_-$ is positive once $k$ is large
(Theorem~\ref{thm:Fn-all-n}).  If $q$ is chosen instead so that
the numbers $\cos z_i$ lie in $\sqrt3\,\Q$, then $q$, $r$, and $h$ can be made
rational; for $n=2$ this gives an explicit germ with $k=3$, the least value for
which $r$ can reach the harmonic $4n-1=7$ (Example~\ref{ex:f2}).

\subsection{The link groups}
\label{subsec:intro-invariants}
The homogeneity of $\gamma_n$ also makes the topology of $L_n$ accessible.  We
write $M_n=S^3\setminus L_n$ for the complement and $G_n=\pi_1(M_n)$ for the
link group, and identify $H^1(M_n;\R)$ with $\R^3$ through the basis dual to
the meridians.  We label the components by the strands of the pure braid
$\beta_n$, so that the block $\sigma_2^{2n}$ twists the second and the third
(Proposition~\ref{prop:mvalex}); in the labeling by the strings of $\gamma_n$,
used in \cite{Suciu-arx26d}, the first component becomes the third, and
$t_2t_3$ becomes $t_1t_2$.

\begin{theoremx}
\label{thm:intro-invariants}
Let $n\ge1$.
\begin{enumerate}[label=\textup{(\roman*)}]
\item \label{c1}
The link $L_n$ is fibered, with fiber $\Sigma_{2n-1,3}$ of genus $2n-1$ with
three boundary components.  The fiber is a plumbing of $2n$ positive and $2n$
negative Hopf bands, so the monodromy $h_n$ is a product of $2n$ right-handed
and $2n$ left-handed Dehn twists; the Milnor number of $L_n$ is $\mu=4n$, and
its enhanced Milnor number is $\lambda=2n$.
\item \label{c2}
The Alexander polynomial of $L_n$ is
\[
   \Delta_{L_n}(t_1,t_2,t_3)\doteq(t_1-1)(t_2-1)(t_3-1)
   \Bigl(\textstyle\sum_{k=0}^{n-1}(t_2t_3)^{k}\Bigr)^{2},
\]
and, as modules over $\Z[t^{\pm1}]$, with $t$ acting by $(h_n)_*$,
\[
   H_1(\Sigma_{2n-1,3};\Z)\cong
   \bigl(\Z[t^{\pm1}]\big/\bigl((t-1)^2s_n(t^2)\bigr)\bigr)^{2},
   \qquad s_n(t^2)=\frac{t^{2n}-1}{t^2-1}.
\]
In particular, $(h_n)_*$ is quasi-unipotent, with two Jordan blocks of size
$2$ for the eigenvalue $1$.
\item \label{c3}
The Thurston norm of $M_n$ equals the Alexander norm,
\[
   \|(\xi_1,\xi_2,\xi_3)\|_T=|\xi_1|+|\xi_2|+|\xi_3|+2(n-1)\,|\xi_2+\xi_3| ,
\]
and every top-dimensional face of its unit ball is fibered.  Hence the
Bieri--Neumann--Strebel invariant $\Sigma^1(G_n)$ is the complement in $S^2$
of the great circles $\{\xi_1=0\}$, $\{\xi_2=0\}$, $\{\xi_3=0\}$, and, for
$n\ge2$, $\{\xi_2+\xi_3=0\}$.
\item \label{c4}
The first characteristic variety of $G_n$ is
\[
   \V_1(G_n)=\{t_1=1\}\cup\{t_2=1\}\cup\{t_3=1\}\cup
   \bigcup_{\zeta^n=1,\ \zeta\ne1}\{t_2t_3=\zeta\}\ \subset(\C^*)^3,
\]
and $G_n$ is not the fundamental group of any smooth quasi-projective
variety.
\end{enumerate}
\end{theoremx}

Part~\ref{c1} follows from the homogeneity of $\gamma_n$, through a theorem of
Stallings \cite{Stallings-proc78}, and from the
decomposition of the fiber as a Murasugi sum (Corollary~\ref{cor:fibered}, 
Proposition~\ref{prop:monodromy}, and Corollary~\ref{cor:rudolph-splitting}).  
The enhanced Milnor number of Rudolph and 
Neumann--Rudolph \cite{Rudolph-cmh87,Neumann-Rudolph-top90} counts the
negative Hopf bands, so $\lambda=\mu/2$: like Perron's figure-eight knot, the
$L_n$ are balanced, whereas $\lambda=0$ for links of complex plane curve
singularities \cite[Ex.~4.2]{Rudolph-cmh87}.  Part~\ref{c2} comes from the
Gassner representation of the pure braid $\beta_n$, in which $n$ enters, up to
units, only through $s_n=\sum_{k<n}(t_2t_3)^k$ (Propositions~\ref{prop:mvalex}
and~\ref{prop:homol-monodromy}).  Part~\ref{c3} is
Theorem~\ref{thm:all-faces-fibered}, and its proof rests on link Floer
homology \cite{Ozsvath-Szabo-agt08,Ozsvath-Szabo-jams08}: since $L_n$ is
alternating, $\widehat{\HFL}(L_n)$ is thin, and every vertex of the Newton
polytope of $\Delta_{L_n}$ carries a coefficient $\pm1$; sutured Floer homology 
\cite{Juhasz-gt08,Friedl-Juhasz-Rasmussen-jtop11,Altman-Friedl-Juhasz-tams16} 
then shows that every top-dimensional face is fibered.  Part~\ref{c4} is
Propositions~\ref{prop:cvars} and~\ref{prop:notqp}.

The integer $n$ leaves a trace on each of these invariants.  For $n\ge2$ the
symmetry of the Borromean rings breaks: $\Delta_{L_n}$ is symmetric only under
$t_2\leftrightarrow t_3$, the Thurston norm ball acquires four more faces,
the great circle $\{\xi_2+\xi_3=0\}$ is removed from $\Sigma^1(G_n)$, and $\V_1(G_n)$
acquires the $n-1$ translated subtori $\{t_2t_3=\zeta\}$, also
components of $\V_2(G_n)$.  By the Jordan blocks in~\ref{c2}, $G_n$ is
not $1$-formal (Remark~\ref{rem:nonformal}).

In the companion paper \cite{Suciu-arx26d} we show that, since the pairwise
linking numbers of $L_n$ vanish, no $G_n$ is the fundamental group of the
complement of an affine Hurwitz curve (a surface in $\C^2$ that imitates a
plane algebraic curve with respect to a pencil of lines), whereas every
$G_n\times\Z$ is such a group, for an explicit curve of degree $16$ that is
not isotopic to an algebraic curve \cite[Prop.~3.4 and Thm.~B]{Suciu-arx26d}.

\subsection{Geometry of the complements}
\label{subsec:intro-geometry}
Since $M_n$ fibers over the circle with monodromy $h_n$, it is hyperbolic if
and only if $h_n$ is pseudo-Anosov, by Thurston's hyperbolization theorem for
fibered $3$-manifolds \cite{Thurston-fibered}.  Part~\ref{c2} of Theorem~\ref{thm:intro-invariants} 
gives no hint of this: the homological monodromy is quasi-unipotent, so its spectral
radius is $1$, and the dilatation of $h_n$, if it exceeds $1$, is invisible on
the homology of the fiber.  Already for the Borromean rings,
$((h_1)_*-I)^2=0$.
Let $V_{\mathrm{oct}}$ be the volume of the regular ideal
octahedron.

\begin{theoremx}
\label{thm:intro-geometry}
Let $n\ge1$.
\begin{enumerate}[label=\textup{(\roman*)}]
\item \label{e1}
The complement $M_n$ is hyperbolic, and the monodromy $h_n$ is pseudo-Anosov.
\item \label{e2}
There is a hyperbolic $3$-manifold $N$ with five cusps, independent of $n$,
such that $M_n$ is obtained from $N$ by Dehn filling two of its cusps.  Let $D\to M_1$ be
the double cover classified by the homomorphism $\pi_1(M_1)\to\Z/2$ that
sends the meridian of one component of $L_1$ to $1$ and the meridians of the
other two to $0$; equivalently, $D$ is the complement of the preimage of $L_1$
under the $2$-fold cover of $S^3$ branched along that component.  Then $N$ is
homeomorphic to $D$, an arithmetic manifold built from four regular ideal
octahedra, so $\vol(N)=4V_{\mathrm{oct}}=2\vol(M_1)$.  The sequence
$\vol(M_n)$ is strictly increasing, and
\[
   \vol(M_n)=4V_{\mathrm{oct}}-\frac{4\pi^2}{4n^2+1}+O(n^{-4}).
\]
\item \label{e3}
The manifold $M_n^0$ obtained by $0$-surgery on the three components of $L_n$
is the Seifert fibered space $\mathrm{SFS}\bigl(T^2;(n,1),(n,-1)\bigr)$, with
geometry $\H^2\times\R$ for $n\ge2$, and $M_1^0\cong T^3$.  The $M_n^0$ are
pairwise non-homeomorphic integral homology $3$-tori, and they are formal.
\end{enumerate}
\end{theoremx}

Part~\ref{e1} follows from Menasco's theorem \cite[Cor.~2]{Menasco-top84}, as the
closed braid diagram of $\gamma_n$ is reduced, prime, and alternating
(Proposition~\ref{prop:menasco}).  The manifold $N$ of~\ref{e2} is the
complement of a trivial link of three components and of two crossing circles,
one around each of the blocks $\sigma_2^{\pm2n}$ of $\beta_n$; twisting along
the crossing disks produces every $M_n$ (Proposition~\ref{prop:dehnfill}).  We
identify $N$ with $D$ through a half-turn symmetry of this link
(Theorem~\ref{thm:N-is-D} and Figure~\ref{fig:necklace}).  So the two cusps
that are filled are copies of a cusp of $M_1$, whose shape we read off a
decomposition of $M_1$ into eight right-angled polyhedra
(Lemma~\ref{lem:bor-cusp}).  This gives the normalized length
$\sqrt{(4n^2+1)/2}$ of the filling slopes, and the Neumann--Zagier asymptotics
in~\ref{e2} \cite{Neumann-Zagier-top85} (Corollary~\ref{cor:parent-geometry}).
To compare the volumes, we cut $M_n$ along two thrice-punctured spheres.  By a
theorem of Adams \cite{Adams-tams85}, $\vol(M_n)$ is twice the volume of the
complement of a two-bridge link, which is the Whitehead link for $n=1$; and we
use the angle structures of Gu\'eritaud and Futer \cite{Gueritaud-gt06} to show
that the latter volume increases with $n$ (Proposition~\ref{prop:volumes}).

Part~\ref{e3} inverts the picture of~\ref{e1}: capping the three boundary
circles of the fiber turns $h_n$ into a periodic mapping class, of order $2n$
for $n\ge2$, and the $M_n^0$ are Dehn fillings of the product
$\Sigma_{1,2}\times S^1$ (Lemma~\ref{lem:W} and
Theorem~\ref{thm:zero-surgery}).  The integer $n$ survives as
$\gr_2(\pi_1M_n^0)\cong(\Z/n)^3$, governed by the triple cup product of
$M_n^0$, which equals $\bar\mu_{123}(L_n)=n$ up to sign; in the complements
$M_n$ the same invariant appears instead as a nonvanishing triple Massey
product.

\section{Background on real algebraic links}
\label{sec:framework}

The Benedetti--Shiota conjecture (\S\ref{subsec:intro-real}) is known for
several classes of fibered links, including closures of
$T$-homogeneous braids (Theorem~\ref{thm:bode}).  By contrast, Akbulut and
King showed that \emph{every} link in $S^3$ is the link of a \emph{weakly}
isolated singularity of a real polynomial map, one that need only be isolated
among the critical points on the zero set \cite[Thm.~0.2]{Akbulut-King-cmh81},
\cite[Rem.~1.5(4)]{Benedetti-Shiota-bumi98}; the substance of real
algebraicity is the isolation of the singularity, which forces fiberedness.

\subsection{Perron's classical realization}
The case of the Borromean rings goes back to Perron \cite{Perron-inv81}.

\begin{remark}
\label{rem:perron-attribution}
Perron's paper treats in detail only the \emph{figure-eight} case: for an
explicit map $F(x,y,z,t)$, it proves that $F\bigl(x,y,z^2-t^2,2zt\bigr)$ has
an isolated singularity whose link is the figure-eight knot.  For the Borromean
rings, a brief remark in the introduction \emph{asserts} that they are the link
of $F\bigl(x,y,\allowbreak\Re(z+\nobreak it)^3,\allowbreak
\Im(z+\nobreak it)^3\bigr)$.
The assertion is sound: Perron's Lemme~2 \textup{(}the $n$th-power
substitution $(z,t)\mapsto(\Re(z+\nobreak it)^n,\allowbreak\Im(z+\nobreak it)^n)$
preserves isolated singularities once $F(x,y,0,0)$ has one\textup{)}, Corollaire~4,
and Lemme~5 \textup{(}the link is the preimage of that of $F$ in the $n$-fold cyclic
cover of $S^3$ branched along ${\{z=t=0\}}$, the Borromean rings for $n=3$\textup{)}
apply verbatim to the same $F$.  This polynomial is not semiholomorphic.

Rudolph's paper \cite{Rudolph-cmh87}, sometimes cited for the Borromean rings,
does not treat them, but it contains a semiholomorphic counterpart of Perron's
example: the cubic $R(z,w)=w^3-3|z|^2(1+z-\bar z)\,w-2(z+\bar z)$ has an
isolated critical point at the origin with unknotted link, and $R(z^2,w)$ has
an isolated singularity whose link is the figure-eight knot
\cite[Ex.~4.5]{Rudolph-cmh87}.  As $R(0,w)=w^3$, Perron's Lemme~2 and
Corollaire~4 also apply to $R$, with the substitution $z\mapsto z^3$: the
semiholomorphic cubic
\[
   R(z^3,w)=w^3-3|z|^6\bigl(1+z^3-\bar z^3\bigr)\,w-2\bigl(z^3+\bar z^3\bigr)
\]
has an isolated singularity at the origin, and its link is the closure of the
cube of the root braid of $R$ over a small circle $|z|=\varepsilon$.  That
braid is conjugate to $\sigma_1^{-1}\sigma_2$, in the convention of
\S\ref{subsec:reading}, and hence to $\sigma_1\sigma_2^{-1}$ (conjugate by
$\Delta=\sigma_1\sigma_2\sigma_1$, then permute cyclically); so the
link is $L_1$.  What the germ $f_1$ of \S\ref{sec:f1sing} adds is the strong Milnor
condition, and a mechanism that extends to every $L_n$ (\S\ref{sec:Fn}).
\end{remark}

\subsection{Semiholomorphic realizations}
Following Bode--Dennis and Bode \cite{Bode-Dennis-jktr19, Bode-jktr19, Bode-agt25},
call a polynomial $f\colon\C^2\to\C$, $f=f(u,v,\bar v)$,
\emph{semiholomorphic} if it is holomorphic in $u$ (no $\bar u$) and
polynomial in $v,\bar v$; Rudolph calls such functions \emph{half-complex}
\cite[Rem.~4.6]{Rudolph-cmh87}.

\begin{theorem}[{Bode \cite[Thm.~1.2, Cor.~1.3]{Bode-agt25}}]
\label{thm:bode}
Closures of $T$-homogeneous braids --- in particular, closures of
homogeneous braids --- are real algebraic, and the realizing polynomial can be
taken to be \emph{semiholomorphic}.
\end{theorem}

Bode's proof is constructive.  It starts from a radially weighted homogeneous
semiholomorphic polynomial whose zero set is the cone over a closed singular
braid, so that its singularity is not isolated, and adds a higher-order term
found by trigonometric interpolation \cite[\S\S4--5]{Bode-agt25}.  For a
homogeneous braid on $s$ strands the resulting polynomial has $u$-degree
$2s-1$ \cite[\S7]{Bode-agt25}.  The strong Milnor condition is not addressed
there; for the polynomials of \cite{Bode-jktr19} it is verified through
$d$-regularity \cite[\S7]{Bode-jktr19}.

\section{Homogeneous braid representatives and the Alexander polynomials}
\label{sec:homog}

A braid word is \emph{homogeneous} (Stallings \cite[p.~57]{Stallings-proc78}, Cromwell
\cite[p.~536]{Cromwell-jlms89}) if every generator $\sigma_i$ occurs, and always
with the same sign. The Porter--Suciu presentation
$\beta_n=[\sigma_1^2,\sigma_2^{2n}]$ is not homogeneous, but a single
$n$-independent conjugation repairs that.

\begin{lemma}
\label{lem:homog}
For every $n\ge 1$ the braid $\gamma_n$ of \eqref{eq:Ln-def} is homogeneous ---
$2n+1$ positive $\sigma_1$'s and $2n+1$ negative $\sigma_2$'s --- and is
conjugate to $\beta_n=[\sigma_1^2,\sigma_2^{2n}]$ by the $n$-independent
element $w=\sigma_2\sigma_1^{-1}$, that is, $\gamma_n=w\,\beta_n\,w^{-1}$.
Hence $\widehat{\gamma_n}=\widehat{\beta_n}=L_n$, so \eqref{eq:Ln-def} agrees
with the family of \cite{Porter-Suciu-arx26}.
\end{lemma}

\begin{proof}
Homogeneity is read off the word. Write $a=\sigma_1$, $b=\sigma_2$. Since
$b^{-1}ab=aba^{-1}$, we have $\gamma_n=a^{2n}ba^{-1}\cdot b^{-2n}ab^{-1}$,
while $ba^{-1}\beta_n\,ab^{-1}=bab^{2n}a^{-2}\cdot b^{-2n}ab^{-1}$. The two
agree because $bab^{m}=a^{m}ba$ for every integer $m$: this holds for $m=0$,
and $aba=bab$ gives the passage from $m$ to $m\pm1$. Conjugate braids
have isotopic closures.
\end{proof}

\begin{corollary}
\label{cor:fibered}
Every $L_n$ is a fibered link whose fiber $\Sigma_{2n-1,3}$ has first Betti
number $4n$, i.e., genus $2n-1$.
\end{corollary}

\begin{proof}
Fiberedness is Stallings' theorem \cite[Thm.~2]{Stallings-proc78} applied to the
homogeneous braid $\gamma_n$. Seifert's algorithm on the closed
$3$-braid diagram of $\gamma_n$ gives $3$ disks and $4n+2$ bands, so
the fiber has $\chi=3-(4n+2)=-(4n-1)$ and $b_1=4n$; with three boundary
circles this is genus $2n-1$.
\end{proof}

Both Alexander polynomials of $L_n$ come from the Gassner representation of
the pure braid $\beta_n$.

\begin{proposition}
\label{prop:mvalex}
With meridional variables $t_1,t_2,t_3$ on the three components of
$L_n$, labeled so that the $\sigma_2^{2n}$-block twists strands $2$ and
$3$,
\begin{equation}
\label{eq:mvalex}
   \Delta_{L_n}(t_1,t_2,t_3) \doteq
   (t_1-1)(t_2-1)(t_3-1)\,
   \Bigl(\textstyle\sum_{k=0}^{n-1}(t_2t_3)^{k}\Bigr)^{2}
   \qquad(n\ge 1),
\end{equation}
where $\doteq$ denotes equality up to a unit $\pm t_1^{a}t_2^{b}t_3^{c}$.  The
one-variable Alexander polynomial is
\begin{equation}
\label{eq:alex1}
   \Delta_{L_n}(t)\doteq(t-1)^4\Bigl(\frac{t^{2n}-1}{t^2-1}\Bigr)^{2},
\end{equation}
monic of degree $4n$.
\end{proposition}

\begin{proof}
By Lemma~\ref{lem:homog}, $L_n$ is the closure of the \emph{pure} braid
$\beta_n=[\sigma_1^2,\sigma_2^{2n}]\in P_3$.  Let $\Gamma\colon P_3\to \GL_3\bigl(\Z[t_1^{\pm1},t_2^{\pm1},t_3^{\pm1}]\bigr)$
be the (unreduced) Gassner representation, the abelianized Fox Jacobian of the
Artin action on the free group $F_3=\langle x_1,x_2,x_3\rangle$, with
$x_i\mapsto t_i$; for the left action of $B_3$ on $F_3$, it is an
anti-homomorphism.  On the generators, $\Gamma_{12}\coloneqq
\Gamma(\sigma_1^2)=I_3+M$ and $\Gamma_{23}\coloneqq\Gamma(\sigma_2^2)=I_3+N$,
where $M$ and $N$ have rank one:
\[
   M=\begin{pmatrix}t_1\\-1\\0\end{pmatrix}
     \begin{pmatrix}t_2-1&1-t_1&0\end{pmatrix},
   \qquad
   N=\begin{pmatrix}0\\t_2\\-1\end{pmatrix}
     \begin{pmatrix}0&t_3-1&1-t_2\end{pmatrix}.
\]
In particular $N^2=(t_2t_3-1)N$, so the binomial theorem gives
$\Gamma_{23}^{\,n}=I_3+s_nN$, where $s_n\coloneqq\sum_{k=0}^{n-1}(t_2t_3)^{k}$.
The presentation of $\pi_1(S^3\setminus L_n)$ furnished by the closed braid has
Alexander matrix $A=\Gamma(\beta_n)-I_3$, where
$\Gamma(\beta_n)=\Gamma_{23}^{-n}\Gamma_{12}^{-1}\Gamma_{23}^{\,n}\Gamma_{12}$.
Hence
\begin{equation}
\label{eq:Afactor}
   A=\Gamma_{23}^{-n}\Gamma_{12}^{-1}
     \bigl(\Gamma_{23}^{\,n}\Gamma_{12}-\Gamma_{12}\Gamma_{23}^{\,n}\bigr)
    =s_n\,\Gamma_{23}^{-n}\Gamma_{12}^{-1}\,(NM-MN),
\end{equation}
and $n$ enters only through the scalar $s_n$ and an invertible factor.
Multiplying out,
\begin{equation}
\label{eq:NM}
   NM-MN=
   \begin{pmatrix}0&t_1\\ t_2&-1\\ -1&0\end{pmatrix}
   \begin{pmatrix}1-t_3&0\\ 0&t_2(t_1-1)\end{pmatrix}
   \begin{pmatrix}t_2-1&1-t_1&0\\ 0&t_3-1&1-t_2\end{pmatrix}.
\end{equation}
The $2\times2$ minors of the first factor are the units $-t_1t_2$, $t_1$, and
$-1$, and those of the last factor are $\pm(t_2-1)(t_i-1)$, for $i=1,2,3$.  So,
by the Cauchy--Binet formula, the first elementary ideal of
$\pi_1(S^3\setminus L_n)$, generated by the $2\times2$ minors of $A$, is
\begin{equation}
\label{eq:E1}
   E_1=s_n^{\,2}\,(t_1-1)(t_2-1)(t_3-1)\cdot(t_1-1,\,t_2-1,\,t_3-1).
\end{equation}
Its greatest common divisor is $\Delta_{L_n}$, which proves
\eqref{eq:mvalex}.  Under the substitution $t_1=t_2=t_3=t$, indicated by a bar,
the matrix $A$ becomes
\begin{equation}
\label{eq:Abar}
   \bar A=(t-1)^2s_n(t^2)\;\overline{\Gamma_{23}^{-n}\Gamma_{12}^{-1}}
   \begin{pmatrix}0&t\\ t&-1\\ -1&0\end{pmatrix}
   \begin{pmatrix}-1&0\\ 0&t\end{pmatrix}
   \begin{pmatrix}1&-1&0\\ 0&1&-1\end{pmatrix},
   \qquad s_n(t^2)=\frac{t^{2n}-1}{t^2-1},
\end{equation}
where the $2\times2$ minors of the last three factors are all units.  So the
$2\times2$ minors of $\bar A$ generate the ideal
$\bigl((t-1)^4s_n(t^2)^2\bigr)$, which proves \eqref{eq:alex1}.
\end{proof}

The closed braid diagram of $\gamma_n$ (see
Figure~\ref{fig:closed-braids}) has a further property, used in
\S\ref{sec:norms} and \S\ref{subsec:hyperbolic}.

\begin{lemma}
\label{lem:alternating}
For every $n\ge 1$ the standard closed braid diagram $D_n=\widehat{\gamma_n}$
of the homogeneous braid $\gamma_n$ of \eqref{eq:Ln-def} is a connected,
reduced, prime, \emph{alternating} diagram of $L_n$, with $4n+2$ crossings.
\end{lemma}

\begin{proof}
\emph{Alternating.} At a $\sigma_1$ the strand in position~$1$ passes over the
strand in position~$2$, and at a $\sigma_2^{-1}$ the strand in position~$3$
passes over the strand in position~$2$.  Along any component, crossings at
position~$2$, where it passes under, alternate with crossings at position~$1$
or~$3$, where it passes over, since only $\sigma_1$ acts on $\{1,2\}$ and only
$\sigma_2$ on $\{2,3\}$.  The permutation of $\gamma_n$ is trivial, so each
component closes up after an even number of crossings, and $D_n$ is
alternating.

\emph{Connected, reduced, and prime.} The diagram $D_n$ lies in an annulus
around the braid axis, with three concentric tracks.  Color black the region
$P$ inside the first track and the $2n+1$ regions between the second and third
tracks, separated by the $\sigma_2$-crossings; this is a checkerboard coloring.
In the Tait graph $\mathcal T_n$ of the black regions, a $\sigma_2$-crossing
joins the two black regions on either side of it, and a $\sigma_1$-crossing
joins $P$ to the black region at its level.  If $Q$ is the black region at the
level of the block $\sigma_1^{2n-1}$, and $R$, $S$ those at the levels of the
two single $\sigma_1$'s, then $\mathcal T_n$ consists of $2n-1$ parallel edges
between $P$ and $Q$, a path of $2n-1$ edges from $R$ to $S$, and the four
edges $QR,PR,PS,SQ$.  It is connected and loopless, and it has no cut vertex:
deleting $P$ or $Q$ leaves the path joined to the other through $R$ and $S$,
and deleting any other vertex leaves $P$ and $Q$ joined by the parallel
edges, with every remaining vertex attached to them along the path.  As a
crossing is nugatory exactly when its edge is a loop or a bridge, and the
$2$-connected graph $\mathcal T_n$ has neither, $D_n$ is connected and
reduced; and a $2$-connected Tait graph gives a diagram that is prime in
Menasco's sense \cite[Thm.~1(b)]{Menasco-top84}.
\end{proof}

\section{Norms, the BNS invariant, and characteristic varieties}
\label{sec:invariants}

\subsection{The Alexander norm, the Thurston norm, and the BNS invariant}
\label{sec:norms}

Identify $H^1(M_n;\R)\cong\R^3$ through the meridional basis, writing a class
as $\phi=(\xi_1,\xi_2,\xi_3)$.  The multivariable Alexander polynomial
determines a seminorm on this space, the Alexander norm of McMullen
\cite{McMullen-ens02}; we compare it with the Thurston norm
\cite{Thurston-mams86}, and read off the Bieri--Neumann--Strebel invariant
\cite{Bieri-Neumann-Strebel-inv87}.

\begin{proposition}
\label{prop:newton-zonotope}
The Newton polytope $\Newt(\Delta_{L_n})$ is the zonotope
\[
   \Newt(\Delta_{L_n}) = [0,e_1]+[0,e_2]+[0,e_3]+2\,[0,(0,n-1,n-1)],
\]
the Minkowski sum of the three unit segments and the segment
$[0,(0,n-1,n-1)]$ taken with multiplicity two (the square $s_n^2$).  It is a
hexagonal prism for $n\ge2$ and the unit cube for $n=1$, with $12$,
resp.\ $8$, vertices.  Every vertex of $\Newt(\Delta_{L_n})$ occurs in
$\Delta_{L_n}$ with coefficient $\pm1$.
\end{proposition}

\begin{proof}
The Newton polytope of a product is the Minkowski sum of the Newton polytopes
of its factors.  In $\Delta_{L_n}=(t_1-1)(t_2-1)(t_3-1)s_n^2$, each factor
$t_i-1$ contributes the segment $[0,e_i]$, and each of the two factors
$s_n=\sum_{k=0}^{n-1}(t_2t_3)^k$, whose support consists of the collinear
points $k(0,1,1)$ with $0\le k\le n-1$, contributes the segment
$[0,(0,n-1,n-1)]$.  This is the displayed zonotope; its
vertex count is $2^3=8$ for $n=1$ (the cube) and $12$ for $n\ge2$ (a hexagonal
prism, the extra segment being non-parallel to the cube edges).  Each vertex
of a Minkowski sum of polytopes is uniquely a sum of vertices of the
summands, so the corresponding coefficient of $\Delta_{L_n}$ is the product
of the extreme coefficients of the factors, each equal to $\pm1$.
\end{proof}

The McMullen \emph{Alexander norm} $\|\phi\|_A$ is the width of
$\Newt(\Delta_{L_n})$ in the direction $\phi$.  Width is additive under
Minkowski sums; the three unit segments contribute $|\xi_1|+|\xi_2|+|\xi_3|$,
and the doubled segment contributes $2(n-1)|\xi_2+\xi_3|$, so
\begin{equation}
\label{eq:anorm}
   \|\phi\|_A=|\xi_1|+|\xi_2|+|\xi_3|+2(n-1)\,|\xi_2+\xi_3|.
\end{equation}
For $n=1$ this is the $\ell^1$-norm, whose unit ball is the octahedron
\cite[\S7, Ex.~3]{McMullen-ens02}, with one
face in each octant.  For $n\ge2$ the unit ball is the bipyramid with apexes
$(\pm1,0,0)$ over the hexagon in the $(\xi_2,\xi_3)$-plane with vertices
$\pm(0,\frac1{2n-1},0)$, $\pm(0,0,\frac1{2n-1})$, and $\pm(0,\frac12,-\frac12)$.
Its $12$ faces are dual to the $12$ vertices of the prism, and correspond
one-to-one to the chambers cut out by the great circles $\{\xi_1=0\}$,
$\{\xi_2=0\}$, $\{\xi_3=0\}$, and $\{\xi_2+\xi_3=0\}$.  Since $b_1(M_n)=3\ge2$,
McMullen's inequality \cite[Thm.~1.1]{McMullen-ens02} gives
$\|\phi\|_A\le\|\phi\|_T$ for all $\phi$, where $\|\cdot\|_T$ is the Thurston norm.  
At the class $\phi_0=(1,1,1)$ of the fibration of Corollary~\ref{cor:fibered} both 
sides equal $4n-1=|\chi(\Sigma_{2n-1,3})|$.

\begin{theorem}
\label{thm:all-faces-fibered}
For every $n\ge1$, the Alexander and Thurston norms of $M_n$ coincide,
and every top-dimensional face of their unit ball is fibered.  Hence the
Bieri--Neumann--Strebel invariant of $G_n$ is
\[
   \Sigma^1(G_n)=S^2\setminus
   \bigl(\{\xi_1=0\}\cup\{\xi_2=0\}\cup\{\xi_3=0\}\cup\{\xi_2+\xi_3=0\}\bigr)\qquad(n\ge2),
\]
the great circle $\{\xi_2+\xi_3=0\}$ being dropped for $n=1$.
\end{theorem}

\begin{proof}
By Lemma~\ref{lem:alternating}, $L_n$ has a connected alternating diagram, so
it is non-split \cite[Thm.~1(a)]{Menasco-top84}; in particular, it has no trivial 
components in the sense of \cite{Ozsvath-Szabo-jams08}.  We use link Floer
homology $\widehat{\HFL}$, with coefficients in $\F_2$
\cite{Ozsvath-Szabo-agt08,Ozsvath-Szabo-jams08}.

\vspace*{1pt}
\emph{Norms.}  For a link with a connected alternating projection, the dual
Thurston polytope is the Newton polytope of the multivariable Alexander
polynomial, scaled by $2$ \cite[Cor.~1.3]{Ozsvath-Szabo-jams08}.
As the Alexander norm is the width of $\Newt(\Delta_{L_n})$
\cite[(7.1)]{McMullen-ens02}, this gives $\|\cdot\|_A=\|\cdot\|_T$ 
and the shape of the norm ball.

\vspace*{1pt}
\emph{Fiberedness.}  As $L_n$ has a connected alternating projection,
$\widehat{\HFL}(L_n)$ is \emph{thin} \cite[Thm.~1.3]{Ozsvath-Szabo-agt08}, and, by
\cite[Thm.~1.2]{Ozsvath-Szabo-jams08},
\[
   \rk\widehat{\HFL}(L_n,s)=\bigl|\,[t^s]\,\Delta^{\mathrm{HFL}}_{L_n}\bigr|,
\]
the absolute value of the coefficient of $t^s$ in
$\Delta^{\mathrm{HFL}}_{L_n}=\prod_i(t_i^{1/2}-t_i^{-1/2})\Delta_{L_n}$.  By
\cite[Thm.~1.1]{Ozsvath-Szabo-jams08}, twice the link Floer homology polytope
is the sum of the dual Thurston polytope and the cube $[-1,1]^3$.  As each
top-dimensional face $F$ of the Thurston ball lies in a coordinate orthant,
it corresponds to a single vertex of the link Floer homology polytope.
By Proposition~\ref{prop:newton-zonotope}, and as each factor
$t_i^{1/2}-t_i^{-1/2}$ has extreme coefficients $\pm1$, every vertex of
$\Newt(\Delta^{\mathrm{HFL}}_{L_n})$ carries coefficient $\pm1$, so
$\rk\widehat{\HFL}(L_n,s)=1$ at every vertex $s$ of the link Floer homology
polytope.  Rank one is necessary for fiberedness
\cite[Prop.~1.4]{Ozsvath-Szabo-jams08}, and here it is also sufficient, as
sutured Floer homology detects the fibered classes of link exteriors
\cite[Thm.~5.1, Prop.~5.2]{Altman-Friedl-Juhasz-tams16}.  As our rank count is
over $\F_2$, we give the argument in the case at hand.  Let $F$ be a top face, 
and $h$ a primitive class in the open cone
over $F$, so that $h(\mu_i)\ne0$ for all $i$.  Decompose the balanced sutured
manifold $S^3(L_n)$, the exterior with two meridional sutures on each
boundary torus, along a Thurston norm-minimizing surface $R$ dual to $h$, 
chosen without closed components and transverse to the sutures
\cite[\S5]{Altman-Friedl-Juhasz-tams16}.  As
$L_n$ is non-split and $R$ is norm-minimizing, the result $(M',\gamma')$ is
taut.  Its sutured Floer homology over $\F_2$ is the sum of
$\SFH(S^3(L_n),s;\F_2)\cong\widehat{\HFL}(L_n,s)$ over the outer
$\mathrm{Spin}^c$ structures $s$ of $R$ \cite[Thm.~1.3 and proof of
Thm.~8.4]{Juhasz-gt08}, and the only such $s$ in the support is the vertex 
of the polytope extremal in the direction of $h$.  So this homology has
rank one, and its Euler characteristic, the torsion of $(M',\gamma')$, is a
single monomial \cite[Thm.~1.1]{Friedl-Juhasz-Rasmussen-jtop11}.  Hence
$H_1(M',R_-(\gamma'))=0$ \cite[Prop.~1.5]{Friedl-Juhasz-Rasmussen-jtop11}.  
As $\chi(M',R_-(\gamma'))=0$, and $H_0$ and $H_3$ of this pair vanish,
$H_2(M',R_-(\gamma'))$ is a torsion group.  So Lefschetz duality gives
$H_1(M',R_+(\gamma'))\cong H^2(M',R_-(\gamma'))=0$, and then
$H_2(M',R_-(\gamma'))\cong H^1(M',R_+(\gamma'))=0$.  
Thus $(M',\gamma')$ is a homology product; in particular $H_2(M')=0$, so
$(M',\gamma')$ is a product \cite[Thm.~4]{Juhasz-gt10}: $R$ is the fiber of a
fibration in the class $h$, and $F$ is fibered.  So all $12$
\textup{(}resp.\ $8$\textup{)} top faces are fibered.

Finally, the fibered classes are the open cones over the fibered faces,
namely the twelve \textup{(}resp.\ eight\textup{)} open chambers cut out by
the four \textup{(}resp.\ three\textup{)} great circles; as a primitive class $\phi$
is fibered if and only if $\pm[\phi]\in\Sigma^1$
\cite[Thm.~E]{Bieri-Neumann-Strebel-inv87}, this gives the stated value of
$\Sigma^1(G_n)$.
\end{proof}

\subsection{Characteristic varieties and quasi-projectivity}
\label{sec:cvars}

The proof of Proposition~\ref{prop:mvalex} determines not only the Alexander
polynomial, but all the \emph{characteristic varieties}
\[
   \V_k(G_n)=\{\rho\in\T_n\mid
      \dim_\C H_1(G_n;\C_\rho)\ge k\},
   \qquad
   \T_n \coloneqq \Hom(G_n,\C^*)=(\C^*)^3,
\]
where $G_n=\pi_1(M_n)$, and $\C_\rho$ is the rank-one local system attached to
$\rho=(t_1,t_2,t_3)$. The meridional
presentation underlying Proposition~\ref{prop:mvalex} has three generators
and three relations (one redundant), with twisted chain complex
$\C^3\xrightarrow{\,A(\rho)\,}\C^3\xrightarrow{\,(t_i-1)\,}\C$; hence, for
$\rho\ne\mathbf 1$,
\begin{equation}
\label{eq:b1rank}
   \dim_\C H_1(G_n;\C_\rho)=2-\rank A(\rho),
   \qquad A=\Gamma(\beta_n)-I_3 .
\end{equation}

By \eqref{eq:Afactor} and \eqref{eq:NM}, whose first factor has a left
inverse, the entries of $A$ generate the ideal
\begin{equation}
\label{eq:Aentries}
   s_n\cdot\bigl((t_1-1)(t_2-1),\ (t_1-1)(t_3-1),\ (t_2-1)(t_3-1)\bigr) .
\end{equation}
Write $\zeta_n=e^{2\pi i/n}$ and,
for a root of unity $\zeta$, set $S_\zeta=\{t_2t_3=\zeta\}\subset\T_n$
(a torsion-translated $2$-subtorus, the translate of $\{t_2t_3=1\}$ by the
torsion character $(1,\zeta,1)$).

\begin{proposition}
\label{prop:cvars}
For every $n\ge 1$ the characteristic varieties of $G_n$ are
\[
\begin{aligned}
   \V_1(G_n)&=\{t_1{=}1\}\cup\{t_2{=}1\}\cup\{t_3{=}1\}
        \cup\textstyle\bigcup_{j=1}^{n-1}S_{\zeta_n^{\,j}},\\[2pt]
   \V_2(G_n)&=\{t_1{=}t_2{=}1\}\cup\{t_1{=}t_3{=}1\}\cup\{t_2{=}t_3{=}1\}
        \cup\textstyle\bigcup_{j=1}^{n-1}S_{\zeta_n^{\,j}},\\[2pt]
   \V_3(G_n)&=\{\mathbf 1\},
\end{aligned}
\]
and $\V_k(G_n)=\emptyset$ for $k\ge 4$. For $n=1$ the translated tori
are absent and $\V_1$ is the union of the three coordinate subtori.
In particular, every component of every $\V_k(G_n)$ is a
torsion-translated subtorus; and, for $n\ge2$, the translated tori $S_\zeta$
lie in $\V_2$, which therefore has codimension-one components.
\end{proposition}

\begin{proof}
For $\rho\ne\mathbf 1$ we use \eqref{eq:b1rank}.  By \eqref{eq:E1}, the rank of
$A(\rho)$ is less than $2$ if and only if $\Delta_{L_n}(\rho)=0$, that is, if
and only if $\rho$ lies on one of the coordinate subtori or on one of the tori
$S_\zeta$ with $\zeta^n=1\ne\zeta$, where $s_n$ vanishes.  By
\eqref{eq:Aentries}, $A(\rho)=0$ if and only if $\rho$ lies on one of these
tori $S_\zeta$, or at least two of the coordinates of $\rho$ are equal to $1$.
This gives $\V_1(G_n)$ and $\V_2(G_n)$, and $\dim_\C H_1(G_n;\C_\rho)\le2$ for all
$\rho\ne\mathbf 1$; at $\rho=\mathbf 1$ this dimension is $b_1(M_n)=3$.
\end{proof}

For $n\ge2$ these varieties cannot be read off from the multiplicities of the
factors of $\Delta_{L_n}$: the bound
$\dim_\C H_1(G_n;\C_\rho)\le\sum_j m_j\,\nu_\rho(f_j)$ of
\cite[Thm.~C]{Dimca-Papadima-Suciu-imrn08}, where
$\Delta_{L_n}\doteq\prod_j f_j^{m_j}$ is the factorization into irreducible
factors over $\C$ and $\nu_\rho$ denotes the order of vanishing at $\rho$, gives at
least $1+2=3$ on the curves $\{t_i=1\}\cap S_\zeta$, where the actual value is $2$.
So the recipe of \cite[Cor.~6.5]{Dimca-Papadima-Suciu-imrn08}, which applies to
the complex-algebraic Seifert links of
\cite[\S7]{Dimca-Papadima-Suciu-imrn08}, applies to $G_n$ only for $n=1$.

\begin{proposition}
\label{prop:notqp}
For every $n\ge 1$, the group $G_n$ is not the fundamental group of any
smooth, connected, quasi-projective complex variety.
\end{proposition}

\begin{proof}
The quickest argument is geometric.  By \cite[Thm.~1.2]{Friedl-Suciu-jlms14}, if $Y$ is
a compact, orientable $3$-manifold with empty or toroidal boundary and
$\pi_1(Y)$ is quasi-projective, then every prime component of $Y$ is a graph
manifold; but $M_n$ is hyperbolic (Proposition~\ref{prop:menasco}), hence
prime and not a graph manifold.  The characteristic varieties detect the
obstruction as well, though Arapura's structure theorem \cite[Thm.~V.1.6]{Arapura-jag97}
does not: by Proposition~\ref{prop:cvars}, every component of $\V_1(G_n)$ is a
torsion-translated subtorus, as that theorem requires.  But the components
$\{t_2=1\}$ and $\{t_3=1\}$ have distinct directions, and they meet in the
positive-dimensional subtorus $\{t_2=t_3=1\}$, which the relative-position
theorem \cite[Thm.~A]{Dimca-Papadima-Suciu-imrn08} rules out.
\end{proof}

\begin{remark}
\label{rem:bns-bounds}
Proposition~\ref{prop:cvars} places Theorem~\ref{thm:all-faces-fibered} against
the upper bounds for $\Sigma^1$ in terms of jump loci.  The exponential tangent
cone bound \cite[Thm.~1.1 and Lemma~4.2]{Papadima-Suciu-plms10} sees only 
the components of $\V_1(G_n)$ through the identity, the coordinate subtori, and 
so misses the wall $\{\xi_2+\xi_3=0\}$ for $n\ge2$.  The tropical bound
\cite[Cor.~7.2]{Suciu-mathann21} confines $\Sigma^1(G_n)$ to the complement 
of $\Trop\V_1(G_n)$, up to a sign that is immaterial here, as
$\Sigma^1(G_n)=-\Sigma^1(G_n)$ \cite[Cor.~F]{Bieri-Neumann-Strebel-inv87}; 
since $\zeta$ is a nonzero constant,
the tropicalization of $S_\zeta=V(t_2t_3-\zeta)$ is the plane
$\{\xi_2+\xi_3=0\}$, so this bound is attained.
\end{remark}

\section{Explicit braided realizations}
\label{sec:braided}

One can realize the link type $L_n$ directly by explicit semiholomorphic cubics.
Given a loop of monic cubics in $u$ whose coefficients are trigonometric
polynomials in $\phi$, the substitutions $e^{im\phi}\mapsto v^m$ and
$e^{-im\phi}\mapsto\bar v^{\,m}$ yield a semiholomorphic polynomial $f(u,v,\bar v)$;
over the circle $v=e^{i\phi}$ its roots in $u$, if distinct, trace a $3$-braid.
We place the barycenter of the roots at $0$, so that the cubics are depressed.

\begin{remark}
\label{rem:braided-vs-sing}
The polynomials of this section realize $L_n$ only as a \emph{braided link}:
the closure, with axis $\{v=0\}$, of the braid traced by the $u$-roots over
$|v|=1$.  They are regular at the origin:
$f_n^{\mathrm{br}}(u,0,0)=u^3-u$, and over a small circle $|v|=\varrho$ the
three roots stay close to $-1,0,1$ and trace the trivial braid.  The
isolated-singularity realizations of Theorem~\ref{thm:intro-real} are
different functions.
\end{remark}

\subsection{Reading the root braid}
\label{subsec:reading}
Put $c\coloneqq2/(3\sqrt3)$, the absolute value of the critical values of
$U\mapsto U^3-U$.  For real trigonometric polynomials $q,r,h$ and a real
parameter $s$, consider the depressed cubic
\begin{equation}
\label{eq:Ps}
  P_s(U,\phi)=U^3-U-q(\phi)+i s\bigl(r(\phi)\,U+h(\phi)\bigr),
\end{equation}
and put $Q_\pm\coloneqq q\pm c$ and $\psi_\pm\coloneqq h\pm r/\sqrt3$.  
For $s=0$ the cubic $P_0(\,\cdot\,,\phi)$ has three distinct real roots where
$|q(\phi)|<c$; where $q(\phi)>c$ it has one real root and a pair of complex
conjugate roots to the left of it, and where $q(\phi)<-c$ a real root and a
conjugate pair to the right of it.  We call the components of $\{q>c\}$ the
\emph{$L$-arcs} and those of $\{q<-c\}$ the \emph{$R$-arcs} of $q$.  At an
endpoint of an $L$-arc, $P_0$ has the double root $-1/\sqrt3$, and the
perturbation $is(rU+h)$ takes there the value $is\psi_-$; at an endpoint of
an $R$-arc, the double root is $1/\sqrt3$ and the value is $is\psi_+$.

Throughout, a crossing of two strands of a geometric braid in $\C$, projected
to $\R$, is positive when the strand with larger imaginary part passes from
right to left; with this convention the roots of $u^3=v$, $|v|=1$, trace a
positive braid.

\begin{lemma}
\label{lem:braid-reading}
Suppose that the zeros of $Q_+$ and of $Q_-$ are simple, that $\psi_-\ne0$
at the zeros of $Q_-$, and that $\psi_+\ne0$ at the zeros of $Q_+$.  Then
there is $s_0>0$ such that for $0<s\le s_0$ the roots of
$P_s(\,\cdot\,,\phi)$ are distinct for all $\phi$, and the braid they trace
as $\phi$ runs from $0$ to $2\pi$ is, up to conjugation, the product over the
arcs of $q$, taken in circular order, of the factors
\[
  \sigma_1^{e(I)}\ \text{for an $L$-arc } I,\qquad
  \sigma_2^{-e(J)}\ \text{for an $R$-arc } J,
\]
where $e(I)=\tfrac12\bigl(\sgn\psi_-(\text{entry})-\sgn\psi_-(\text{exit})\bigr)$
and $e(J)=\tfrac12\bigl(\sgn\psi_+(\text{entry})-\sgn\psi_+(\text{exit})\bigr)$,
the signs being taken at the endpoints of the arc.  Moreover,
$s\,\partial_sU=O(s^{1/2})$ along the roots $U$, uniformly in $\phi$.
\end{lemma}

\begin{proof}
Near an endpoint $\phi_0$ of an $L$-arc write $U=-1/\sqrt3+w$.  Since
$U^3-U=c-\sqrt3\,w^2+w^3$, the equation $P_s=0$ reads
\[
  \sqrt3\,w^2=-Q_-+is\,\psi_-+w^3+is\,r\,w .
\]
As $\psi_-(\phi_0)\ne0$, for small $s$ and those $\phi$ near $\phi_0$ with
$|Q_-(\phi)|\le s^{3/4}$, the two roots near $-1/\sqrt3$ satisfy
$w=O(s^{3/8})$ and $w^2=(-Q_-+is\psi_-)/\sqrt3+O(s^{9/8})$, so
$|w|^2\ge s|\psi_-|/(2\sqrt3)$ and $\Im(w^2)$ has the sign of $\psi_-$.  The
two roots therefore stay distinct and lie in opposite open quadrants: the
one with larger imaginary part lies to the right exactly when $\psi_->0$, and
their real parts do not coincide.  At an endpoint of an $R$-arc, with
$U=1/\sqrt3+w$, one finds $\sqrt3\,w^2=Q_+-is\psi_++O(|w|^3+s|w|)$, and the
root with larger imaginary part lies to the left exactly when $\psi_+>0$.

Where $|Q_\pm|\ge s^{3/4}$, the roots of $P_0$ are distinct, at mutual
distance at least a constant times $s^{3/8}$, while the perturbation moves
them by $O(s^{5/8})$; so those of $P_s$ have the same configuration.
Where $|q|<c$ the three roots are close to three distinct real numbers, so no
crossings occur.  On an $L$-arc, where $|Q_-|\ge s^{3/4}$, the pair has nearly
equal real parts and imaginary parts close to $\pm y(\phi)$, where $y$ is at
least a constant times $s^{3/8}$, more than the displacement $O(s^{5/8})$ due
to the perturbation, while the third root lies at distance more than $\sqrt3$
to the right.  So only the pair crosses, the strand with larger imaginary part
is the same throughout the arc, and successive crossings of the pair have
alternating signs.  The net contribution of the arc is therefore determined
by the sides on which the upper strand enters and leaves it, which are given
by the signs of $\psi_-$ at the endpoints: it is $\sigma_1^{e(I)}$.  The
$R$-arcs are treated in the same way, the crossings now involving the second
and third strands, and an upper strand passing from left to right giving a
negative crossing.

Finally, $\partial_sU=-i(rU+h)/\partial_UP_s$.  At the two roots near an
endpoint, $\partial_UP_s=\mp2\sqrt3\,w+O(|w|^2+s)$, where
$|w|\ge\mathrm{const}\cdot s^{1/2}$ if $|Q_\mp|\le s^{3/4}$ and
$|w|\ge\mathrm{const}\cdot s^{3/8}$ otherwise; so
$|\partial_UP_s|\ge\mathrm{const}\cdot s^{1/2}$ there.  At the third root,
and away from the endpoints, $|\partial_UP_s|$ is bounded below.  Hence
$s\,\partial_sU=O(s^{1/2})$.
\end{proof}

\subsection{A uniform braided family}
\label{subsec:uniform-braided}
For $n\ge1$ put $K=4n-1$.  Let $q_1=\cos3\phi$, and for $n\ge2$ and $B>0$ let
$q_n=\tfrac B2(\cos\phi+\cos K\phi)$.  The arcs of $q_1$ alternate; for $n\ge2$ we
have the following.

\begin{lemma}
\label{lem:qn-pattern}
Let $n\ge2$ and $B>0$, and put $x\coloneqq1-2c/B$.  If
\begin{equation}
\label{eq:qn-window}
  \sin\tfrac{\pi}{2K}\;<\;x\;<\;\sin\tfrac{3\pi}{2K},
\end{equation}
then $q_n$ has the arc pattern of $\gamma_n$.  Precisely, the zeros of
$q_n\mp c$ are simple; there are $2n+1$ $L$-arcs, one around each point
$\phi_j=2\pi j/K$ with $|j|\le n$, contained in $|\phi-\phi_j|<\pi/K$; the
$R$-arcs are their antipodes; and the arcs occur in the circular order
$L^{2n-1}RLR^{2n-1}LR$.
\end{lemma}

\begin{proof}
Put $f(\phi)=\cos\phi+\cos K\phi$; then $q_n>c$ if and only if $f>1-x$, where
$0<x<1$.

\emph{Components.}  As $f$ has order $K$, it has at most $2K$ zeros on the
circle, counted with multiplicity; so $\{f>0\}$ has at most $K$ components.  On
the other hand, $f(\phi_j)=1+\cos\phi_j>0$ for all $j$, while
$f(\phi_j+\tfrac{\pi}K)=\cos(\phi_j+\tfrac{\pi}K)-1<0$.  So each component of
$\{f>0\}$ contains exactly one of the $K$ points $\phi_j$, and lies in
$|\phi-\phi_j|<\pi/K$.  Moreover, $f=2\cos2n\phi\,\cos(2n-1)\phi$, and
$(\log|\cos m\phi|)''=-m^2/\cos^2m\phi$; so $\log f$ is strictly concave on each
component.  Hence $\{q_n>c\}$ meets each component in an open interval, 
or not at all, and $q_n'\ne0$ at the endpoints of these intervals.

\emph{Arcs.}  If $|j|\le n$, then
$\cos\phi_j\ge\cos\phi_n=-\sin\tfrac{\pi}{2K}>-x$, so $f(\phi_j)>1-x$.  If
$(2n+1)\tfrac{\pi}K\le|\phi|\le\pi$, then
$f\le1+\cos\phi\le1-\sin\tfrac{3\pi}{2K}<1-x$.  So $\{q_n>c\}$ consists of $2n+1$
arcs, one around each $\phi_j$ with $|j|\le n$, and the zeros of $q_n-c$ are
simple.  Since $K$ is odd, $q_n(\phi+\pi)=-q_n(\phi)$; so $\{q_n<-c\}$ consists of
the antipodal arcs, and the zeros of $q_n+c$ are simple as well.

\emph{Order.}  The arcs are disjoint, so their circular order is that of the
points $\phi_j$ and $\phi_j+\pi$, $|j|\le n$.  In units of $\pi/K$ modulo $2K$,
the $L$-arcs sit at the even positions $-2n,\dots,2n$, and the $R$-arcs at the
odd positions $2n-1,\dots,6n-1$.  Reading from position $-2n+2$, one meets $2n-1$
consecutive $L$-arcs, $R$ at $2n-1$ and $L$ at $2n$, then $2n-1$ consecutive
$R$-arcs, and finally $L$ at $6n-2\equiv-2n$ and $R$ at $6n-1$: this is the word
$L^{2n-1}RLR^{2n-1}LR$.
\end{proof}

\begin{theorem}
\label{thm:braided}
Let $Q_1=\tfrac12(v^3+\bar v^3)$, and for $n\ge2$ let
$Q_n=\tfrac B4\bigl(v+\bar v+v^K+\bar v^{\,K}\bigr)$, with $B$ as in
Lemma~\ref{lem:qn-pattern}.  Then, for every $n\ge1$ and every 
sufficiently small $A>0$, the roots in $u$ of the semiholomorphic cubic
\begin{equation}
\label{eq:fbr}
  f_n^{\mathrm{br}}(u,v,\bar v)=u^3-u+\tfrac A2\bigl(v^K-\bar v^{\,K}\bigr)u
  -Q_n(v,\bar v)
\end{equation}
are distinct over every point of the circle $|v|=1$, and trace a braid
conjugate to $\gamma_n$.  Thus $f_n^{\mathrm{br}}$ realizes $L_n$ as a braided
link.
\end{theorem}

\begin{proof}
On $v=e^{i\phi}$ the polynomial $f_n^{\mathrm{br}}$ is the cubic $P_s$ of
\eqref{eq:Ps} with $s=A$, $q=q_n$, $r=\sin K\phi$, and $h=0$; so
$\psi_\mp=\mp(1/\sqrt3)\sin K\phi$, and we read the braid with
Lemma~\ref{lem:braid-reading}.  By Lemma~\ref{lem:qn-pattern} for $n\ge2$, and
clearly for $n=1$, the zeros of $q_n\mp c$ are simple, each $L$-arc contains a
multiple $\phi_j$ of $2\pi/K$ and lies in $|\phi-\phi_j|<\pi/K$, and the $R$-arcs
are the antipodes of the $L$-arcs.  So $\sin K\phi$ is negative at the entry of
each $L$-arc $I$ and positive at its exit, that is, $e(I)=1$; and, as
$\sin K(\phi+\pi)=-\sin K\phi$, also $e(J)=1$ for every $R$-arc $J$.  The arcs
occur in the circular order $L^{2n-1}RLR^{2n-1}LR$, so the braid is
$\sigma_1^{2n-1}\sigma_2^{-1}\sigma_1\sigma_2^{-(2n-1)}
\sigma_1\sigma_2^{-1}=\gamma_n$, up to conjugation.
\end{proof}

\section{Isolated-singularity realizations}
\label{sec:Fn}

The braided cubics of \S\ref{sec:braided} fix the link type but are regular at
the origin (Remark~\ref{rem:braided-vs-sing}).  This section constructs
semiholomorphic cubics with an isolated singularity at $\mathbf 0$ whose link
is $L_n$, and which satisfy the strong Milnor condition.  After the obstruction
to weighted homogeneity (Theorem~\ref{thm:no-whom}), we introduce a class
$\mathcal F_k$ of germs, for which isolation and the strong Milnor
condition are governed by two Wronskians (Theorems~\ref{thm:iso-homog}
and~\ref{thm:dreg-Fk}), and construct members of these classes with link
$L_n$ (Proposition~\ref{prop:f1sing}, Theorem~\ref{thm:Fn-all-n}, and
Example~\ref{ex:f2}).

Throughout, $\varpi\colon B_3\to\SL_2(\Z)$ denotes the representation
\[
  \varpi(\sigma_1)=\begin{pmatrix}1&1\\0&1\end{pmatrix},\qquad
  \varpi(\sigma_2)=\begin{pmatrix}1&0\\-1&1\end{pmatrix},
\]
under which $\varpi(\Delta^2)=-I$ for the Garside element $\Delta$.  The
constant $c=2/(3\sqrt3)$ and the notation $P_s$, $Q_\pm$, $\psi_\pm$ of
\S\ref{subsec:reading} remain in force.

\subsection{No weighted homogeneous realization}

We start with the critical points of semiholomorphic maps.

\begin{lemma}
\label{lem:critcrit}
Let $f$ be semiholomorphic, and write $f_u$, $f_v$, $f_{\bar v}$ for its
partial derivatives with respect to $u$, $v$, $\bar v$.  A point $(u,v)$ is a
critical point of $f\colon\R^4\to\R^2$ \textup(i.e., $\rank_\R Df<2$\textup)
if and only if
\[
  f_u=0
  \qquad\text{and}\qquad
  |f_v|=|f_{\bar v}|.
\]
\end{lemma}

\begin{proof}
The rank of $Df$ is less than $2$ exactly when a nontrivial real combination
$a\,d(\Re f)+b\,d(\Im f)$ vanishes.  With $\lambda=a-ib$ this combination is
$\Re(\lambda\,df)=\frac12(\lambda\,df+\bar\lambda\,d\bar f)$, so
$\rank_\R Df<2$ exactly when $\lambda\,df+\bar\lambda\,d\bar f=0$ for some
$\lambda\in\C$ of modulus one.  Since $f$
is holomorphic in $u$, $df=f_u\,du+f_v\,dv+f_{\bar v}\,d\bar v$ has no
$d\bar u$-term, so the $d\bar u$-coefficient of
$\lambda\,df+\bar\lambda\,d\bar f$ is $\bar\lambda\,\overline{f_u}$;
its vanishing forces $f_u=0$. The $dv$-coefficient is then
$\lambda f_v+\bar\lambda\,\overline{f_{\bar v}}$, and a unit $\lambda$
solving $\lambda f_v+\bar\lambda\,\overline{f_{\bar v}}=0$ exists if and
only if $|f_v|=|f_{\bar v}|$ (when $f_v\neq0$ this reads
$\lambda^2=-\overline{f_{\bar v}}/f_v$, solvable for $|\lambda|=1$ iff the
right side has modulus $1$; the case $f_v=0$ forces $f_{\bar v}=0$). The
$d\bar v$-coefficient is the conjugate of the $dv$-coefficient and gives
no further condition.
\end{proof}

\begin{theorem}
\label{thm:no-whom}
Let $f=u^3+a_1u^2+a_2u+a_3$ with $a_j\in\C[v,\bar v]$, and suppose that
$f$ is radially weighted homogeneous of type $(w,1)$ for some rational
$w>0$, that is, $f(t^wu,tv)=t^{3w}f(u,v)$ for all real $t>0$. If the
three roots of $f(\,\cdot\,,v)$ are distinct for $|v|=1$, then the
closure of the root braid over $|v|=1$, oriented as a closed braid, is not
isotopic to the oriented link $L_n=\widehat{\gamma_n}$, for any $n\ge1$. 
In particular, $L_n$ is not the link of an isolated singularity
of any radially weighted homogeneous semiholomorphic cubic.
\end{theorem}

\begin{proof}
Translating all roots by the common amount $a_1/3$ does not change the
braid, and $u\mapsto u-a_1/3$ preserves the type $(w,1)$; so we may assume
$a_1=0$. Weighted homogeneity says that $a_j$ is a homogeneous polynomial
of degree $jw$ in $(\Re v,\Im v)$; in particular $jw\in\Z_{\ge0}$ whenever
$a_j\not\equiv0$.

If $a_2\equiv0$, the roots are the cube roots of $-a_3$, the braid is
$(\sigma_1\sigma_2)^m$ with $m$ the winding number of $a_3|_{|v|=1}$, and
its closure is the torus link $T(3,m)$; this has three components only
when $3\mid m$, and then pairwise linking numbers $m/3$, which vanish only
for the unlink. If $a_3\equiv0$, the roots are $0$ and $\pm\sqrt{-a_2}$.
Three components force the winding number of $a_2$ to be even, $2m$, and
then each of the two moving strands links the fixed strand $m$ times; so
$m=0$, the pair $\pm\sqrt{-a_2}$ contracts to a constant configuration,
and the closure is again the unlink. Neither is $L_n$.

So assume $a_2,a_3\not\equiv0$; then $w=3w-2w\in\Z$ and
$a_j(-v)=(-1)^{jw}a_j(v)$, whence the root set $Z(\phi)$ over
$v=e^{i\phi}$ satisfies $Z(\phi+\pi)=(-1)^wZ(\phi)$. Let $b$ be the
path of configurations over $\phi\in[0,\pi]$. If $w$ is even, $b$ is a
closed braid and the full loop is $\beta=b^2$, so
$\tr\varpi(\beta)=\tau^2-2$ with
$\tau=\tr\varpi(b)\in\Z$. If $w$ is odd, $b$ runs from $Z_0$
to $-Z_0$ and the second half is $-b$. Closing $b$ by the half-turn
$r(\theta)=e^{i\theta}(-Z_0)$, $\theta\in[0,\pi]$, gives a closed braid
$b'=b\,r$. The rotations $e^{i\theta}b'$, $0\le\theta\le\pi$, give a free
homotopy from $b'$ to $-b'$, and comparing half-turns shows
$\beta\simeq b'\Delta^{-2}b'=(b')^2\Delta^{-2}$, with $\Delta^2$ the full
counterclockwise twist. Hence, with $\tau=\tr\varpi(b')\in\Z$, we get 
$\tr\varpi(\beta)=-(\tau^2-2)=2-\tau^2$.

On the other hand, with $L\coloneqq\varpi(\sigma_2^{-1})=
\bigl(\begin{smallmatrix}1&0\\1&1\end{smallmatrix}\bigr)$
and $R\coloneqq\varpi(\sigma_1)$, the products
$R^{2n-1}L=\bigl(\begin{smallmatrix}2n&2n-1\\1&1\end{smallmatrix}\bigr)$,
$RL^{2n-1}=\bigl(\begin{smallmatrix}2n&1\\2n-1&1\end{smallmatrix}\bigr)$, and
$RL=\bigl(\begin{smallmatrix}2&1\\1&1\end{smallmatrix}\bigr)$ give
\[
\tr\varpi(\gamma_n) = \tr\bigl(R^{2n-1}LRL^{2n-1}RL\bigr)=16n^2+2 .
\]
The trace is invariant under conjugation. It is also
invariant under reversal of the word, since $M\mapsto JM^{\top}J$ with
$J=\bigl(\begin{smallmatrix}0&1\\1&0\end{smallmatrix}\bigr)$ is an
anti-automorphism fixing $\varpi(\sigma_1)$ and $\varpi(\sigma_2)$, and under
flypes, because
\[
  \tr (R^aL^bR^cL^d)=(1+ab)(1+cd)+ad+bc+1
\]
is symmetric in $b\leftrightarrow d$. By the Birman--Menasco
classification of oriented links that are closed $3$-braids
\cite[Classification Theorem]{Birman-Menasco-pjm93}, a link other than the
unknot and the $(2,k)$ torus links has at most two conjugacy classes of
$3$-braid representatives, and if there are two, they are the classes of
$\sigma_1^p\sigma_2^q\sigma_1^r\sigma_2^{\delta}$ and
$\sigma_1^p\sigma_2^{\delta}\sigma_1^r\sigma_2^{q}$, with $\delta=\pm1$, which
are related by a flype.  The link $L_n$ has three components, so it is neither
the unknot nor a $(2,k)$ torus link.  So every $3$-braid closing to $L_n$ has
trace $16n^2+2$.

Neither form matches. First, $16n^2+2=\tau^2-2$ would force
$4(4n^2+1)=\tau^2$, impossible since $(2n)^2<4n^2+1<(2n+1)^2$. Second,
$2-\tau^2\le2<16n^2+2$.  For the last assertion, suppose that $f$ has an isolated 
singularity at $\mathbf 0$.  Differentiating $f(t^wu,tv)=t^{3w}f(u,v)$ at $t=1$, 
and using that $f$ is holomorphic in $u$, gives the weighted Euler identity
\[
  w\,u\,f_u+v\,f_v+\bar v\,f_{\bar v}=3w\,f .
\]
If $f(\,\cdot\,,v_0)$ had a multiple root $u_0$ for some $v_0\ne0$, then
$f=f_u=0$ at $(u_0,v_0)$, so $v_0f_v+\bar v_0f_{\bar v}=0$ there, and hence
$|f_v|=|f_{\bar v}|$.  By Lemma~\ref{lem:critcrit}, $(u_0,v_0)$ would be a
critical point.  The $\R_{>0}$-action $t\cdot(u,v)=(t^wu,tv)$ preserves the
critical set, since $f(t\cdot p)=t^{3w}f(p)$, so the critical points
$t\cdot(u_0,v_0)$ with $t\to0$ would accumulate at $\mathbf 0$, contradicting
isolation.  So the three roots of $f(\,\cdot\,,v)$ are distinct for every
$v\ne0$, in particular for $|v|=1$, and the first part applies.  Moreover,
$V=f^{-1}(0)$ is invariant under this action and meets $\{v=0\}$ only at
$\mathbf 0$, since $f(u,0)=u^3$. So its link on a weighted sphere, and
hence on a round one \cite[Prop.~3.5 and Application~3.8]{Durfee-tams83}, 
is the closure of the root braid over $|v|=1$.

The first part excludes every orientation of $L_n$.  Indeed, the link of the
singularity, oriented as a closed braid, bounds a Milnor fiber, so it is
fibered in that orientation; the first part covers $L_n$ with all orientations
reversed, as the trace is invariant under reversal; and all orientations of
the Borromean rings are equivalent.  For $n\ge2$, label the components
$K_1,K_2,K_3$ of $L_n=\widehat{\beta_n}$ as in Proposition~\ref{prop:mvalex}.
An orientation of $L_n$ is fibered only if $K_2$ and $K_3$ are oriented
coherently (Theorem~\ref{thm:all-faces-fibered}), and reversing $K_1$ gives a
link isotopic to $L_n$: the half-turn $\iota$ of Theorem~\ref{thm:N-is-D}
exchanges the fillings on $A$ and $B$ in Proposition~\ref{prop:dehnfill}, so it
carries $L_n$ to $\widehat{\beta_{-n}}$, preserving the orientation of $K_1$ and
reversing the braid orientations of $K_2$ and $K_3$; and $\widehat{\beta_{-n}}$
is $L_n$ with all orientations reversed, since
$\beta_{-n}=[\sigma_1^2,\sigma_2^{-2n}]$ is a cyclic permutation of the reverse
of the word $\beta_n$.
\end{proof}

\subsection{The class \texorpdfstring{$\mathcal F_k$}{Fk} and the weighted Wronskian}

A real trigonometric polynomial whose harmonics all have the parity of $d$
and order at most $d$ extends uniquely to a real homogeneous polynomial of
degree $d$ in $(\Re v,\Im v)$: on $v=\varrho e^{i\phi}$,
$\varrho^d\cos m\phi=\Re(v^m)|v|^{d-m}$, and
$\varrho^d\sin m\phi=\Im(v^m)|v|^{d-m}$.

Fix an odd integer $k\ge1$ and real trigonometric polynomials with the
following harmonics:
\begin{itemize}
\item $q$, with odd harmonics of order $\le3k$;
\item $r$, with odd harmonics of order $\le2k+1$;
\item $h$, with even harmonics of order $\le3k+1$.
\end{itemize}
Let $Q,R,S$ be their homogeneous extensions of degrees $3k$, $2k+1$,
$3k+1$, and $\mathcal F_k$ the class of germs
\begin{equation}
\label{eq:Fk}
  F=F_{q,r,h}\coloneqq u^3-|v|^{2k}u-Q+i\,(Ru+S) .
\end{equation}
We call $(r,h)$ the \emph{resolver}.  Then
$F(\varrho^kU,\varrho e^{i\phi})=\varrho^{3k}P_\varrho(U,\phi)$, where
$P_\varrho$ is the cubic \eqref{eq:Ps} with $s=\varrho$,
\begin{equation}
\label{eq:Prho}
  P_\varrho(U,\phi)=U^3-U-q(\phi)+i\varrho\bigl(r(\phi)\,U+h(\phi)\bigr).
\end{equation}
The germ $f_1$ of Theorem~\ref{thm:intro-real} is the member of
$\mathcal F_1$ with $q=\cos3\phi$, $r=\sin3\phi$, and $h=0$
(\S\ref{sec:f1sing}). With $Q_\pm=q\pm c$ and
$\psi_\pm=h\pm r/\sqrt3$ as in \S\ref{subsec:reading}, set
\[
  c_\pm\coloneqq(3k+1)\,Q_\pm'\,\psi_\pm-3k\,Q_\pm\,\psi_\pm' .
\]

\begin{proposition}
\label{prop:wronskian}
For $F\in\mathcal F_k$:
\begin{enumerate}[label=\textup{(\roman*)}]
\item \label{w1} $c_+(\phi)=-c_-(\phi+\pi)$ for all $\phi$.
\item \label{w2} Near $\mathbf 0$ the critical points of $F$ other than $\mathbf 0$ lie
  on the two branches $u=\pm u_\ast(v)$ of $F_u=0$, where
  $u_\ast=\frac{\varrho^k}{\sqrt3}\bigl(1-\tfrac i2\varrho\,r(\phi)+O(\varrho^2)\bigr)$.
  On the branch $\pm$, the Jacobian determinant of $v\mapsto F(u,v)$ is
  \[
    \mathcal J\coloneqq|F_v|^2-|F_{\bar v}|^2=\varrho^{6k-1}c_\pm(\phi)+O(\varrho^{6k}),
  \]
  uniformly in $\phi$.
\end{enumerate}
\end{proposition}

\begin{proof}
\ref{w1} The harmonic parities give $q(\phi+\pi)=-q(\phi)$,
$r(\phi+\pi)=-r(\phi)$, and $h(\phi+\pi)=h(\phi)$. Hence
$Q_+(\phi+\pi)=-Q_-(\phi)$ and $\psi_+(\phi+\pi)=\psi_-(\phi)$, and \ref{w1}
follows.

\ref{w2} By Lemma~\ref{lem:critcrit}, a point is critical iff $F_u=3u^2-|v|^{2k}+iR=0$
and $|F_v|=|F_{\bar v}|$; this gives the branches.

For fixed $u$, write $v=\varrho e^{i\phi}$. Then
$\partial_\varrho=e^{i\phi}\partial_v+e^{-i\phi}\partial_{\bar v}$ and
$\varrho^{-1}\partial_\phi=i(e^{i\phi}\partial_v-e^{-i\phi}\partial_{\bar v})$,
which give
$|F_v|^2-|F_{\bar v}|^2=-\varrho^{-1}\Im\bigl(F_\varrho\overline{F_\phi}\bigr)$.

On a branch $F_u=0$ and $F$ is holomorphic in $u$. So the partial
derivatives of $F$ at fixed $u$ equal those of the critical-value function
$G(\varrho,\phi)\coloneqq F(\pm u_\ast(v),v)$. By \eqref{eq:Prho},
$G=\varrho^{3k}\bigl(-Q_\pm+i\varrho\,\psi_\pm+O(\varrho^2)\bigr)$: the
unperturbed critical point $U=\pm1/\sqrt3$ has critical value
$\mp c-q=-Q_\pm$, and to first order the perturbation
$i\varrho(rU+h)$ is evaluated at it.

Substituting,
$\Im(G_\varrho\overline{G_\phi})
=\varrho^{6k}\bigl(3kQ_\pm\psi_\pm'-(3k+1)Q_\pm'\psi_\pm\bigr)+O(\varrho^{6k+1})$,
because the order-$\varrho^{6k-1}$ term $3kQ_\pm Q_\pm'$ is real. This is
the claim.
\end{proof}

\begin{lemma}
\label{lem:braid-link}
Let $F\in\mathcal F_k$. Suppose there is $\varrho_0>0$ such that the roots
of $P_\varrho(\,\cdot\,,\phi)$ are distinct for all $0<\varrho\le\varrho_0$ and
all $\phi$. Suppose also that the roots $U(\varrho,\phi)$ satisfy
$\varrho\,|\partial_\varrho U|<k$ for small $\varrho$; by
Lemma~\ref{lem:braid-reading} this holds whenever the hypotheses of that
lemma are satisfied. Then:
\begin{itemize}
\item $V=F^{-1}(0)$ is smooth off $\mathbf 0$ near $\mathbf 0$;
\item small spheres $S_\epsilon$ meet $V$ transversely;
\item $(S_\epsilon,V\cap S_\epsilon)$ is the closure, in the standard open
  book of $S^3$, of the $3$-braid $\beta_\varrho$ traced by the roots of
  $P_\varrho(\,\cdot\,,\phi)$, $0\le\phi\le2\pi$, for any
  $0<\varrho\le\varrho_0$.
\end{itemize}
\end{lemma}

\begin{proof}
Over $0<|v|\le\varrho_0$, $V$ is an unbranched triple cover of the
punctured disk. It is smooth there since $F_u\ne0$ at simple roots.
From $u^3=|v|^{2k}u+Q-i(Ru+S)$ one gets $|u|\le C|v|^k$ on $V$ near
$\mathbf 0$. Small round spheres are transverse to $V$
\cite[Cor.~2.9]{Milnor-68}.

Let $r_1=|u|^2+|v|^2$ and $r_2=|u|^2+|v|^{2k}$. Both are nonnegative
polynomial ``rug functions'' vanishing only at $\mathbf 0$.  By results of
Durfee \cite[Prop.~1.7, Lemma~1.8, and Application~3.8]{Durfee-tams83},
applied to the pair $(\R^4,V)$, an ambient isotopy carries
$(S_\epsilon,V\cap S_\epsilon)$ to $(\{r_2=\delta\},V\cap\{r_2=\delta\})$,
for small $\epsilon$ and $\delta$.

Finally, $\{r_2=\delta\}$ carries the open book with unknotted binding
$\{v=0\}$ and pages $\{\arg v=\theta\}$. Along a sheet
$u=\varrho^kU(\varrho,\phi)$ over a ray, $r_2=\varrho^{2k}(|U|^2+1)$, and
$\varrho\,\partial_\varrho\log r_2=2k+\varrho\,\partial_\varrho|U|^2/(|U|^2+1)\ge
2k-2\varrho|\partial_\varrho U|>0$ by hypothesis. So $r_2$ is strictly
increasing along each sheet for small $\varrho$. Each sheet
therefore meets $\{r_2=\delta\}$ once and transversely, and
$V\cap\{r_2=\delta\}$ is a closed braid.  The same computation applies to
$\tau|u|^2+|v|^{2k}$ for $0\le\tau\le1$; so, as $\tau$ goes from $1$ to $0$,
this closed braid is deformed, through closed braids, to the one that the roots
of $P_\varrho(\,\cdot\,,\phi)$ trace over the circle $|v|=\varrho$, where
$\varrho^{2k}=\delta$.  Its braid is $\beta_\varrho$, which is independent of
$\varrho\in(0,\varrho_0]$ because the roots stay distinct.
\end{proof}

\begin{theorem}
\label{thm:iso-homog}
Let $F\in\mathcal F_k$.  If $c_-$ has a simple zero on $S^1$, then $\mathbf 0$ is
not an isolated singular point of $F$.  If $c_-$ has no zero on $S^1$, then, with
$\varepsilon=\sgn c_-$, the following hold.
\begin{enumerate}[label=\textup{(\alph*)}, itemsep=1pt]
\item \label{h1} $\mathbf 0$ is an isolated singular point of $F$.
\item \label{h2} The zeros of $Q_\pm$ are simple.  There are $L$-arcs, and the
  $R$-arcs are their antipodes.
\item \label{h3} The link of $F$ at $\mathbf 0$ is the closure of the braid obtained
  by reading the $L$- and $R$-arcs in circular order and writing
  $\sigma_1^{\varepsilon}$ for each $L$-arc and $\sigma_2^{-\varepsilon}$
  for each $R$-arc.
\end{enumerate}
In this case, the link of $F$ is the closure of
a homogeneous $3$-braid in which $\sigma_1$ and $\sigma_2$ carry
opposite signs, and whose circular word has the antipodal form
$X\overline X$, where $\overline X$ interchanges $\sigma_1^{\pm1}$ and
$\sigma_2^{\mp1}$.
\end{theorem}

\begin{proof}
By Proposition~\ref{prop:wronskian}\ref{w2}, a simple zero of $c_-$ makes
$\mathcal J$ change sign along the branch $u=-u_\ast(v)$ for every small $\varrho$,
producing a curve of critical points through $\mathbf 0$.  Suppose now that $c_-$ has
no zero.  Then \ref{h1} follows from the same proposition, whose part~\ref{w1} gives
$\sgn c_+=-\varepsilon$ throughout.

\ref{h2} At a zero of $Q_\pm$ one has $c_\pm=(3k+1)Q_\pm'\psi_\pm\ne0$, so
$Q_\pm'\ne0$ and $\psi_\pm\ne0$ there. The arcs are antipodal, as $q(\phi+\pi)=-q(\phi)$.
Put $\gamma=(3k+1)/(3k)$.  If there were no arcs, then $Q_-<0$ on the circle,
its zeros being simple, and the periodic function $\psi_-/|Q_-|^{\gamma}$
would have derivative $c_-/(3k|Q_-|^{\gamma+1})$, of constant sign, which is
impossible.

\ref{h3} On an $L$-arc, $Q_->0$ and
$(\psi_-/Q_-^\gamma)'=-c_-/(3kQ_-^{\gamma+1})$ has sign $-\varepsilon$. This
function tends to $\pm\infty$, with the signs of $\psi_-$, at both ends.
So $\psi_-$ has sign $\varepsilon$ at the entry point of the arc and
$-\varepsilon$ at the exit. On an $R$-arc, $Q_+<0$; writing
$\psi_+=|Q_+|^\gamma G$ one finds $c_+=3k|Q_+|^{\gamma+1}G'$. So $G'$ has
sign $-\varepsilon$, and $\psi_+$ passes from sign
$\varepsilon$ to $-\varepsilon$.  By \ref{h2}, Lemma~\ref{lem:braid-reading}
applies with $s=\varrho$, and gives $e(I)=e(J)=\varepsilon$ for all arcs.  So
for small $\varrho$ the roots of $P_\varrho$ are distinct and trace the braid
described in \ref{h3}, and by the estimate $\varrho\,\partial_\varrho
U=O(\varrho^{1/2})$ of that lemma, Lemma~\ref{lem:braid-link} identifies the
link with its closure.
\end{proof}

\subsection{The strong Milnor condition}
\label{subsec:strong-milnor}

Recall \cite[Defs.~7.1--7.3]{Bode-jktr19} that $f$ \emph{satisfies the strong
Milnor condition} if there is $\epsilon_0>0$ such that
$f/|f|\colon S^3_\epsilon\setminus f^{-1}(0)\to S^1$ is a smooth locally
trivial fibration for all $0<\epsilon\le\epsilon_0$, and that $f$ is
\emph{$d$-regular} (with respect to the standard metric) if every
sufficiently small sphere $S^3_\epsilon$ is transverse to
$X_\ell\setminus f^{-1}(0)$ for every line $\ell\in\R\mathbb P^1$, where
$X_\ell=f^{-1}(\ell)$.

Off $f^{-1}(0)$, the set $X_\ell$ is the union of two level sets of $\arg f$.
Where $\nabla\!\arg f\ne0$ it is a hypersurface with normal vector
$\nabla\!\arg f$, and $S^3_\epsilon$ is transverse to it at $x$ unless
$\nabla\!\arg f(x)$ is a real multiple of $x$.  So $f$ is $d$-regular
precisely when the set
\[
  M(f/|f|)=\bigl\{\,x\notin f^{-1}(0)\ :\ \nabla\!\arg f(x)\in\R\,x\,\bigr\},
  \qquad
  \nabla\!\arg f=\tfrac{1}{|f|^{2}}\,\Im \bigl(\bar f\,\nabla f\bigr),
\]
is disjoint from some ball $B_{\epsilon_0}$.  Thus $M(f/|f|)$ consists of the points
$x$ at which the restriction of $f/|f|$ to the sphere through $x$ is critical; it
contains the points where $\nabla\!\arg f$ vanishes.  The following special case of a
theorem of Cisneros-Molina, Seade, and Snoussi
\cite[Thm.~5.3 and Rem.~5.6]{Cisneros-Seade-Snoussi-ijm10} has a short proof.

\begin{proposition}
\label{prop:dreg-implies-sm}
If $f$ has an isolated singularity at $\mathbf 0$ and is $d$-regular with respect
to the standard metric, then $f$ satisfies the strong Milnor condition.
\end{proposition}

\begin{proof}
For small $\epsilon$, the map $f/|f|$ has no critical points on
$S^3_\epsilon\setminus f^{-1}(0)$, by $d$-regularity.  Near the link, the
restriction of $f$ to $S^3_\epsilon$ is a submersion, since $f$ has rank $2$ off
$\mathbf 0$ and $S^3_\epsilon$ is transverse to $f^{-1}(0)$
\cite[Cor.~2.9]{Milnor-68}.  So the unit vector field of $S^1$ lifts through $f/|f|$
to a vector field that preserves $|f|$ near the link.  This lift is complete, and its
flow gives the local trivializations.
\end{proof}

For $F\in\mathcal F_k$ set
\[
  W_\pm\coloneqq Q_\pm'\psi_\pm-Q_\pm\psi_\pm' ,
\]
the \emph{unweighted} Wronskian.  It is related to the weighted one
by $c_\pm=3k\,W_\pm+Q_\pm'\psi_\pm$; so, for fixed $(q,r,h)$, positivity of
$W_-$ forces positivity of $c_-$ once $k$ is large, a fact used in
Theorem~\ref{thm:Fn-all-n}.  By the parity argument of
Proposition~\ref{prop:wronskian}\ref{w1}, $W_+(\phi)=-W_-(\phi+\pi)$.

\begin{theorem}
\label{thm:dreg-Fk}
Let $F\in\mathcal F_k$.
\begin{enumerate}[label=\textup{(\alph*)}]
\item \label{d1} 
If $W_-$ has no zero on $S^1$, then $F$ is $d$-regular with 
respect to the standard metric.  If moreover $c_-$ has no zero, then $F$ has an
isolated singularity at $\mathbf 0$ and satisfies the strong Milnor condition.
\item \label{d2} 
If $c_-$ has no zero and $W_-$ has a simple zero, then $F/|F|$ has critical
points on $S^3_\epsilon\setminus F^{-1}(0)$ for every sufficiently small
$\epsilon$, so the strong Milnor condition fails.
\end{enumerate}
\end{theorem}

\begin{proof}
\emph{The region $|u|\ge R_0|v|^k$.}  Write $F=u^3+e_2u-e_3$, with
$e_2=-|v|^{2k}+iR$ and $e_3=Q-iS$, and $F=u^3(1+w)$ with
$w=e_2u^{-2}-e_3u^{-3}$.  For $|v|\le1$ the coefficients satisfy
$|e_j|\le C|v|^{jk}$ and $|de_j|\le C|v|^{jk-1}$.  In this region they give
$|w|\le2CR_0^{-2}$ and $|dw|\le 9C/(R_0|u|)$.  Hence, for $R_0$ large,
\[
  \nabla\!\arg F=3\nabla\!\arg u+E,\qquad |E|\le 18C/(R_0|u|).
\]
The vector $\nabla\!\arg u=(iu/|u|^2,0)$ has length $1/|u|$ and is orthogonal
to $x=(u,v)$.  Pairing $\nabla\!\arg F=\lambda x$ with $\nabla\!\arg u$ gives
$3/|u|^2\le|E|/|u|$.  This is impossible once $R_0>6C$, so $M(F/|F|)$ misses
this region.

\emph{The region $|u|\le R_0|v|^k$.}  Here $v\ne0$, and in the coordinates
$u=\varrho^kU$, $v=\varrho e^{i\phi}$, with $|U|\le R_0$, we have
\[
  \arg F=\Phi\coloneqq\arg P_\varrho(U,\phi),\qquad
  |x|^2=N\coloneqq\varrho^2+\varrho^{2k}|U|^2 .
\]
The points of $M(F/|F|)$ are those with $d\Phi=\lambda\,dN$ for some
$\lambda\in\R$.  As $\partial_\phi N=0$, this means:
\begin{enumerate}[label=(M\arabic*)]
\item \label{m1} $\partial_\phi\Phi=\Im(\partial_\phi P/P)=0$;
\item \label{m2} the $U$-gradient $i\,\overline{\partial_UP/P}$ of $\Phi$ equals
  $2\lambda\varrho^{2k}U$;
\item \label{m3} $\partial_\varrho\Phi=\Re\bigl((rU+h)/P\bigr)=
\lambda\,\partial_\varrho N$, where $\partial_\varrho N\ge2\varrho$.
\end{enumerate}

From \ref{m3}, $|\lambda|\le|rU+h|/(2\varrho|P|)$.  Inserting this into \ref{m2}, the
factor $|P|$ cancels, and
$|\partial_UP|\le|rU+h|\,R_0\,\varrho^{2k-1}\le C\varrho^{2k-1}$.  Since
$\partial_UP=3U^2-1+i\varrho r$, this forces $|3U^2-1|\le C\varrho$.  So
$U=s/\sqrt3+\eta$ with $s\in\{\pm1\}$ and $|\eta|\le C\varrho$.

Expanding as in the proof of Proposition~\ref{prop:wronskian} gives, uniformly in
$\phi$,
\[
  P=-Q_s+i\varrho\psi_s+O(\varrho^2),\qquad
  \partial_\phi P=-Q_s'+i\varrho\psi_s'+O(\varrho^2),
\]
and therefore
\[
  \Im\bigl(\partial_\phi P\,\overline P\bigr)=\varrho\,W_s(\phi)+O(\varrho^2).
\]
Condition \ref{m1} requires this to vanish.  If $|W_-|\ge w_0>0$, then also
$|W_+|\ge w_0$, and \ref{m1} fails for $\varrho$ small.  Hence
$M(F/|F|)\cap B_\epsilon=\emptyset$ for small $\epsilon$, which is
$d$-regularity.  The last assertion of \ref{d1} follows from
Theorem~\ref{thm:iso-homog} and Proposition~\ref{prop:dreg-implies-sm}.

\ref{d2} Let $\phi_0$ be a simple zero of $W_s$.  Then $Q_s(\phi_0)\ne0$:
otherwise $W_s(\phi_0)=Q_s'\psi_s(\phi_0)$ and
$c_s(\phi_0)=(3k+1)W_s(\phi_0)=0$.  So $P$ stays away from $0$ near
$(U,\phi)=(s/\sqrt3,\phi_0)$ for small $\varrho$.  Eliminating $\lambda$,
conditions \ref{m2} and \ref{m3} read $\partial_UP=i\kappa\overline UP$ with
$\kappa=2\varrho^{2k}\partial_\varrho\Phi/\partial_\varrho N=O(\varrho^{2k-1})$
smooth.  In the variable $\eta$ this equation is
$2\sqrt3\,s\,\eta+O(|\eta|^2+\varrho)=0$.  By the implicit function theorem it
has a unique small solution $\eta(\varrho,\phi)=O(\varrho)$.  Along this
solution, $\Im(\partial_\phi P\,\overline P)=\varrho\,(W_s(\phi)+O(\varrho))$,
with a smooth error term.  As $\phi_0$ is a simple zero of $W_s$, the same
theorem gives a zero $\phi(\varrho)$ near $\phi_0$ for each small $\varrho>0$,
depending continuously on $\varrho$.  The corresponding point $(u,v)$ lies in
$M(F/|F|)$, and its norm depends continuously on $\varrho$ and
tends to $0$ with $\varrho$; so every sufficiently small sphere contains such a
point.
\end{proof}

\subsection{The germ \texorpdfstring{$f_1$}{f1}}
\label{sec:f1sing}

For $k=1$, replacing the linear term $-u$ of the braided cubic
$f_1^{\mathrm{br}}$ of \eqref{eq:fbr}, with $A=1$, by $-v\bar v\,u$ gives a member of
$\mathcal F_1$, the germ of Theorem~\ref{thm:intro-real} for $n=1$.

\begin{proposition}
\label{prop:f1sing}
The semiholomorphic polynomial
\begin{equation}
\label{eq:f1def}
   f_1(u,v,\bar v) = u^3-v\bar v\,u+\tfrac12\,v^3(u-1)-\tfrac12\,\bar v^3(u+1)
   = u^3-|v|^2u-\Re(v^3)+i\,\Im(v^3)\,u
\end{equation}
has an isolated singularity at the origin, satisfies the strong Milnor
condition, and its link is the Borromean rings $L_1$.
\end{proposition}

\begin{proof}
By \eqref{eq:f1def}, $f_1=F_{q,r,h}\in\mathcal F_1$ with $q=\cos3\phi$,
$r=\sin3\phi$, and $h=0$.  Thus $Q_-=\cos3\phi-c$ and
$\psi_-=-\tfrac1{\sqrt3}\sin3\phi$, and, as $\sqrt3\,c=\tfrac23$,
\[
  c_-=3\sqrt3+\sqrt3\sin^23\phi-2\cos3\phi\;\ge\;3\sqrt3-2>0,
  \qquad
  W_-=\sqrt3-\tfrac23\cos3\phi\;\ge\;\sqrt3-\tfrac23>0 .
\]
The $L$-arcs of $\cos3\phi$ are centered at $2\pi j/3$ and the $R$-arcs at
$\pi/3+2\pi j/3$, and they alternate.  So Theorem~\ref{thm:iso-homog}, with
$\varepsilon=1$, gives an isolated singularity whose link is the closure of
$(\sigma_1\sigma_2^{-1})^3=\gamma_1$, and Theorem~\ref{thm:dreg-Fk}\ref{d1}
gives the strong Milnor condition.
\end{proof}

\begin{remark}
\label{rem:f2sing}
In the grading $(w_u,w_v)=(1,1)$ we have $f_1=g_3+g_4$, with principal part
$g_3=u^3-|v|^2u-\Re(v^3)$ and resolving term $g_4=i\,\Im(v^3)\,u$.  The cubic
$g_3$ is real for real $u$, and $\partial_ug_3=3u^2-|v|^2$ vanishes only for
real $u$; so, by Lemma~\ref{lem:critcrit}, the critical set of $g_3$ is the
real two-dimensional cone $\{u=\pm|v|/\sqrt3\in\R\}$, and it is the
weight-$4$ term $g_4$ that makes the singularity isolated.  This construction
does not extend directly to $n\ge2$, for a reason of weights: no grading gives the
same weight to $u^3$, $|v|^2u$, and the highest harmonic $v^{4n-1}$ of the
polynomial $Q_n$ in \eqref{eq:fbr}, as the equations
$3w_u=w_u+2w_v=(4n-1)w_v$ force $n=1$.  The way out is to raise $|v|^2u$ to
$|v|^{2k}u$, with $k$ odd: in the grading $(w_u,w_v)=(k,1)$ the terms $u^3$,
$|v|^{2k}u$, and $v^{4n-1}|v|^{3k-4n+1}$ all have weight $3k$ once
$3k\ge4n-1$, and the resolving term, of weight $3k+1$, can carry the harmonic
$4n-1$ as well once $k\ge2n-1$ (Theorem~\ref{thm:Fn-all-n} and
Example~\ref{ex:f2}).
\end{remark}

\subsection{Realizations for every \texorpdfstring{$n$}{n}}
\label{subsec:all-n}

By Theorems~\ref{thm:iso-homog} and~\ref{thm:dreg-Fk}, to realize $L_n$ it
suffices to find a trigonometric polynomial $q$ with odd harmonics whose arcs occur in
the circular pattern $L^{2n-1}RLR^{2n-1}LR$ of $\gamma_n$, and a resolver
$(r,h)$ with $c_->0$ and $W_->0$.  For $q$ we take the polynomial $q_n$ of the
braided cubics (Lemma~\ref{lem:qn-pattern}), and for the resolver we follow
the outline of \S\ref{subsec:intro-realizations}.  The choice
$\psi_-=Q_-'/(3\sqrt3)$ of the germ $f_1$ fails for $n\ge2$: then $Q_-$ has
$4n-4$ zeros off the circle, and $W_-$, a multiple of $Q_-'^{\,2}-Q_-Q_-''$,
is negative at the $2n-2$ local maxima of $q$ that lie below $c$.

\begin{theorem}
\label{thm:Fn-all-n}
Let $n\ge2$ and $K=4n-1$, let $B>0$ be such that $x=1-2c/B$ lies in the window
\eqref{eq:qn-window}, and let $q=\tfrac B2(\cos\phi+\cos K\phi)$.  Let
$z_1,\dots,z_{4n+2}$ be the zeros of $Q_-=q-c$ on the circle, and put
\[
  \psi_0\coloneqq\tfrac12\,Q_-\sum_{i=1}^{4n+2}\cot\frac{\phi-z_i}{2} .
\]
\begin{enumerate}[label=\textup{(\alph*)}, itemsep=1pt]
\item \label{l1} The function $\psi_0$ is a real sine polynomial of order at
  most $K$, and $Q_-'\psi_0-Q_-\psi_0'>0$ on the circle.
\item \label{l2} Let $h$ and $r$ be real trigonometric polynomials of order at
  most $K$, with only even, respectively only odd, harmonics, such that
  $h-r/\sqrt3$ is sufficiently close to $\psi_0$.  Then, for every sufficiently
  large odd $k$, the germ $F_{q,r,h}\in\mathcal F_k$ has an isolated
  singularity at $\mathbf 0$ with link $L_n$, and satisfies the strong Milnor
  condition.  Moreover, $h$ and $r$ may be taken to be sine polynomials with
  rational coefficients; if $B$ is rational as well, then $F_{q,r,h}$ has
  rational coefficients as a polynomial in $u$, $v$, and $\bar v$.
\end{enumerate}
\end{theorem}

\begin{proof}
By Lemma~\ref{lem:qn-pattern}, $Q_-$ has exactly $2(2n+1)$ zeros on the
circle, all simple, and $q$ has the arc pattern of $\gamma_n$.

\ref{l1}  Write $\zeta=e^{i\phi}$ and $\zeta_j=e^{iz_j}$.  Then
$Q_-=\zeta^{-K}p(\zeta)$ for a polynomial $p$ of degree $2K$ with
$p(\zeta_j)=0$, and $\cot\frac{\phi-z_j}{2}=i\,(\zeta+\zeta_j)/(\zeta-\zeta_j)$.
So each summand $Q_-\cot\frac{\phi-z_j}{2}$ is a Laurent polynomial in $\zeta$
with exponents between $-K$ and $K$, real on the circle; that is, a real
trigonometric polynomial of order at most $K$.  As $q$ is even, the map
$\phi\mapsto-\phi$ permutes the zeros $z_i$; so $\psi_0$ is odd, that is, a
sine polynomial.  Off the zeros of $Q_-$,
\[
  Q_-'\psi_0-Q_-\psi_0'=-Q_-^2\Bigl(\frac{\psi_0}{Q_-}\Bigr)'
  =\frac{Q_-^2}{4}\sum_{i=1}^{4n+2}\csc^2\frac{\phi-z_i}{2}\;>\;0 ,
\]
and at $z_j$ the left side equals $Q_-'(z_j)\psi_0(z_j)=Q_-'(z_j)^2>0$, since
$\tfrac12Q_-(\phi)\cot\frac{\phi-z_j}{2}\to Q_-'(z_j)$ as $\phi\to z_j$.  So
$Q_-'\psi_0-Q_-\psi_0'\ge w_0$ on the circle, for some $w_0>0$.

\ref{l2}  The Wronskian $Q_-'\psi-Q_-\psi'$ depends continuously on the
coefficients of $\psi$.  So, if $\psi\coloneqq h-r/\sqrt3$ is close enough to
$\psi_0$, then $Q_-'\psi-Q_-\psi'\ge w_0/2$.  Let $k\ge2n-1$ be odd, and so large
that
$\tfrac32kw_0>\max|Q_-'\psi|$.  Then $q,r,h$ satisfy the degree and parity
constraints of \eqref{eq:Fk}, as $3k\ge K$ and $2k+1\ge K$, and $\psi_-=\psi$.
Since
\[
  c_-=(3k+1)Q_-'\psi-3kQ_-\psi'=3k\,(Q_-'\psi-Q_-\psi')+Q_-'\psi
    \;\ge\;\tfrac32kw_0-\max|Q_-'\psi|\;>\;0,
\]
Theorem~\ref{thm:iso-homog} applies with $\varepsilon=1$.  It gives an
isolated singularity whose link is the closure of the braid read from the
pattern $L^{2n-1}RLR^{2n-1}LR$, namely
$\sigma_1^{2n-1}\sigma_2^{-1}\sigma_1\sigma_2^{-(2n-1)}\sigma_1\sigma_2^{-1}=\gamma_n$.
Since $W_-=Q_-'\psi-Q_-\psi'\ge w_0/2>0$, Theorem~\ref{thm:dreg-Fk}\ref{d1}
gives the strong Milnor condition.

Finally, the parts of the sine polynomial $\psi_0$ with even and with odd
harmonics are sine polynomials; so $h$ and $r$ may be taken to be sine
polynomials with rational coefficients, by density.  For such $r$ and $h$,
the terms $iRu$ and $iS$ of $F_{q,r,h}$ are rational combinations of the
polynomials $(v^m-\bar v^m)(v\bar v)^ju$ and $(v^m-\bar v^m)(v\bar v)^j$, as
$i\,\Im(v^m)=\tfrac12(v^m-\bar v^m)$, and $Q$ is $\tfrac B4$ times a sum of
polynomials $(v^m+\bar v^m)(v\bar v)^j$.  So $F_{q,r,h}$ has rational
coefficients when $B$ is rational.
\end{proof}

\begin{proof}[Proof of Theorem~\ref{thm:intro-real}]
Proposition~\ref{prop:f1sing} treats $n=1$.  For $n\ge2$, the
condition \eqref{eq:qn-window} holds for $B$ in a nonempty open interval, so $B$
may be taken rational; then Theorem~\ref{thm:Fn-all-n}, with $r$ and $h$ sine polynomials
with rational coefficients, gives a germ with rational coefficients.  All
these germs are monic cubics in $u$.  The obstruction is
Theorem~\ref{thm:no-whom}.
\end{proof}

\subsection{An explicit germ for \texorpdfstring{$n=2$}{n=2}}
\label{subsec:explicit}

In Theorem~\ref{thm:Fn-all-n} the zeros $z_i$ are not explicit, and $k$ is
large.  For $n=2$ we now choose $q$ so that the zeros are explicit, the
coefficients are rational, and $k=3$.

\begin{example}
\label{ex:f2}
Put $X=v+\bar v$.  For every rational number $\lambda>0$, the semiholomorphic
polynomial
\begin{equation}
\label{eq:f2def}
\begin{aligned}
  f_2={}&u^3-|v|^6u-\tfrac{1}{32760}\,|v|^2\bigl(8748X^7-52893X^5|v|^2
     +97743X^3|v|^4-46108X|v|^6\bigr)\\
   &+\lambda(v-\bar v)\Bigl[\bigl(21870X^6-103680X^4|v|^2+133599X^2|v|^4
     -15704|v|^6\bigr)u\\
   &\hphantom{{}+\lambda(v-\bar v)\Bigl[}
     -35\,|v|^4\bigl(243X^5-819X^3|v|^2+374X|v|^4\bigr)\Bigr]
\end{aligned}
\end{equation}
has an isolated singularity at $\mathbf 0$ with link $L_2$, and satisfies the
strong Milnor condition.

Indeed, the polynomials $C=Y^2+35Y+312$ and
$G=(Y-18)(Y-14)(Y-12)(Y+4)(Y+5)$ satisfy
\[
  C\,G=Y^7-653\,Y^5+130324\,Y^3-6639552\,Y-E,\qquad E=18869760 .
\]
So, for $Y=12\sqrt3\cos\phi$, the function $q\coloneqq c\,(1+CG/E)$ has only odd
harmonics, of order at most $7$, and rational coefficients, as
$\sqrt3\,c=\tfrac23$.

\vspace*{1pt}
\emph{Arc pattern.}  Since $C=\bigl(Y+\tfrac{35}2\bigr)^2+\tfrac{23}4>0$ and
$18<12\sqrt3$, the zeros $z_1,\dots,z_{10}$ of $Q_-=cCG/E$ on the circle are
those of $G$, and they are simple.  The $L$-arcs are given by $Y>18$,
$12<Y<14$, and $-5<Y<-4$, and the $R$-arcs, which are their antipodes, by
$Y<-18$, $-14<Y<-12$, and $4<Y<5$.  As $\phi$ goes from $0$ to $\pi$, $Y$
decreases, and we meet these arcs in the order $L,L,R,L,R,R$.  As $q$ is even,
the circular pattern is $L^3RLR^3LR$, that of $\gamma_2$.

\vspace*{1pt}
\emph{The resolver.}  Let $\psi_0$ be defined from $q$ as in
Theorem~\ref{thm:Fn-all-n}.  The proof of part~\ref{l1} uses only that $q$ is
even and that the zeros of $Q_-$ on the circle are simple; so $\psi_0$ is a sine
polynomial of order at most $7$, and $Q_-'\psi_0-Q_-\psi_0'>0$.  As $G$ is a
constant multiple of $\prod_i\sin\frac{\phi-z_i}2$, we have
$\psi_0=Q_-G'/G=-\tfrac8E\sin\phi\cdot CG_Y$, with $G_Y=dG/dY$.  In $CG_Y$,
the odd powers of $Y$ contribute the even harmonics of $\psi_0$, and the even
powers the odd ones; so $\sqrt3\,\psi_0=h-r/\sqrt3$ for sine polynomials $h$ and
$r$ with rational coefficients.  With $r$ and $h$ multiplied by a positive
rational number, and $Y=6\sqrt3\,X/|v|$, the polynomial
$F_{q,r,h}\in\mathcal F_3$ is \eqref{eq:f2def}.

\vspace*{1pt}
\emph{Positivity of $c_-$.}  Let $k=3$ and $\psi_-=\psi_0$, and put $g=G'/G$ and
$\mu=C'/C$, the derivatives being taken with respect to $\phi$.  Off the zeros of
$Q_-$ we have $Q_-'=(g+\mu)Q_-$ and $\psi_0=gQ_-$, so
\[
  c_-=10\,Q_-'\psi_0-9\,Q_-\psi_0'=Q_-^2\,\bigl(g^2+\mu g-9g'\bigr).
\]
As $g=\tfrac12\sum_i\cot\frac{\phi-z_i}2$ and $\csc^2=1+\cot^2$, the
Cauchy--Schwarz inequality gives
$-g'=\tfrac14\sum_i\csc^2\frac{\phi-z_i}2\ge\tfrac52+\tfrac1{10}g^2$.  Hence
$c_-/Q_-^2\ge\tfrac{19}{10}g^2+\mu g+\tfrac{45}2$, which is positive when
$\mu^2<4\cdot\tfrac{19}{10}\cdot\tfrac{45}2=171$; and indeed
\[
  |\mu|=12\sqrt3\,|\sin\phi|\,\frac{|2Y+35|}{(Y+35/2)^2+23/4}
   \le\frac{12\sqrt3}{\sqrt{23/4}}<9 .
\]
At the zeros of $Q_-$, $c_-=10\,Q_-'^{\,2}>0$.  So
Theorems~\ref{thm:iso-homog} and~\ref{thm:dreg-Fk}\ref{d1} apply, with
$\varepsilon=1$.
\end{example}

The same recipe gives rational germs for every $n\ge2$.  Let $q$ be as in
Theorem~\ref{thm:Fn-all-n}.  An odd polynomial in $\cos\phi$ of degree at most
$4n+1$ is determined by its values at the $2n+1$ numbers $\cos z_i$, which are
nonzero and have distinct absolute values; so one may move these numbers to
nearby elements of $\sqrt3\,\Q$, and interpolate the value $c$ there, without
changing the arc pattern.  The new $q$ has rational coefficients, and so do the
sine polynomials $h$ and $r$ given by $\sqrt3\,\psi_0=h-r/\sqrt3$.

\section{The three-manifold topology: monodromy, hyperbolic geometry, and
surgery}
\label{sec:openbook}

\subsection{The open book and its monodromy}
\label{subsec:monodromy}

Because $\gamma_n$ is homogeneous, the fibration of $M_n$ comes with a
completely explicit open book. The fiber is the Bennequin surface of
$\gamma_n$ (three Seifert disks joined by the $4n+2$ bands), which by
Corollary~\ref{cor:fibered} is the surface $\Sigma_{2n-1,3}$ of genus
$2n-1$ with three boundary circles; it is the page of the open book of
$S^3$ with binding $L_n$, each boundary circle a longitude of one
component. The geometric monodromy is a product of Dehn twists, read off
$\gamma_n$.

\begin{proposition}
\label{prop:monodromy}
For each $n\ge 1$ the fiber $\Sigma_{2n-1,3}$ is a Murasugi sum
(plumbing) of $2n$ positive and $2n$ negative Hopf bands: the $2n+1$ bands
at the $\sigma_1$-crossings produce $2n$ positive Hopf bands with cores
$a_1,\dots,a_{2n}$, and the $2n+1$ bands at the $\sigma_2$-crossings
produce $2n$ negative Hopf bands with cores $b_1,\dots,b_{2n}$. The cores
$a_1,\dots,a_{2n}$ form a chain (consecutive cores meet once, the others are
disjoint), as do $b_1,\dots,b_{2n}$, and the geometric monodromy is the
product of $4n$ Dehn twists
\[
h_n = \bigl(\tau_{a_1}\cdots\tau_{a_{2n}}\bigr)\circ
      \bigl(\tau_{b_1}^{-1}\cdots\tau_{b_{2n}}^{-1}\bigr),
\]
right-handed about the $a_k$ and left-handed about the $b_l$.
\end{proposition}

This is the standard description of the fiber and monodromy of a
homogeneous braid closure: the fiber is the Murasugi
sum, along the middle Seifert disk, of the fibers of the closures of the
$2$-braids $\sigma_1^{2n+1}$ and $\sigma_2^{-(2n+1)}$
\cite[p.~57 and Thm.~2]{Stallings-proc78}, each a linear plumbing of
Hopf bands; the monodromy of a Murasugi sum is the composite of the factor
monodromies \cite[Cor.~1.4]{Gabai-conm85}, and a Hopf band contributes a 
single Dehn twist about its core, of sign equal to that of the band. For $n=1$ 
this is four twists on $\Sigma_{1,3}$ (two right-handed, two left-handed); 
the map is pseudo-Anosov, as $M_1$ is hyperbolic.

\begin{proposition}
\label{prop:homol-monodromy}
Let $\Lambda=\Z[t^{\pm1}]$ act on $H_1(\Sigma_{2n-1,3};\Z)$ through
$t\mapsto(h_n)_\ast$.  For every $n\ge1$ there is an isomorphism of
$\Lambda$-modules
\begin{equation}
\label{eq:alexmodule}
   H_1(\Sigma_{2n-1,3};\Z)\cong\Bigl(\Lambda\big/\bigl((t-1)^2s_n(t^2)\bigr)\Bigr)^{2},
   \qquad s_n(t^2)=\frac{t^{2n}-1}{t^2-1}.
\end{equation}
Consequently $(h_n)_\ast$ has characteristic polynomial $\Delta_{L_n}(t)$ and
minimal polynomial $(t-1)^2s_n(t^2)$.  Its eigenvalues are $1$, with two
Jordan blocks of size $2$, and the $2n$th roots of unity other than $\pm1$,
each semisimple of multiplicity $2$.  In particular $(h_n)_\ast$ is
quasi-unipotent but not of finite order, and for $n=1$
\[
   \bigl((h_1)_\ast-I\bigr)^2=0,\qquad
   \rank\bigl((h_1)_\ast-I\bigr)=2 .
\]
\end{proposition}

\begin{proof}
Let $\widetilde M_n\to M_n$ be the infinite cyclic cover defined by the
fibered class $\phi_0=(1,1,1)$.  Then
$\widetilde M_n\cong\Sigma_{2n-1,3}\times\R$, and
$H_1(\widetilde M_n;\Z)\cong H_1(\Sigma_{2n-1,3};\Z)$
as $\Lambda$-modules, the deck transformation acting by $(h_n)_\ast$.  The
matrix $\bar A$ of \eqref{eq:Abar} presents
$H_1(\widetilde M_n,\tilde p;\Z)$, where $\tilde p$ is the preimage of a base
point, and
$H_1(\widetilde M_n,\tilde p;\Z)\cong H_1(\widetilde M_n;\Z)\oplus\Lambda$,
since the augmentation ideal of $\Lambda$ is free.  As
$H_1(\widetilde M_n;\Z)$ is finitely generated as an abelian group, it is the
torsion submodule.  Now write $d=(t-1)^2s_n(t^2)$.  In \eqref{eq:Abar}, the
$3\times2$ and $2\times3$ factors have a $2\times2$ minor that is a unit, so
they can be completed to invertible matrices over $\Lambda$; hence $\bar A$ is
equivalent to the diagonal matrix with entries $d,d,0$.  So its cokernel is
$\bigl(\Lambda/(d)\bigr)^2\oplus\Lambda$, proving \eqref{eq:alexmodule}.  The
remaining assertions follow, as the roots of $s_n(t^2)$ are the $2n$th roots
of unity other than $\pm1$, each simple.
\end{proof}

\begin{remark}
\label{rem:nonformal}
The Jordan blocks of size $2$ at the eigenvalue $1$ have formality consequences,
which fit the framework of \cite{Suciu-arx26e}.  Let $\eta=(1,1,1)\in
H^1(M_n;\Q)$ be the class of the fibration.  By
\cite[Prop.~3.2]{Papadima-Suciu-forum10}, $\pi_1(M_n)$ is not $1$-formal, and in
particular the complement $M_n=S^3\setminus L_n$ is not formal.  In the
terminology of \cite[Defs.~3.1 and~3.2]{Suciu-arx26e}, $M_n$ is not
$\eta$-formal over $\Q$, already in degree one, and so is not Alexander formal.
By \cite[Thm.~1.1]{Liu-Maxim-Wang-ejm26}, the size of the largest Jordan block
at the eigenvalue $1$ on $H_1(\Sigma_{2n-1,3};\Q)$ is one less than the largest
length of a nonvanishing Massey product $\la\eta,\dots,\eta,x\ra$ with
$x\in H^1(M_n;\Q)$, defined as in \cite[\S2.1]{Suciu-arx26e}.  So some triple
product $\la\eta,\eta,x\ra$ is nonzero, while all such products of length four
vanish; as the cup products of classes in $H^1(M_n;\Q)$ vanish, these triple
products have zero indeterminacy and are the usual ones.  This is the
fibration-side counterpart of the nonvanishing triple Massey product
$\la u_1,u_2,u_3\ra$ computing $\bmu_{123}(L_n)=n$ in \cite{Porter-Suciu-arx26}.
\end{remark}

\begin{corollary}
\label{cor:rudolph-splitting}
The Milnor number and the enhanced Milnor number of $L_n$ are
\[
   \mu(L_n)=4n\qquad\text{and}\qquad\lambda(L_n)=2n .
\]
So the two parts of Rudolph's splitting $\mu=\lambda+(\mu-\lambda)$ agree: the
links $L_n$ are \emph{balanced}.
\end{corollary}

\begin{proof}
The Milnor number is the first Betti number of the Milnor fiber, so
$\mu(L_n)=b_1(\Sigma_{2n-1,3})=4n$.  The enhanced Milnor number $\lambda$,
introduced in \cite{Rudolph-cmh87} and interpreted as a difference index in
\cite{Neumann-Rudolph-top90}, is additive under Murasugi sum, with
$\lambda(H^+)=0$ and $\lambda(H^-)=1$ for the positive and negative Hopf bands
\cite[pp.~84 and~94]{Neumann-Rudolph-top90}.  So $\lambda(L_n)$ is the number of
negative Hopf bands in the plumbing of Proposition~\ref{prop:monodromy}, which
is $2n$.  Alternatively, $L_n$ is amphicheiral, as conjugating the mirror image
of $\gamma_n$ by $\Delta$ gives a cyclic permutation of $\gamma_n$, and so
$\lambda(L_n)=\mu(L_n)-\lambda(L_n)$ by \cite[Ex.~4.4]{Rudolph-cmh87}.
\end{proof}

\subsection{Hyperbolicity and volumes}
\label{subsec:hyperbolic}

We show that the complements $M_n$ are hyperbolic, determine the asymptotics
of their volumes, and show that these volumes increase with $n$.

\begin{proposition}
\label{prop:menasco}
For every $n\ge 1$ the complement $M_n=S^3\setminus L_n$ is hyperbolic;
equivalently, the monodromy $h_n$ is pseudo-Anosov.
\end{proposition}

\begin{proof}
By Lemma~\ref{lem:alternating}, $L_n$ has a connected, reduced, prime,
alternating diagram $D_n$, so $L_n$ is non-split and prime
\cite[Thm.~1]{Menasco-top84}.  It is not a torus link: a torus link with three
components has type $(3a,3b)$, any two of its components have linking number
$ab$, and $ab=0$ only for the trivial link, which is split.  By Menasco's
theorem \cite[Cor.~2]{Menasco-top84}, a non-split, prime, alternating link
that is not a torus link is hyperbolic. Hence $M_n$ is hyperbolic for every $n$.  
As $M_n$ fibers over $S^1$ with monodromy $h_n$, this is equivalent to 
$h_n$ being pseudo-Anosov, by Thurston's hyperbolization theorem for 
fibered $3$-manifolds \cite[Thm.~0.1 and Prop.~2.6]{Thurston-fibered}.
\end{proof}

We now obtain all the $M_n$ from a single manifold.  Let
$U=K_1\cup K_2\cup K_3$, with $K_i=\{p_i\}\times S^1$, be the trivial closed
$3$-braid in the solid torus $\mathbb D\times S^1$ complementary to a braid
axis, the points $p_1,p_2,p_3$ lying in this order on a diameter of
$\mathbb D$.  Let $A\subset\mathbb D\times\{\theta_A\}$ be the boundary of a thin
neighborhood of the segment $\alpha$ from $p_2$ to $p_3$, and let
$B\subset\mathbb D\times\{\theta_B\}$ be the curve $\tau_\delta(A)$ in another
level disk, where $\tau_\delta$ is a Dehn twist about a round
circle $\delta$ enclosing $p_1$ and $p_2$, of either sign (see the proof of
Theorem~\ref{thm:N-is-D}).

\begin{proposition}
\label{prop:dehnfill}
Let $N\coloneqq S^3\setminus(U\cup A\cup B)$.  For every $n\in\Z$, the complement
of $\widehat{\beta_n}$, which is $M_n$ for $n\ge1$, is obtained from $N$ by Dehn
filling the cusps of $A$ and $B$, along the slopes $-\tfrac1n$ on $A$ and
$+\tfrac1n$ on $B$ \textup{(}the meridians for $n=0$\textup{)}.
\end{proposition}

\begin{proof}
Write $\beta_n=\sigma_1^2\cdot\sigma_2^{2n}\cdot\sigma_1^{-2}\cdot
\sigma_2^{-2n}$, and let $A$ and $B$ be crossing circles around the strands in
the positions $2$ and $3$, at the levels of the blocks $\sigma_2^{2n}$ and
$\sigma_2^{-2n}$.  Surgery with coefficient $-1/m$ on a crossing circle inserts
$m$ positive full twists on the two strands through its disk
\cite[Ex.~6.7.3]{Thurston-notes}.  So $\widehat{\beta_n}$ is obtained by
$-1/n$ surgery on $A$ and $+1/n$ surgery on $B$ from the closure of
$\sigma_1^2\cdot1\cdot\sigma_1^{-2}\cdot1=1$.  A level-preserving isotopy, fixed
near the level of $A$, carries this closed braid to $U$.  At the level of $B$, it
undoes $\sigma_1^{\pm2}$, that is, a full turn of a disk containing $p_1$ and
$p_2$; so it carries $B$ to $\tau_\delta(A)$.
\end{proof}

We now identify $N$ with $D$, with branch component $K_1$ and pairs
of lifts $\{K_2,K_3\}$ and $\{A,B\}$.

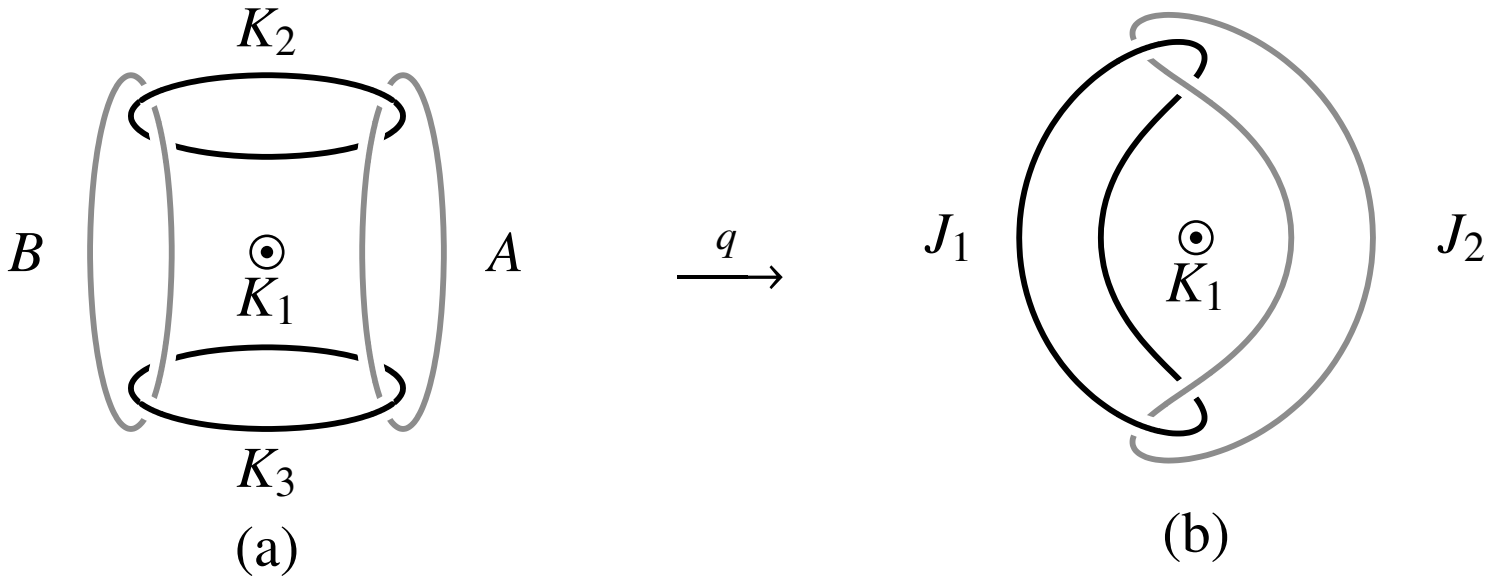
\begin{figure}[ht]
\centering
\begin{tikzpicture}[scale=0.9, line width=1.1pt, line cap=round, line join=round,
    halo/.style={draw=white, line width=4.5pt, line cap=butt}, gr/.style={black!45},
    baseline=(current bounding box.center)]
  \draw[preaction={halo}] (0.000,1.300) -- (0.035,1.300) -- (0.070,1.299) -- (0.105,1.298) -- (0.139,1.297) -- (0.174,1.295) -- (0.208,1.293) -- (0.242,1.291) -- (0.276,1.288) -- (0.309,1.285) -- (0.342,1.282) -- (0.375,1.278) -- (0.407,1.274) -- (0.438,1.270) -- (0.469,1.265) -- (0.500,1.260) -- (0.530,1.254) -- (0.559,1.249) -- (0.588,1.243) -- (0.616,1.236) -- (0.643,1.230) -- (0.669,1.223) -- (0.695,1.216) -- (0.719,1.208) -- (0.743,1.201) -- (0.766,1.193) -- (0.788,1.185) -- (0.809,1.176) -- (0.829,1.168) -- (0.848,1.159) -- (0.866,1.150) -- (0.883,1.141) -- (0.899,1.132) -- (0.914,1.122) -- (0.927,1.112) -- (0.940,1.103) -- (0.951,1.093) -- (0.961,1.083) -- (0.970,1.073) -- (0.978,1.062) -- (0.985,1.052) -- (0.990,1.042) -- (0.995,1.031) -- (0.998,1.021) -- (0.999,1.010) -- (1.000,1.000) -- (0.999,0.990) -- (0.998,0.979) -- (0.995,0.969) -- (0.990,0.958) -- (0.985,0.948) -- (0.978,0.938) -- (0.970,0.927) -- (0.961,0.917) -- (0.951,0.907) -- (0.940,0.897) -- (0.927,0.888) -- (0.914,0.878) -- (0.899,0.868) -- (0.883,0.859) -- (0.866,0.850) -- (0.848,0.841) -- (0.829,0.832) -- (0.809,0.824) -- (0.788,0.815) -- (0.766,0.807) -- (0.743,0.799) -- (0.719,0.792) -- (0.695,0.784) -- (0.669,0.777) -- (0.643,0.770) -- (0.616,0.764) -- (0.588,0.757) -- (0.559,0.751) -- (0.530,0.746) -- (0.500,0.740) -- (0.469,0.735) -- (0.438,0.730) -- (0.407,0.726) -- (0.375,0.722) -- (0.342,0.718) -- (0.309,0.715) -- (0.276,0.712) -- (0.242,0.709) -- (0.208,0.707) -- (0.174,0.705) -- (0.139,0.703) -- (0.105,0.702) -- (0.070,0.701) -- (0.035,0.700) -- (0.000,0.700) -- (-0.035,0.700) -- (-0.070,0.701) -- (-0.105,0.702) -- (-0.139,0.703) -- (-0.174,0.705) -- (-0.208,0.707) -- (-0.242,0.709) -- (-0.276,0.712) -- (-0.309,0.715) -- (-0.342,0.718) -- (-0.375,0.722) -- (-0.407,0.726) -- (-0.438,0.730) -- (-0.469,0.735) -- (-0.500,0.740) -- (-0.530,0.746) -- (-0.559,0.751) -- (-0.588,0.757) -- (-0.616,0.764) -- (-0.643,0.770) -- (-0.669,0.777) -- (-0.695,0.784) -- (-0.719,0.792) -- (-0.743,0.799) -- (-0.766,0.807) -- (-0.788,0.815) -- (-0.809,0.824) -- (-0.829,0.832) -- (-0.848,0.841) -- (-0.866,0.850) -- (-0.883,0.859) -- (-0.899,0.868) -- (-0.914,0.878) -- (-0.927,0.888) -- (-0.940,0.897) -- (-0.951,0.907) -- (-0.961,0.917) -- (-0.970,0.927) -- (-0.978,0.938) -- (-0.985,0.948) -- (-0.990,0.958) -- (-0.995,0.969) -- (-0.998,0.979) -- (-0.999,0.990) -- (-1.000,1.000) -- (-0.999,1.010) -- (-0.998,1.021) -- (-0.995,1.031) -- (-0.990,1.042) -- (-0.985,1.052) -- (-0.978,1.062) -- (-0.970,1.073) -- (-0.961,1.083) -- (-0.951,1.093) -- (-0.940,1.103) -- (-0.927,1.112) -- (-0.914,1.122) -- (-0.899,1.132) -- (-0.883,1.141) -- (-0.866,1.150) -- (-0.848,1.159) -- (-0.829,1.168) -- (-0.809,1.176) -- (-0.788,1.185) -- (-0.766,1.193) -- (-0.743,1.201) -- (-0.719,1.208) -- (-0.695,1.216) -- (-0.669,1.223) -- (-0.643,1.230) -- (-0.616,1.236) -- (-0.588,1.243) -- (-0.559,1.249) -- (-0.530,1.254) -- (-0.500,1.260) -- (-0.469,1.265) -- (-0.438,1.270) -- (-0.407,1.274) -- (-0.375,1.278) -- (-0.342,1.282) -- (-0.309,1.285) -- (-0.276,1.288) -- (-0.242,1.291) -- (-0.208,1.293) -- (-0.174,1.295) -- (-0.139,1.297) -- (-0.105,1.298) -- (-0.070,1.299) -- (-0.035,1.300) -- cycle;
  \draw[preaction={halo}] (-0.000,-1.300) -- (-0.035,-1.300) -- (-0.070,-1.299) -- (-0.105,-1.298) -- (-0.139,-1.297) -- (-0.174,-1.295) -- (-0.208,-1.293) -- (-0.242,-1.291) -- (-0.276,-1.288) -- (-0.309,-1.285) -- (-0.342,-1.282) -- (-0.375,-1.278) -- (-0.407,-1.274) -- (-0.438,-1.270) -- (-0.469,-1.265) -- (-0.500,-1.260) -- (-0.530,-1.254) -- (-0.559,-1.249) -- (-0.588,-1.243) -- (-0.616,-1.236) -- (-0.643,-1.230) -- (-0.669,-1.223) -- (-0.695,-1.216) -- (-0.719,-1.208) -- (-0.743,-1.201) -- (-0.766,-1.193) -- (-0.788,-1.185) -- (-0.809,-1.176) -- (-0.829,-1.168) -- (-0.848,-1.159) -- (-0.866,-1.150) -- (-0.883,-1.141) -- (-0.899,-1.132) -- (-0.914,-1.122) -- (-0.927,-1.112) -- (-0.940,-1.103) -- (-0.951,-1.093) -- (-0.961,-1.083) -- (-0.970,-1.073) -- (-0.978,-1.062) -- (-0.985,-1.052) -- (-0.990,-1.042) -- (-0.995,-1.031) -- (-0.998,-1.021) -- (-0.999,-1.010) -- (-1.000,-1.000) -- (-0.999,-0.990) -- (-0.998,-0.979) -- (-0.995,-0.969) -- (-0.990,-0.958) -- (-0.985,-0.948) -- (-0.978,-0.938) -- (-0.970,-0.927) -- (-0.961,-0.917) -- (-0.951,-0.907) -- (-0.940,-0.897) -- (-0.927,-0.888) -- (-0.914,-0.878) -- (-0.899,-0.868) -- (-0.883,-0.859) -- (-0.866,-0.850) -- (-0.848,-0.841) -- (-0.829,-0.832) -- (-0.809,-0.824) -- (-0.788,-0.815) -- (-0.766,-0.807) -- (-0.743,-0.799) -- (-0.719,-0.792) -- (-0.695,-0.784) -- (-0.669,-0.777) -- (-0.643,-0.770) -- (-0.616,-0.764) -- (-0.588,-0.757) -- (-0.559,-0.751) -- (-0.530,-0.746) -- (-0.500,-0.740) -- (-0.469,-0.735) -- (-0.438,-0.730) -- (-0.407,-0.726) -- (-0.375,-0.722) -- (-0.342,-0.718) -- (-0.309,-0.715) -- (-0.276,-0.712) -- (-0.242,-0.709) -- (-0.208,-0.707) -- (-0.174,-0.705) -- (-0.139,-0.703) -- (-0.105,-0.702) -- (-0.070,-0.701) -- (-0.035,-0.700) -- (-0.000,-0.700) -- (0.035,-0.700) -- (0.070,-0.701) -- (0.105,-0.702) -- (0.139,-0.703) -- (0.174,-0.705) -- (0.208,-0.707) -- (0.242,-0.709) -- (0.276,-0.712) -- (0.309,-0.715) -- (0.342,-0.718) -- (0.375,-0.722) -- (0.407,-0.726) -- (0.438,-0.730) -- (0.469,-0.735) -- (0.500,-0.740) -- (0.530,-0.746) -- (0.559,-0.751) -- (0.588,-0.757) -- (0.616,-0.764) -- (0.643,-0.770) -- (0.669,-0.777) -- (0.695,-0.784) -- (0.719,-0.792) -- (0.743,-0.799) -- (0.766,-0.807) -- (0.788,-0.815) -- (0.809,-0.824) -- (0.829,-0.832) -- (0.848,-0.841) -- (0.866,-0.850) -- (0.883,-0.859) -- (0.899,-0.868) -- (0.914,-0.878) -- (0.927,-0.888) -- (0.940,-0.897) -- (0.951,-0.907) -- (0.961,-0.917) -- (0.970,-0.927) -- (0.978,-0.938) -- (0.985,-0.948) -- (0.990,-0.958) -- (0.995,-0.969) -- (0.998,-0.979) -- (0.999,-0.990) -- (1.000,-1.000) -- (0.999,-1.010) -- (0.998,-1.021) -- (0.995,-1.031) -- (0.990,-1.042) -- (0.985,-1.052) -- (0.978,-1.062) -- (0.970,-1.073) -- (0.961,-1.083) -- (0.951,-1.093) -- (0.940,-1.103) -- (0.927,-1.112) -- (0.914,-1.122) -- (0.899,-1.132) -- (0.883,-1.141) -- (0.866,-1.150) -- (0.848,-1.159) -- (0.829,-1.168) -- (0.809,-1.176) -- (0.788,-1.185) -- (0.766,-1.193) -- (0.743,-1.201) -- (0.719,-1.208) -- (0.695,-1.216) -- (0.669,-1.223) -- (0.643,-1.230) -- (0.616,-1.236) -- (0.588,-1.243) -- (0.559,-1.249) -- (0.530,-1.254) -- (0.500,-1.260) -- (0.469,-1.265) -- (0.438,-1.270) -- (0.407,-1.274) -- (0.375,-1.278) -- (0.342,-1.282) -- (0.309,-1.285) -- (0.276,-1.288) -- (0.242,-1.291) -- (0.208,-1.293) -- (0.174,-1.295) -- (0.139,-1.297) -- (0.105,-1.298) -- (0.070,-1.299) -- (0.035,-1.300) -- cycle;
  \draw[preaction={halo}, gr] (1.300,0.000) -- (1.300,0.045) -- (1.299,0.091) -- (1.298,0.136) -- (1.297,0.181) -- (1.295,0.226) -- (1.293,0.270) -- (1.291,0.314) -- (1.288,0.358) -- (1.285,0.402) -- (1.282,0.445) -- (1.278,0.487) -- (1.274,0.529) -- (1.270,0.570) -- (1.265,0.610) -- (1.260,0.650) -- (1.254,0.689) -- (1.249,0.727) -- (1.243,0.764) -- (1.236,0.800) -- (1.230,0.836) -- (1.223,0.870) -- (1.216,0.903) -- (1.208,0.935) -- (1.201,0.966) -- (1.193,0.996) -- (1.185,1.024) -- (1.176,1.052) -- (1.168,1.078) -- (1.159,1.102) -- (1.150,1.126) -- (1.141,1.148) -- (1.132,1.168) -- (1.122,1.188) -- (1.112,1.205) -- (1.103,1.222) -- (1.093,1.236) -- (1.083,1.250) -- (1.073,1.261) -- (1.062,1.272) -- (1.052,1.280) -- (1.042,1.287) -- (1.031,1.293) -- (1.021,1.297) -- (1.010,1.299) -- (1.000,1.300) -- (0.990,1.299) -- (0.979,1.297) -- (0.969,1.293) -- (0.958,1.287) -- (0.948,1.280) -- (0.938,1.272) -- (0.927,1.261) -- (0.917,1.250) -- (0.907,1.236) -- (0.897,1.222) -- (0.888,1.205) -- (0.878,1.188) -- (0.868,1.168) -- (0.859,1.148) -- (0.850,1.126) -- (0.841,1.102) -- (0.832,1.078) -- (0.824,1.052) -- (0.815,1.024) -- (0.807,0.996) -- (0.799,0.966) -- (0.792,0.935) -- (0.784,0.903) -- (0.777,0.870) -- (0.770,0.836) -- (0.764,0.800) -- (0.757,0.764) -- (0.751,0.727) -- (0.746,0.689) -- (0.740,0.650) -- (0.735,0.610) -- (0.730,0.570) -- (0.726,0.529) -- (0.722,0.487) -- (0.718,0.445) -- (0.715,0.402) -- (0.712,0.358) -- (0.709,0.314) -- (0.707,0.270) -- (0.705,0.226) -- (0.703,0.181) -- (0.702,0.136) -- (0.701,0.091) -- (0.700,0.045) -- (0.700,0.000) -- (0.700,-0.045) -- (0.701,-0.091) -- (0.702,-0.136) -- (0.703,-0.181) -- (0.705,-0.226) -- (0.707,-0.270) -- (0.709,-0.314) -- (0.712,-0.358) -- (0.715,-0.402) -- (0.718,-0.445) -- (0.722,-0.487) -- (0.726,-0.529) -- (0.730,-0.570) -- (0.735,-0.610) -- (0.740,-0.650) -- (0.746,-0.689) -- (0.751,-0.727) -- (0.757,-0.764) -- (0.764,-0.800) -- (0.770,-0.836) -- (0.777,-0.870) -- (0.784,-0.903) -- (0.792,-0.935) -- (0.799,-0.966) -- (0.807,-0.996) -- (0.815,-1.024) -- (0.824,-1.052) -- (0.832,-1.078) -- (0.841,-1.102) -- (0.850,-1.126) -- (0.859,-1.148) -- (0.868,-1.168) -- (0.878,-1.188) -- (0.888,-1.205) -- (0.897,-1.222) -- (0.907,-1.236) -- (0.917,-1.250) -- (0.927,-1.261) -- (0.938,-1.272) -- (0.948,-1.280) -- (0.958,-1.287) -- (0.969,-1.293) -- (0.979,-1.297) -- (0.990,-1.299) -- (1.000,-1.300) -- (1.010,-1.299) -- (1.021,-1.297) -- (1.031,-1.293) -- (1.042,-1.287) -- (1.052,-1.280) -- (1.062,-1.272) -- (1.073,-1.261) -- (1.083,-1.250) -- (1.093,-1.236) -- (1.103,-1.222) -- (1.112,-1.205) -- (1.122,-1.188) -- (1.132,-1.168) -- (1.141,-1.148) -- (1.150,-1.126) -- (1.159,-1.102) -- (1.168,-1.078) -- (1.176,-1.052) -- (1.185,-1.024) -- (1.193,-0.996) -- (1.201,-0.966) -- (1.208,-0.935) -- (1.216,-0.903) -- (1.223,-0.870) -- (1.230,-0.836) -- (1.236,-0.800) -- (1.243,-0.764) -- (1.249,-0.727) -- (1.254,-0.689) -- (1.260,-0.650) -- (1.265,-0.610) -- (1.270,-0.570) -- (1.274,-0.529) -- (1.278,-0.487) -- (1.282,-0.445) -- (1.285,-0.402) -- (1.288,-0.358) -- (1.291,-0.314) -- (1.293,-0.270) -- (1.295,-0.226) -- (1.297,-0.181) -- (1.298,-0.136) -- (1.299,-0.091) -- (1.300,-0.045) -- cycle;
  \draw[preaction={halo}, gr] (-1.300,-0.000) -- (-1.300,-0.045) -- (-1.299,-0.091) -- (-1.298,-0.136) -- (-1.297,-0.181) -- (-1.295,-0.226) -- (-1.293,-0.270) -- (-1.291,-0.314) -- (-1.288,-0.358) -- (-1.285,-0.402) -- (-1.282,-0.445) -- (-1.278,-0.487) -- (-1.274,-0.529) -- (-1.270,-0.570) -- (-1.265,-0.610) -- (-1.260,-0.650) -- (-1.254,-0.689) -- (-1.249,-0.727) -- (-1.243,-0.764) -- (-1.236,-0.800) -- (-1.230,-0.836) -- (-1.223,-0.870) -- (-1.216,-0.903) -- (-1.208,-0.935) -- (-1.201,-0.966) -- (-1.193,-0.996) -- (-1.185,-1.024) -- (-1.176,-1.052) -- (-1.168,-1.078) -- (-1.159,-1.102) -- (-1.150,-1.126) -- (-1.141,-1.148) -- (-1.132,-1.168) -- (-1.122,-1.188) -- (-1.112,-1.205) -- (-1.103,-1.222) -- (-1.093,-1.236) -- (-1.083,-1.250) -- (-1.073,-1.261) -- (-1.062,-1.272) -- (-1.052,-1.280) -- (-1.042,-1.287) -- (-1.031,-1.293) -- (-1.021,-1.297) -- (-1.010,-1.299) -- (-1.000,-1.300) -- (-0.990,-1.299) -- (-0.979,-1.297) -- (-0.969,-1.293) -- (-0.958,-1.287) -- (-0.948,-1.280) -- (-0.938,-1.272) -- (-0.927,-1.261) -- (-0.917,-1.250) -- (-0.907,-1.236) -- (-0.897,-1.222) -- (-0.888,-1.205) -- (-0.878,-1.188) -- (-0.868,-1.168) -- (-0.859,-1.148) -- (-0.850,-1.126) -- (-0.841,-1.102) -- (-0.832,-1.078) -- (-0.824,-1.052) -- (-0.815,-1.024) -- (-0.807,-0.996) -- (-0.799,-0.966) -- (-0.792,-0.935) -- (-0.784,-0.903) -- (-0.777,-0.870) -- (-0.770,-0.836) -- (-0.764,-0.800) -- (-0.757,-0.764) -- (-0.751,-0.727) -- (-0.746,-0.689) -- (-0.740,-0.650) -- (-0.735,-0.610) -- (-0.730,-0.570) -- (-0.726,-0.529) -- (-0.722,-0.487) -- (-0.718,-0.445) -- (-0.715,-0.402) -- (-0.712,-0.358) -- (-0.709,-0.314) -- (-0.707,-0.270) -- (-0.705,-0.226) -- (-0.703,-0.181) -- (-0.702,-0.136) -- (-0.701,-0.091) -- (-0.700,-0.045) -- (-0.700,-0.000) -- (-0.700,0.045) -- (-0.701,0.091) -- (-0.702,0.136) -- (-0.703,0.181) -- (-0.705,0.226) -- (-0.707,0.270) -- (-0.709,0.314) -- (-0.712,0.358) -- (-0.715,0.402) -- (-0.718,0.445) -- (-0.722,0.487) -- (-0.726,0.529) -- (-0.730,0.570) -- (-0.735,0.610) -- (-0.740,0.650) -- (-0.746,0.689) -- (-0.751,0.727) -- (-0.757,0.764) -- (-0.764,0.800) -- (-0.770,0.836) -- (-0.777,0.870) -- (-0.784,0.903) -- (-0.792,0.935) -- (-0.799,0.966) -- (-0.807,0.996) -- (-0.815,1.024) -- (-0.824,1.052) -- (-0.832,1.078) -- (-0.841,1.102) -- (-0.850,1.126) -- (-0.859,1.148) -- (-0.868,1.168) -- (-0.878,1.188) -- (-0.888,1.205) -- (-0.897,1.222) -- (-0.907,1.236) -- (-0.917,1.250) -- (-0.927,1.261) -- (-0.938,1.272) -- (-0.948,1.280) -- (-0.958,1.287) -- (-0.969,1.293) -- (-0.979,1.297) -- (-0.990,1.299) -- (-1.000,1.300) -- (-1.010,1.299) -- (-1.021,1.297) -- (-1.031,1.293) -- (-1.042,1.287) -- (-1.052,1.280) -- (-1.062,1.272) -- (-1.073,1.261) -- (-1.083,1.250) -- (-1.093,1.236) -- (-1.103,1.222) -- (-1.112,1.205) -- (-1.122,1.188) -- (-1.132,1.168) -- (-1.141,1.148) -- (-1.150,1.126) -- (-1.159,1.102) -- (-1.168,1.078) -- (-1.176,1.052) -- (-1.185,1.024) -- (-1.193,0.996) -- (-1.201,0.966) -- (-1.208,0.935) -- (-1.216,0.903) -- (-1.223,0.870) -- (-1.230,0.836) -- (-1.236,0.800) -- (-1.243,0.764) -- (-1.249,0.727) -- (-1.254,0.689) -- (-1.260,0.650) -- (-1.265,0.610) -- (-1.270,0.570) -- (-1.274,0.529) -- (-1.278,0.487) -- (-1.282,0.445) -- (-1.285,0.402) -- (-1.288,0.358) -- (-1.291,0.314) -- (-1.293,0.270) -- (-1.295,0.226) -- (-1.297,0.181) -- (-1.298,0.136) -- (-1.299,0.091) -- (-1.300,0.045) -- cycle;
  \draw[preaction={halo}] (0.777,1.189) -- (0.783,1.187) -- (0.788,1.185) -- (0.793,1.183) -- (0.799,1.181) -- (0.804,1.178) -- (0.809,1.176) -- (0.814,1.174) -- (0.819,1.172) -- (0.824,1.170) -- (0.829,1.168) -- (0.834,1.166) -- (0.839,1.163) -- (0.843,1.161) -- (0.848,1.159) -- (0.853,1.157) -- (0.857,1.155) -- (0.862,1.152) -- (0.866,1.150) -- (0.870,1.148) -- (0.875,1.145) -- (0.879,1.143) -- (0.883,1.141) -- (0.887,1.139) -- (0.891,1.136) -- (0.895,1.134) -- (0.899,1.132) -- (0.903,1.129) -- (0.906,1.127) -- (0.910,1.124) -- (0.914,1.122) -- (0.917,1.120) -- (0.921,1.117);
  \draw[preaction={halo}, gr] (0.795,0.951) -- (0.793,0.943) -- (0.792,0.935) -- (0.790,0.927) -- (0.788,0.919) -- (0.786,0.911) -- (0.784,0.903) -- (0.782,0.895) -- (0.781,0.887) -- (0.779,0.878) -- (0.777,0.870) -- (0.775,0.861) -- (0.774,0.853) -- (0.772,0.844) -- (0.770,0.836) -- (0.769,0.827) -- (0.767,0.818) -- (0.765,0.809) -- (0.764,0.800) -- (0.762,0.791) -- (0.760,0.782) -- (0.759,0.773) -- (0.757,0.764) -- (0.756,0.755) -- (0.754,0.746) -- (0.753,0.736) -- (0.751,0.727) -- (0.750,0.718) -- (0.748,0.708) -- (0.747,0.698) -- (0.746,0.689) -- (0.744,0.679) -- (0.743,0.670);
  \draw[preaction={halo}, gr] (-0.743,0.670) -- (-0.744,0.679) -- (-0.746,0.689) -- (-0.747,0.698) -- (-0.748,0.708) -- (-0.750,0.718) -- (-0.751,0.727) -- (-0.753,0.736) -- (-0.754,0.746) -- (-0.756,0.755) -- (-0.757,0.764) -- (-0.759,0.773) -- (-0.760,0.782) -- (-0.762,0.791) -- (-0.764,0.800) -- (-0.765,0.809) -- (-0.767,0.818) -- (-0.769,0.827) -- (-0.770,0.836) -- (-0.772,0.844) -- (-0.774,0.853) -- (-0.775,0.861) -- (-0.777,0.870) -- (-0.779,0.878) -- (-0.781,0.887) -- (-0.782,0.895) -- (-0.784,0.903) -- (-0.786,0.911) -- (-0.788,0.919) -- (-0.790,0.927) -- (-0.792,0.935) -- (-0.793,0.943) -- (-0.795,0.951);
  \draw[preaction={halo}] (-0.921,1.117) -- (-0.917,1.120) -- (-0.914,1.122) -- (-0.910,1.124) -- (-0.906,1.127) -- (-0.903,1.129) -- (-0.899,1.132) -- (-0.895,1.134) -- (-0.891,1.136) -- (-0.887,1.139) -- (-0.883,1.141) -- (-0.879,1.143) -- (-0.875,1.145) -- (-0.870,1.148) -- (-0.866,1.150) -- (-0.862,1.152) -- (-0.857,1.155) -- (-0.853,1.157) -- (-0.848,1.159) -- (-0.843,1.161) -- (-0.839,1.163) -- (-0.834,1.166) -- (-0.829,1.168) -- (-0.824,1.170) -- (-0.819,1.172) -- (-0.814,1.174) -- (-0.809,1.176) -- (-0.804,1.178) -- (-0.799,1.181) -- (-0.793,1.183) -- (-0.788,1.185) -- (-0.783,1.187) -- (-0.777,1.189);
  \draw[preaction={halo}, gr] (0.743,-0.670) -- (0.744,-0.679) -- (0.746,-0.689) -- (0.747,-0.698) -- (0.748,-0.708) -- (0.750,-0.718) -- (0.751,-0.727) -- (0.753,-0.736) -- (0.754,-0.746) -- (0.756,-0.755) -- (0.757,-0.764) -- (0.759,-0.773) -- (0.760,-0.782) -- (0.762,-0.791) -- (0.764,-0.800) -- (0.765,-0.809) -- (0.767,-0.818) -- (0.769,-0.827) -- (0.770,-0.836) -- (0.772,-0.844) -- (0.774,-0.853) -- (0.775,-0.861) -- (0.777,-0.870) -- (0.779,-0.878) -- (0.781,-0.887) -- (0.782,-0.895) -- (0.784,-0.903) -- (0.786,-0.911) -- (0.788,-0.919) -- (0.790,-0.927) -- (0.792,-0.935) -- (0.793,-0.943) -- (0.795,-0.951);
  \draw[preaction={halo}] (0.921,-1.117) -- (0.917,-1.120) -- (0.914,-1.122) -- (0.910,-1.124) -- (0.906,-1.127) -- (0.903,-1.129) -- (0.899,-1.132) -- (0.895,-1.134) -- (0.891,-1.136) -- (0.887,-1.139) -- (0.883,-1.141) -- (0.879,-1.143) -- (0.875,-1.145) -- (0.870,-1.148) -- (0.866,-1.150) -- (0.862,-1.152) -- (0.857,-1.155) -- (0.853,-1.157) -- (0.848,-1.159) -- (0.843,-1.161) -- (0.839,-1.163) -- (0.834,-1.166) -- (0.829,-1.168) -- (0.824,-1.170) -- (0.819,-1.172) -- (0.814,-1.174) -- (0.809,-1.176) -- (0.804,-1.178) -- (0.799,-1.181) -- (0.793,-1.183) -- (0.788,-1.185) -- (0.783,-1.187) -- (0.777,-1.189);
  \draw[preaction={halo}] (-0.777,-1.189) -- (-0.783,-1.187) -- (-0.788,-1.185) -- (-0.793,-1.183) -- (-0.799,-1.181) -- (-0.804,-1.178) -- (-0.809,-1.176) -- (-0.814,-1.174) -- (-0.819,-1.172) -- (-0.824,-1.170) -- (-0.829,-1.168) -- (-0.834,-1.166) -- (-0.839,-1.163) -- (-0.843,-1.161) -- (-0.848,-1.159) -- (-0.853,-1.157) -- (-0.857,-1.155) -- (-0.862,-1.152) -- (-0.866,-1.150) -- (-0.870,-1.148) -- (-0.875,-1.145) -- (-0.879,-1.143) -- (-0.883,-1.141) -- (-0.887,-1.139) -- (-0.891,-1.136) -- (-0.895,-1.134) -- (-0.899,-1.132) -- (-0.903,-1.129) -- (-0.906,-1.127) -- (-0.910,-1.124) -- (-0.914,-1.122) -- (-0.917,-1.120) -- (-0.921,-1.117);
  \draw[preaction={halo}, gr] (-0.795,-0.951) -- (-0.793,-0.943) -- (-0.792,-0.935) -- (-0.790,-0.927) -- (-0.788,-0.919) -- (-0.786,-0.911) -- (-0.784,-0.903) -- (-0.782,-0.895) -- (-0.781,-0.887) -- (-0.779,-0.878) -- (-0.777,-0.870) -- (-0.775,-0.861) -- (-0.774,-0.853) -- (-0.772,-0.844) -- (-0.770,-0.836) -- (-0.769,-0.827) -- (-0.767,-0.818) -- (-0.765,-0.809) -- (-0.764,-0.800) -- (-0.762,-0.791) -- (-0.760,-0.782) -- (-0.759,-0.773) -- (-0.757,-0.764) -- (-0.756,-0.755) -- (-0.754,-0.746) -- (-0.753,-0.736) -- (-0.751,-0.727) -- (-0.750,-0.718) -- (-0.748,-0.708) -- (-0.747,-0.698) -- (-0.746,-0.689) -- (-0.744,-0.679) -- (-0.743,-0.670);
  \fill (0,0) circle (1.3pt); \draw[line width=0.5pt] (0,0) circle (3.4pt);
  \node at (0.00,1.62) {$K_2$};
  \node at (0.00,-1.62) {$K_3$};
  \node at (1.75,0.00) {$A$};
  \node at (-1.78,0.00) {$B$};
  \node at (0.00,-0.36) {$K_1$};
  \node at (0,-2.2) {(a)};
\end{tikzpicture}
\qquad$\xrightarrow{\ \ q\ \ }$\qquad
\begin{tikzpicture}[scale=0.9, line width=1.1pt, line cap=round, line join=round,
    halo/.style={draw=white, line width=4.5pt, line cap=butt}, gr/.style={black!45},
    baseline=(current bounding box.center)]
  \draw[preaction={halo}] (-1.300,0.000) -- (-1.298,0.070) -- (-1.294,0.139) -- (-1.286,0.208) -- (-1.275,0.277) -- (-1.261,0.344) -- (-1.244,0.411) -- (-1.224,0.476) -- (-1.202,0.539) -- (-1.177,0.601) -- (-1.150,0.661) -- (-1.121,0.719) -- (-1.090,0.775) -- (-1.057,0.829) -- (-1.022,0.880) -- (-0.987,0.929) -- (-0.949,0.976) -- (-0.911,1.021) -- (-0.872,1.063) -- (-0.832,1.102) -- (-0.792,1.139) -- (-0.752,1.174) -- (-0.711,1.206) -- (-0.670,1.236) -- (-0.630,1.264) -- (-0.590,1.289) -- (-0.550,1.312) -- (-0.511,1.333) -- (-0.472,1.352) -- (-0.435,1.369) -- (-0.398,1.384) -- (-0.362,1.397) -- (-0.327,1.408) -- (-0.293,1.417) -- (-0.261,1.424) -- (-0.230,1.430) -- (-0.200,1.435) -- (-0.171,1.438) -- (-0.144,1.439) -- (-0.119,1.439) -- (-0.095,1.438) -- (-0.073,1.435) -- (-0.052,1.432) -- (-0.033,1.427) -- (-0.016,1.421) -- (0.000,1.414) -- (0.014,1.406) -- (0.026,1.398) -- (0.037,1.388) -- (0.045,1.377) -- (0.052,1.366) -- (0.057,1.354) -- (0.061,1.341) -- (0.062,1.327) -- (0.062,1.313) -- (0.060,1.298) -- (0.056,1.282) -- (0.050,1.266) -- (0.043,1.249) -- (0.034,1.232) -- (0.023,1.213) -- (0.010,1.194) -- (-0.005,1.175) -- (-0.021,1.154) -- (-0.039,1.133) -- (-0.058,1.111) -- (-0.079,1.088) -- (-0.102,1.065) -- (-0.126,1.040) -- (-0.152,1.014) -- (-0.179,0.987) -- (-0.208,0.959) -- (-0.238,0.929) -- (-0.269,0.897) -- (-0.301,0.864) -- (-0.333,0.829) -- (-0.367,0.791) -- (-0.401,0.752) -- (-0.434,0.710) -- (-0.468,0.665) -- (-0.501,0.618) -- (-0.533,0.567) -- (-0.564,0.514) -- (-0.593,0.458) -- (-0.619,0.399) -- (-0.643,0.337) -- (-0.663,0.273) -- (-0.679,0.207) -- (-0.690,0.139) -- (-0.698,0.070) -- (-0.700,0.000) -- (-0.698,-0.070) -- (-0.690,-0.139) -- (-0.679,-0.207) -- (-0.663,-0.273) -- (-0.643,-0.337) -- (-0.619,-0.399) -- (-0.593,-0.458) -- (-0.564,-0.514) -- (-0.533,-0.567) -- (-0.501,-0.618) -- (-0.468,-0.665) -- (-0.434,-0.710) -- (-0.401,-0.752) -- (-0.367,-0.791) -- (-0.333,-0.829) -- (-0.301,-0.864) -- (-0.269,-0.897) -- (-0.238,-0.929) -- (-0.208,-0.959) -- (-0.179,-0.987) -- (-0.152,-1.014) -- (-0.126,-1.040) -- (-0.102,-1.065) -- (-0.079,-1.088) -- (-0.058,-1.111) -- (-0.039,-1.133) -- (-0.021,-1.154) -- (-0.005,-1.175) -- (0.010,-1.194) -- (0.023,-1.213) -- (0.034,-1.232) -- (0.043,-1.249) -- (0.050,-1.266) -- (0.056,-1.282) -- (0.060,-1.298) -- (0.062,-1.313) -- (0.062,-1.327) -- (0.061,-1.341) -- (0.057,-1.354) -- (0.052,-1.366) -- (0.045,-1.377) -- (0.037,-1.388) -- (0.026,-1.398) -- (0.014,-1.406) -- (0.000,-1.414) -- (-0.016,-1.421) -- (-0.033,-1.427) -- (-0.052,-1.432) -- (-0.073,-1.435) -- (-0.095,-1.438) -- (-0.119,-1.439) -- (-0.144,-1.439) -- (-0.171,-1.438) -- (-0.200,-1.435) -- (-0.230,-1.430) -- (-0.261,-1.424) -- (-0.293,-1.417) -- (-0.327,-1.408) -- (-0.362,-1.397) -- (-0.398,-1.384) -- (-0.435,-1.369) -- (-0.472,-1.352) -- (-0.511,-1.333) -- (-0.550,-1.312) -- (-0.590,-1.289) -- (-0.630,-1.264) -- (-0.670,-1.236) -- (-0.711,-1.206) -- (-0.752,-1.174) -- (-0.792,-1.139) -- (-0.832,-1.102) -- (-0.872,-1.063) -- (-0.911,-1.021) -- (-0.949,-0.976) -- (-0.987,-0.929) -- (-1.022,-0.880) -- (-1.057,-0.829) -- (-1.090,-0.775) -- (-1.121,-0.719) -- (-1.150,-0.661) -- (-1.177,-0.601) -- (-1.202,-0.539) -- (-1.224,-0.476) -- (-1.244,-0.411) -- (-1.261,-0.344) -- (-1.275,-0.277) -- (-1.286,-0.208) -- (-1.294,-0.139) -- (-1.298,-0.070) -- cycle;
  \draw[preaction={halo}, gr] (1.300,0.000) -- (1.297,0.091) -- (1.290,0.181) -- (1.277,0.270) -- (1.260,0.358) -- (1.237,0.445) -- (1.211,0.529) -- (1.180,0.611) -- (1.145,0.690) -- (1.107,0.767) -- (1.065,0.840) -- (1.021,0.910) -- (0.974,0.977) -- (0.925,1.040) -- (0.874,1.099) -- (0.822,1.155) -- (0.768,1.208) -- (0.713,1.256) -- (0.658,1.302) -- (0.603,1.344) -- (0.548,1.382) -- (0.492,1.418) -- (0.438,1.450) -- (0.383,1.479) -- (0.330,1.505) -- (0.277,1.529) -- (0.226,1.550) -- (0.176,1.568) -- (0.127,1.584) -- (0.080,1.598) -- (0.034,1.609) -- (-0.010,1.618) -- (-0.052,1.626) -- (-0.093,1.631) -- (-0.131,1.635) -- (-0.168,1.637) -- (-0.203,1.638) -- (-0.235,1.637) -- (-0.266,1.634) -- (-0.295,1.631) -- (-0.321,1.626) -- (-0.345,1.620) -- (-0.368,1.613) -- (-0.387,1.604) -- (-0.405,1.595) -- (-0.421,1.585) -- (-0.434,1.574) -- (-0.445,1.563) -- (-0.454,1.550) -- (-0.460,1.537) -- (-0.465,1.524) -- (-0.467,1.509) -- (-0.467,1.494) -- (-0.465,1.479) -- (-0.460,1.463) -- (-0.453,1.446) -- (-0.444,1.429) -- (-0.433,1.412) -- (-0.420,1.394) -- (-0.404,1.376) -- (-0.386,1.357) -- (-0.366,1.337) -- (-0.344,1.317) -- (-0.320,1.297) -- (-0.294,1.276) -- (-0.265,1.254) -- (-0.235,1.232) -- (-0.202,1.208) -- (-0.168,1.184) -- (-0.131,1.159) -- (-0.092,1.133) -- (-0.052,1.105) -- (-0.010,1.076) -- (0.034,1.045) -- (0.080,1.012) -- (0.127,0.977) -- (0.176,0.939) -- (0.225,0.899) -- (0.275,0.855) -- (0.326,0.807) -- (0.376,0.756) -- (0.426,0.700) -- (0.474,0.640) -- (0.520,0.575) -- (0.563,0.505) -- (0.602,0.430) -- (0.636,0.350) -- (0.663,0.267) -- (0.683,0.180) -- (0.696,0.091) -- (0.700,0.000) -- (0.696,-0.091) -- (0.683,-0.180) -- (0.663,-0.267) -- (0.636,-0.350) -- (0.602,-0.430) -- (0.563,-0.505) -- (0.520,-0.575) -- (0.474,-0.640) -- (0.426,-0.700) -- (0.376,-0.756) -- (0.326,-0.807) -- (0.275,-0.855) -- (0.225,-0.899) -- (0.176,-0.939) -- (0.127,-0.977) -- (0.080,-1.012) -- (0.034,-1.045) -- (-0.010,-1.076) -- (-0.052,-1.105) -- (-0.092,-1.133) -- (-0.131,-1.159) -- (-0.168,-1.184) -- (-0.202,-1.208) -- (-0.235,-1.232) -- (-0.265,-1.254) -- (-0.294,-1.276) -- (-0.320,-1.297) -- (-0.344,-1.317) -- (-0.366,-1.337) -- (-0.386,-1.357) -- (-0.404,-1.376) -- (-0.420,-1.394) -- (-0.433,-1.412) -- (-0.444,-1.429) -- (-0.453,-1.446) -- (-0.460,-1.463) -- (-0.465,-1.479) -- (-0.467,-1.494) -- (-0.467,-1.509) -- (-0.465,-1.524) -- (-0.460,-1.537) -- (-0.454,-1.550) -- (-0.445,-1.563) -- (-0.434,-1.574) -- (-0.421,-1.585) -- (-0.405,-1.595) -- (-0.387,-1.604) -- (-0.368,-1.613) -- (-0.345,-1.620) -- (-0.321,-1.626) -- (-0.295,-1.631) -- (-0.266,-1.634) -- (-0.235,-1.637) -- (-0.203,-1.638) -- (-0.168,-1.637) -- (-0.131,-1.635) -- (-0.093,-1.631) -- (-0.052,-1.626) -- (-0.010,-1.618) -- (0.034,-1.609) -- (0.080,-1.598) -- (0.127,-1.584) -- (0.176,-1.568) -- (0.226,-1.550) -- (0.277,-1.529) -- (0.330,-1.505) -- (0.383,-1.479) -- (0.438,-1.450) -- (0.492,-1.418) -- (0.548,-1.382) -- (0.603,-1.344) -- (0.658,-1.302) -- (0.713,-1.256) -- (0.768,-1.208) -- (0.822,-1.155) -- (0.874,-1.099) -- (0.925,-1.040) -- (0.974,-0.977) -- (1.021,-0.910) -- (1.065,-0.840) -- (1.107,-0.767) -- (1.145,-0.690) -- (1.180,-0.611) -- (1.211,-0.529) -- (1.237,-0.445) -- (1.260,-0.358) -- (1.277,-0.270) -- (1.290,-0.181) -- (1.297,-0.091) -- cycle;
  \draw[preaction={halo}] (-0.570,1.301) -- (-0.560,1.307) -- (-0.550,1.312) -- (-0.540,1.318) -- (-0.530,1.323) -- (-0.521,1.328) -- (-0.511,1.333) -- (-0.501,1.338) -- (-0.491,1.343) -- (-0.482,1.347) -- (-0.472,1.352) -- (-0.463,1.356) -- (-0.453,1.361) -- (-0.444,1.365) -- (-0.435,1.369) -- (-0.425,1.373) -- (-0.416,1.376) -- (-0.407,1.380) -- (-0.398,1.384) -- (-0.389,1.387) -- (-0.380,1.390) -- (-0.371,1.393) -- (-0.362,1.397) -- (-0.353,1.399) -- (-0.344,1.402) -- (-0.336,1.405) -- (-0.327,1.408) -- (-0.318,1.410) -- (-0.310,1.412) -- (-0.302,1.415) -- (-0.293,1.417) -- (-0.285,1.419) -- (-0.277,1.421);
  \draw[preaction={halo}, gr] (-0.219,1.220) -- (-0.211,1.214) -- (-0.202,1.208) -- (-0.194,1.202) -- (-0.185,1.196) -- (-0.177,1.190) -- (-0.168,1.184) -- (-0.159,1.178) -- (-0.150,1.172) -- (-0.140,1.165) -- (-0.131,1.159) -- (-0.122,1.153) -- (-0.112,1.146) -- (-0.102,1.139) -- (-0.092,1.133) -- (-0.083,1.126) -- (-0.072,1.119) -- (-0.062,1.112) -- (-0.052,1.105) -- (-0.042,1.098) -- (-0.031,1.091) -- (-0.020,1.083) -- (-0.010,1.076) -- (0.001,1.068) -- (0.012,1.061) -- (0.023,1.053) -- (0.034,1.045) -- (0.046,1.037) -- (0.057,1.029) -- (0.069,1.020) -- (0.080,1.012) -- (0.092,1.003) -- (0.104,0.995);
  \draw[preaction={halo}, gr] (0.104,-0.995) -- (0.092,-1.003) -- (0.080,-1.012) -- (0.069,-1.020) -- (0.057,-1.029) -- (0.046,-1.037) -- (0.034,-1.045) -- (0.023,-1.053) -- (0.012,-1.061) -- (0.001,-1.068) -- (-0.010,-1.076) -- (-0.020,-1.083) -- (-0.031,-1.091) -- (-0.042,-1.098) -- (-0.052,-1.105) -- (-0.062,-1.112) -- (-0.072,-1.119) -- (-0.083,-1.126) -- (-0.092,-1.133) -- (-0.102,-1.139) -- (-0.112,-1.146) -- (-0.122,-1.153) -- (-0.131,-1.159) -- (-0.140,-1.165) -- (-0.150,-1.172) -- (-0.159,-1.178) -- (-0.168,-1.184) -- (-0.177,-1.190) -- (-0.185,-1.196) -- (-0.194,-1.202) -- (-0.202,-1.208) -- (-0.211,-1.214) -- (-0.219,-1.220);
  \draw[preaction={halo}] (-0.277,-1.421) -- (-0.285,-1.419) -- (-0.293,-1.417) -- (-0.302,-1.415) -- (-0.310,-1.412) -- (-0.318,-1.410) -- (-0.327,-1.408) -- (-0.336,-1.405) -- (-0.344,-1.402) -- (-0.353,-1.399) -- (-0.362,-1.397) -- (-0.371,-1.393) -- (-0.380,-1.390) -- (-0.389,-1.387) -- (-0.398,-1.384) -- (-0.407,-1.380) -- (-0.416,-1.376) -- (-0.425,-1.373) -- (-0.435,-1.369) -- (-0.444,-1.365) -- (-0.453,-1.361) -- (-0.463,-1.356) -- (-0.472,-1.352) -- (-0.482,-1.347) -- (-0.491,-1.343) -- (-0.501,-1.338) -- (-0.511,-1.333) -- (-0.521,-1.328) -- (-0.530,-1.323) -- (-0.540,-1.318) -- (-0.550,-1.312) -- (-0.560,-1.307) -- (-0.570,-1.301);
  \fill (0,0) circle (1.3pt); \draw[line width=0.5pt] (0,0) circle (3.4pt);
  \node at (-1.82,0.00) {$J_1$};
  \node at (1.95,0.00) {$J_2$};
  \node at (0.00,-0.36) {$K_1$};
  \node at (0,-2.2) {(b)};
\end{tikzpicture}
\caption{(a) The symmetric model $L^{\mathrm{sym}}$ of
Theorem~\ref{thm:N-is-D}, viewed along $K_1$, which is perpendicular to the
page through the marked point: a four-bead necklace $K_2$--$A$--$K_3$--$B$
threaded by $K_1$.  The half-turn $\iota$ about $K_1$ rotates the page by
$\pi$, and exchanges the two black beads, as well as the two gray beads.  (b) The quotient by
$\iota$, the Borromean rings: $K_1$ threads the necklace of $J_1$ (black) and
$J_2$ (gray), with clasps of opposite signs.}
\label{fig:necklace}
\end{figure}

\begin{theorem}
\label{thm:N-is-D}
The manifold $N$ is homeomorphic to the double cover $D$ of $M_1$ of
Theorem~\ref{thm:intro-geometry}\ref{e2}.  More precisely, the link $U\cup A\cup B$
of Proposition~\ref{prop:dehnfill} is isotopic to a link
$L^{\mathrm{sym}}=K_1\cup K_2\cup K_3\cup A\cup B$ that is preserved by a
half-turn $\iota$ of $S^3$ about $K_1$, with $\iota(K_2)=K_3$ and
$\iota(A)=B$; and the quotient of $(S^3,L^{\mathrm{sym}})$ by $\iota$ is
$(S^3,L_1)$, the image of $K_1$ being one component of the Borromean rings.
\end{theorem}

\begin{proof}
\emph{A symmetric model.}  In $S^3=\R^3\cup\{\infty\}$, with coordinates
$(x,y,z)$, let $K_2$ and $K_3$ be the circles $x^2+y^2=1$ in the planes $z=1$
and $z=-1$, and let $K_1$ be the $x$-axis together with $\infty$.  The
segments $\alpha^\pm=\{(0,\pm1,z):|z|\le1\}$ join $K_2$ to $K_3$; let $A$ and
$B$ be the boundaries of thin neighborhoods of $\alpha^+$ and $\alpha^-$ in
the plane $x=0$.  Each of them bounds a disk that meets $K_2$ and $K_3$ once
and misses $K_1$.  The half-turn $\iota(x,y,z)=(x,-y,-z)$ about $K_1$
preserves $L^{\mathrm{sym}}=K_1\cup K_2\cup K_3\cup A\cup B$, and exchanges
$K_2$ with $K_3$ and $A$ with $B$.  Seen along $K_1$, the components $K_2$,
$A$, $K_3$, $B$ form a four-bead necklace threaded by $K_1$
(Figure~\ref{fig:necklace}(a)).

\emph{The quotient.}  Write $w=y+iz$.  The map $q(x,w)=(x,w^2/|w|)$, extended
by $q(x,0)=(x,0)$ and $q(\infty)=\infty$, induces a homeomorphism
$S^3/\iota\cong S^3$; it is the double cover branched along $q(K_1)=K_1$.  The
circle $K_2$ lies in the half-space $\Im w>0$ and the curve $A$ in the
half-space $\Re w>0$, and $q$ is injective on both.  So $J_1\coloneqq
q(K_2)=q(K_3)$ and $J_2\coloneqq q(A)=q(B)$ are unknots, and since $q$
doubles the argument of $w$, the quotient link $K_1\cup J_1\cup J_2$ is the
axis $K_1$ threading the two-bead necklace $J_1$--$J_2$
(Figure~\ref{fig:necklace}(b)).

The signs of the two clasps decide which link this is.  Let $E_A$ be the disk
bounded by $A$ in the plane $x=0$.  Orient $K_2$, and give $K_3=\iota(K_2)$
the image orientation.  As $\iota$ reverses the sense of rotation about the
$z$-axis, $K_2$ and $K_3$ cross $E_A$ in opposite directions.  Now $q$ maps
$E_A$ injectively onto a disk bounded by $J_2$, which $J_1$ meets
exactly in the images of these two points, and $q$
preserves the two opposite signs.  Hence
$\lk(J_1,J_2)=0$: the two clasps have opposite signs, whereas clasps of equal
signs would give $\lk(J_1,J_2)=\pm2$.  An unknot threading a two-bead
necklace with clasps of opposite signs is the Borromean rings: this is the
standard description of $L_1$ as an unknot $O$ together with the Bing double
pattern in the solid torus $S^3\setminus\nu(O)$
\cite[\S1, Fig.~2]{Cimasoni-agt06}.  So $q(L^{\mathrm{sym}})=L_1$, with $K_1$
the branch component.

The map $q$ restricts to a double cover
$S^3\setminus L^{\mathrm{sym}}\to M_1$, in which a loop lifts to a loop
exactly when its linking number with the branch component $K_1$ is even.  So
this is the connected double cover determined by the homomorphism
$\pi_1(M_1)\to\Z/2$ that sends the meridian of $K_1$ to $1$ and the other two
meridians to $0$.  The symmetries of the
Borromean rings permute its components transitively, so this cover is $D$.

\emph{The isotopy.}  Take the $z$-axis as a braid axis, with the half-planes
$P_\phi$ bounded by it as level disks, $\phi$ being the angle about the
$z$-axis, and use coordinates $(r,z)$ on each $P_\phi$, where $r$ is the
distance to the $z$-axis.  Then $K_2$ and $K_3$ are trivial closed braid
strands, through the points $p_2=(1,1)$ and $p_3=(1,-1)$ of every level disk,
and $A$ and $B$ lie in $P_{\pi/2}$ and $P_{3\pi/2}$, as boundaries of thin
neighborhoods of the segment $\alpha$ from $p_2$ to $p_3$.  The component
$K_1$ lies in $P_0\cup P_\pi$ along the ray $\ell=\{z=0\}$, which passes
between $p_2$ and $p_3$, and meets the braid axis at the origin and at
$\infty$.  Push $K_1$ off the braid axis, replacing its arc through the origin
by a half-circle about the $z$-axis through $P_{\pi/2}$, and its arc through
$\infty$ by one through $P_{3\pi/2}$, both away from $A$ and $B$.  It
becomes a closed braid strand, whose point $p_1(\phi)$ in $P_\phi$ runs inward
along $\ell$, through the middle of $\alpha$, at $\phi=0$, stays near the
inner end of $\ell$ for $0<\phi<\pi$, runs back outward along $\ell$ at
$\phi=\pi$, and stays near its outer end for $\pi<\phi<2\pi$.

Straighten this strand by a level-preserving homeomorphism
$(x,\phi)\mapsto(h_\phi(x),\phi)$ of the solid torus complementary to the
braid axis, equal to the identity near its boundary: for a small
$\epsilon>0$, let $h_\phi$ be the identity for $\epsilon\le\phi\le\pi-\epsilon$
and a fixed point-push $h$ of $p_1$ along $\ell$, from the outer side of
$\alpha$ to the inner side, for $\pi+\epsilon\le\phi\le2\pi-\epsilon$, and let
it follow $p_1$ along $\ell$ for the remaining $\phi$.  This homeomorphism
fixes $K_2$, $K_3$, and $A$, makes $K_1$ a trivial strand, and carries $B$ to
the boundary of a thin neighborhood of the arc $\beta=h(\alpha)$.  As $p_1$
is pushed through the middle of $\alpha$, the arc $\beta$ runs from $p_3$
around $p_1$ to $p_2$, and $\alpha\cup\beta$ bounds a disk containing $p_1$
and no other puncture.

The same holds in Proposition~\ref{prop:dehnfill}: $A$ and $B$ are the boundaries of
thin neighborhoods of the arcs $\alpha$ and $\beta=\tau_\delta(\alpha)$ between
$p_2$ and $p_3$, in two level disks of a trivial closed $3$-braid.  The arc
$\tau_\delta(\alpha)$ runs from $p_3$ once around $\delta$ to $p_2$; spinning
its end about $p_2$, it is isotopic rel endpoints to an arc from $p_3$ around
$p_1$ to $p_2$; so again, for either sign of the twist, $\alpha\cup\beta$ bounds a
disk containing $p_1$ and no other puncture.  Two such configurations in a disk with three punctures
differ by a homeomorphism of the disk that preserves orientation and fixes the
boundary, after exchanging $p_2$ and $p_3$ if necessary: by the Schoenflies
theorem it suffices to match the disks bounded by $\alpha\cup\beta$, together
with the cyclic order of $p_2,\alpha,p_3,\beta$ on their boundaries, and
exchanging $p_2$ and $p_3$ reverses this order.  Applying such a homeomorphism
in every level disk, extended by the identity near the braid axis, carries
one link onto the other.  Hence $U\cup A\cup B$ is isotopic to
$L^{\mathrm{sym}}$, up to exchanging $K_2$ and $K_3$, and so
$N\cong S^3\setminus L^{\mathrm{sym}}\cong D$.
\end{proof}

It remains to find the shape of the cusps of $N$ that are filled.

\begin{lemma}
\label{lem:bor-cusp}
The Borromean complement $M_1$ has a complete hyperbolic structure of volume
$2V_{\mathrm{oct}}$ in which, at each cusp, the longitude is orthogonal to the
meridian, and twice as long.
\end{lemma}

\begin{proof}
Let $P$ be a quarter of the regular ideal octahedron with vertices
$0,\infty,\pm1,\pm i$: one of the four pieces into which it is cut by the two
planes of symmetry that contain the geodesic from $0$ to $\infty$ and no other
vertex.  Thus $P$ is a bipyramid.  Its equator is an ideal triangle, with
vertices $0$, $\infty$, and, say, $1$, and its two apexes are finite points, on
the edges from $1$ to $i$ and from $1$ to $-i$.  The octahedron has right
dihedral angles, and the two planes are perpendicular to each other
and to the faces that they cut; so $P$ has right dihedral angles.  The reflection
in the plane of the equator preserves $P$ and exchanges the apexes.

Realize $L_1$ by three ellipses in $\R^3$ with center $0$ and semiaxes $2$ and
$1$, one in each coordinate plane, permuted cyclically along with the
coordinates.  The coordinate planes, completed by $\infty$, cut $S^3$ into eight
octants.  Each octant is a ball, with three faces, which meet along the
half-axes, and with vertices $0$ and $\infty$.  An ellipse meets the octant in an
arc across one of the faces, from one half-axis to another, and each half-axis is
met by two of the three arcs.  So the arcs cut each face into two triangles, one
with vertex $0$ and one with vertex $\infty$, if we regard the arcs themselves
as ideal vertices.  This is the combinatorial pattern of $P$, with apexes $0$
and $\infty$; the two faces that lie in the same coordinate plane are opposite,
meeting only at an ideal vertex.  Hence $M_1$ is obtained from eight copies of
$P$, by gluing each copy to its mirror images along its faces.  Four right
angles fit together around each edge, eight copies of $P$ around each of the
points $0$ and $\infty$, and horospherical sections of equal height at each
ideal vertex; so this gives a complete hyperbolic structure on $M_1$.  The four
copies of $P$ around the segment between two arcs on the positive $x$-axis form
a regular ideal octahedron, and so do the other four, as in Thurston's
decomposition of $M_1$ \cite[\S3.4]{Thurston-notes}; so the volume is
$2V_{\mathrm{oct}}$.

A horospherical section of $P$ at an ideal vertex is a rectangle.  The edges to
the two apexes pass through opposite corners of it, which are exchanged by the
reflection in the equator, whereas the other two corners are fixed; so the
rectangle is a square.  At the cusp of $M_1$ given by one of the ellipses, two
opposite sides of each square lie in the plane of the ellipse, and are quarters
of a longitude, as this plane induces the $0$-framing; the other two sides lie
in the other two coordinate planes, and are halves of a meridian.  So the
meridian and the longitude are orthogonal, and they consist of two and of four
sides of squares, respectively.
\end{proof}

\begin{corollary}
\label{cor:parent-geometry}
The manifold $N$ is hyperbolic, with five cusps, and
$\vol(N)=2\vol(M_1)=4V_{\mathrm{oct}}$.  For every $n\ge1$, both slopes along
which $N$ is filled to give $M_n$ have normalized length $\sqrt{(4n^2+1)/2}$, the
length being divided by the square root of the area of the cusp torus.
Consequently, $\vol(M_n)<4V_{\mathrm{oct}}$, and \textup{(}Neumann--Zagier\textup{)}
\[
  \vol(M_n)=4V_{\mathrm{oct}}-\frac{4\pi^2}{4n^2+1}+O(n^{-4}).
\]
\end{corollary}

\begin{proof}
Lift the hyperbolic structure of Lemma~\ref{lem:bor-cusp} to $N$ through the
double cover $q$ of Theorem~\ref{thm:N-is-D}.  As $\iota$ exchanges $A$ and $B$,
the map $q$ is injective near each of them; so the cusps of $A$ and of $B$ are
isometric to that of $J_2$, a component of $L_1$.  These isometries preserve
meridians, and also longitudes, since $q$ maps the disk $E_A$ bounded by $A$
injectively onto a disk bounded by $J_2$, and similarly for $B$.  Hence, at each
of these two cusps, the meridian $\mu$ and the longitude $\lambda$ are orthogonal,
with $|\lambda|=2|\mu|$.  The filling slopes of Proposition~\ref{prop:dehnfill} are
$-\mu+n\lambda$ on $A$ and $\mu+n\lambda$ on $B$.  They have length
$|\mu|\sqrt{4n^2+1}$, and the cusp tori have area $2|\mu|^2$; so the normalized
length is as stated, with square $Q=(4n^2+1)/2$.

As $M_n$ is hyperbolic (Proposition~\ref{prop:menasco}), and volume
strictly decreases under hyperbolic Dehn filling
\cite[Thm.~6.5.6]{Thurston-notes}, $\vol(M_n)<\vol(N)=4V_{\mathrm{oct}}$.  
The Neumann--Zagier formula \cite[Thm.~1A]{Neumann-Zagier-top85} gives
$\vol(N)-\vol(M_n)=2\pi^2Q^{-1}+O(n^{-4})=4\pi^2/(4n^2+1)+O(n^{-4})$.
\end{proof}

For $n\ge8$, the error term can be made effective: a theorem of Hodgson and
Kerckhoff \cite[Thm.~5.12]{Hodgson-Kerckhoff-gt08} then encloses
$4V_{\mathrm{oct}}-\vol(M_n)$ between two explicit integrals.

The manifold $N$ is also arithmetic.  Indeed, $M_1$ is the quotient of $\H^3$ by a
subgroup of the Picard group $\PSL_2(\Z[i])$, by Wielenberg
\cite[\S3 and Example~8]{Wielenberg-mpcps78}, and
$\vol\bigl(\H^3/\PSL_2(\Z[i])\bigr)=V_{\mathrm{oct}}/12$, by Humbert's formula
\cite[Thm.~7.4.1]{Thurston-notes}; so $N$ is the quotient of $\H^3$ by a subgroup of
index $48$.

\begin{proposition}
\label{prop:volumes}
For $n\ge1$, let $L_n'$ be the two-bridge link $C(2,2n-1,2)$, in Conway's
notation; for $n=1$, it is the Whitehead link.  Then
\[
  \vol(M_n)=2\vol(S^3\setminus L_n'),
\]
and these volumes increase strictly with $n$.
\end{proposition}

\begin{proof}
\emph{The links $L_n'$.}  Let $M_1(r)$ be the manifold obtained from $M_1$ by
filling the cusp of $J_2$ along the slope $r$.  The symmetries of the Borromean
rings permute the components transitively, so we may take $J_2$ to be the
ellipse in the plane $x=0$ in the proof of Lemma~\ref{lem:bor-cusp}, with its
longer axis, say, along the $y$-axis.  The disk that it bounds in this plane
meets the ellipse in the plane $z=0$ in the two points $(0,\pm1,0)$, and misses
the ellipse in the plane $y=0$; on each side of the disk, the latter ellipse passes
once through the former.
Filling along $-1/n$ puts $n$ full twists, that is, $2n$ crossings, in the two
strands that pass through the disk, between two clasps of the other two
components.  These clasps have opposite signs, since the linking number is $0$.
So, up to mirror image, $M_1(-1/n)$ is the complement of the two-bridge link
$C(2,2n,-2)$, which is $L_n'$, because
$2+1/(2n-\frac12)=2+1/\bigl((2n-1)+\frac12\bigr)$.  It is hyperbolic
\cite[Thm.~A.1]{Gueritaud-gt06}.  The reflection in a coordinate plane
preserves each ellipse and changes the sign of slopes, so $M_1(1/n)$ is the
mirror image of $M_1(-1/n)$.

\emph{Cutting $M_n$ in half.}  In the symmetric model of
Theorem~\ref{thm:N-is-D}, the plane $y=0$, completed by $\infty$, contains
$K_1$ and separates $A$ from $B$.  The map $q$ takes it onto a disk bounded by
$K_1$, which misses $J_2$ and meets $J_1$ in two points, and so defines a
thrice-punctured sphere $S$ in $M_1$.  Since $q$ is injective on each of the
half-spaces $y>0$ and $y<0$, the manifold $N$ is obtained from two copies of
$M_1$, both cut along $S$, by gluing them crosswise, and $A$ and $B$ lie in
different copies.  The fillings take place away from $S$; so, by
Proposition~\ref{prop:dehnfill}, $M_n$ is obtained in the same way from
$M_1(-1/n)$ and $M_1(1/n)$.  The surface $S$ is incompressible in these
hyperbolic manifolds, since every essential simple closed curve on $S$ goes
around a puncture, and hence is essential in a cusp torus.  Thus $S$ is an
incompressible, properly embedded thrice-punctured sphere in each of them, and
by a theorem of Adams \cite[Thm.~3.1]{Adams-tams85} it is isotopic to a totally
geodesic one.  Up to isometry, a thrice-punctured sphere has only one complete
hyperbolic structure of finite area, and each of its self-homeomorphisms is
isotopic to an isometry.  So the crosswise gluing maps are isotopic to
isometries; consequently, the glued manifold $M_n$ is hyperbolic, with volume
equal to the sum of the volumes of the two pieces
\cite[Thm.~4.5]{Adams-tams85}.  Hence
$\vol(M_n)=\vol(M_1(-1/n))+\vol(M_1(1/n))=2\vol(S^3\setminus L_n')$.
For $n=1$, this is Adams's remark that the Borromean rings are the belted sum
of two copies of the Whitehead link \cite[p.~656]{Adams-tams85}.

\emph{Monotonicity.}  For $m\ge1$, let $v_m$ be the volume of the complement of
$C(2,m,2)$.  In the notation of \cite[App.~A]{Gueritaud-gt06}, this is the link
$K(\Omega)$ of the word $\Omega=RL^mR$, and its complement is triangulated by
$m+1$ pairs of isometric ideal tetrahedra.  For $0\le a\le\pi/2$ and
$0\le t\le2a$, let
\[
  V_a(t)=-\int_0^{t}\log(2\sin u)\,du-\int_0^{2a-t}\log(2\sin u)\,du
  +\int_0^{2a}\log(2\sin u)\,du
\]
be the volume of the ideal tetrahedron with dihedral angles $t$, $2a-t$, and
$\pi-2a$.  Let $\mathcal C_m$ be the compact convex polytope of all sequences
$w=(w_0,\dots,w_{m+2})$ with $w_0=w_{m+2}=\pi/2$ such that
$0\le t_i\le2w_i\le\pi$ for $1\le i\le m+1$, where
\[
  t_i=w_{i-1}+w_i-w_{i+1}\ \text{ for } i\in\{1,m+1\},\qquad
  t_i=w_{i-1}+w_{i+1}\ \text{ for } 1<i<m+1.
\]
By \cite[Lemmas~A.2 and~A.3, and the proof of Thm.~A.1]{Gueritaud-gt06}, $v_m$ is the
maximum on $\mathcal C_m$ of the function
$V(w)=2\sum_{i=1}^{m+1}V_{w_i}(t_i)$, and it is attained only in the interior,
where these inequalities are strict.

For $0<a<\pi/2$, we have $V_a(0)=0$ and $V_a(2a-t)=V_a(t)$; and $V_a$ is
strictly concave, as $V_a'(t)=\log(\sin2a\cot t-\cos2a)$ is strictly
decreasing.  Hence $V_a(s)+V_a(s')>V_a(s+s')$ for all $s,s'>0$ with
$s+s'\le2a$.

Let $w\in\mathcal C_m$ be a point where $V(w)=v_m$, let $a=w_j$ be the largest of
$w_1,\dots,w_{m+1}$, and put $p=w_{j-1}$ and $b=w_{j+1}$; as $w$ is an interior
point, $0<a<\pi/2$.  Reversing $w$ if necessary, we may assume that $j\le m$.
Put $s'=a-b$, and $s=p$ if $j=1$, but $s=a-p$ if $j>1$.  Then $s,s'\ge0$, by the
choice of $a$ and since $w_0=\pi/2$.  Moreover, $s+s'=t_1$ if $j=1$, and
$s+s'=2a-t_j$ if $j>1$; so $s+s'\le2a$, and
$V_a(t_j)=V_a(s+s')$ by the symmetry of $V_a$.

Let $w'$ be the sequence obtained from $w$ by repeating the entry $w_j$, and
let $t_1',\dots,t_{m+2}'$ be the numbers that it defines.  We check that
$w'\in\mathcal C_{m+1}$.  For $i<j$ and for $i>j+1$, the number $t_i'$ is given
by the same formula, in the same three consecutive entries, as $t_i$ and
$t_{i-1}$, respectively; so it satisfies the same inequalities.  For the two
copies of $a$, we have $2a\le\pi$, and
\[
  t_j'=\begin{cases} p=s & \text{if } j=1,\\ p+a=2a-s & \text{if } j>1,\end{cases}
  \qquad t_{j+1}'=a+b=2a-s',
\]
which lie between $0$ and $2a$, as $0\le s,s'\le2a$.  So $w'\in\mathcal C_{m+1}$,
and passing from $w$ to $w'$ replaces the summand $V_a(s+s')$ by
$V_a(s)+V_a(s')$, and leaves the other summands unchanged.

Therefore, $V(w')\ge V(w)=v_m$, and this inequality is strict if $s,s'>0$.
Otherwise, $t_j'$ or $t_{j+1}'$ is equal to $2a$, so $w'$ lies on the boundary of
$\mathcal C_{m+1}$, where $V<v_{m+1}$.  In both cases, $v_m<v_{m+1}$.  In
particular, $\vol(M_n)=2v_{2n-1}$ is strictly increasing with $n$.
\end{proof}

\subsection{The zero-surgery manifolds \texorpdfstring{$M_n^0$}{Mn0}}
\label{subsec:zero-surgery}

We now pass to the closed manifolds obtained by $0$-surgery on the three
components of $L_n$, beginning with the homological monodromy.

\begin{corollary}
\label{cor:hom-monodromy}
Let $\hat h_n$ be the homeomorphism of the closed surface $\Sigma_{2n-1}$
obtained by capping the three boundary circles of $\Sigma_{2n-1,3}$ with disks
and extending $h_n$ by the identity over them.  The homological monodromy
$(\hat h_n)_*$ on $H_1(\Sigma_{2n-1};\Q)$ has characteristic polynomial
\[
   \det\bigl(tI-(\hat h_n)_*\bigr)
   = (t-1)^2 \prod_{\substack{d\mid 2n\\ d\nmid 2}} \Phi_d(t)^2,
\]
of degree $2(2n-1)=\dim H_1(\Sigma_{2n-1};\Q)$.  In particular $(\hat h_n)_*$
is semisimple, of order $2n$ for $n\ge2$, and $(\hat h_1)_*=I$.
\end{corollary}

\begin{proof}
Capping the three boundary circles of $\Sigma_{2n-1,3}$ kills the span
of their classes, a direct summand of rank $2$ of $H_1(\Sigma_{2n-1,3};\Z)$
that is fixed by $(h_n)_*$.  By Proposition~\ref{prop:homol-monodromy},
$\ker((h_n)_*-1)$ has rank $2$ as well; so the two coincide, and this
kernel is the sum of the submodules generated by $(t-1)s_n(t^2)$ in the
two summands of \eqref{eq:alexmodule}.  Hence
$H_1(\Sigma_{2n-1};\Z)\cong\bigl(\Lambda/((t-1)s_n(t^2))\bigr)^2$.  The
polynomial $(t-1)s_n(t^2)=(t-1)\prod_{d\mid 2n,\ d\nmid2}\Phi_d(t)$ has simple
roots, so $(\hat h_n)_*$ is semisimple, with the stated characteristic
polynomial, and its order is the least common multiple of the $d$ occurring:
$2n$ for $n\ge2$, and $1$ for $n=1$.
\end{proof}

The proof of Theorem~\ref{thm:zero-surgery} below rests on the following
description of the complement of the crossing circles $A,B$ of
Proposition~\ref{prop:dehnfill} in the $0$-surgery on the trivial link $U$.
For a link or curve $X$, we write $\nu(X)$ for an open tubular neighborhood.

\begin{lemma}
\label{lem:W}
Let $W\coloneqq S^3_0(U)\setminus\nu(A\cup B)$.  Then
$W\cong\Sigma_{1,2}\times S^1$.
\end{lemma}

\begin{proof}
\emph{An open book.}  The product framing of each component of $U$ is its
$0$-framing, as parallel strands of a trivial closed braid have linking
number $0$.  Let $\Pi$ be $\mathbb D$ minus open disks about $p_1,p_2,p_3$,
with boundary circles $\partial_0\Pi=\partial\mathbb D$ and $\partial_i\Pi$
about $p_i$.  Then $S^3_0(U)$ is obtained from $\Pi\times S^1$ by filling
each of its four boundary tori so that the circle factor bounds a disk: it
is the open book $\mathcal O$ with page $\Pi$, identity monodromy, and
binding $\partial\Pi$, the component $\partial_0\Pi$ corresponding to the
braid axis.  The curves $A$ and $B$ lie on the pages
$\Pi_A=\Pi\times\{\theta_A\}$ and $\Pi_B=\Pi\times\{\theta_B\}$, and
$W\cong\mathcal O\setminus\nu(A\cup B)$.

\vspace*{1pt}
\emph{A Heegaard splitting.}  The pages $\Pi_A$ and $\Pi_B$ cut $\mathcal O$
into the handlebodies $\mathcal H=\Pi\times[\theta_A,\theta_B]$ and
$\mathcal H'=\Pi\times[\theta_B,\theta_A+2\pi]$, the arcs over the points of
$\partial\Pi$ being collapsed.  The projection
$\pr\colon\mathcal O\to\Pi$, $(x,\theta)\mapsto x$, restricts to homotopy
equivalences $\mathcal H\to\Pi$ and $\mathcal H'\to\Pi$.  Let $Y\subset\Pi_A$
be the pair of pants bounded by $A$, $\partial_2\Pi$, and $\partial_3\Pi$, and
$Y'=\tau_\delta(Y)\subset\Pi_B$ the one bounded by $B$, $\partial_2\Pi$, and
$\partial_3\Pi$.  Then $A\cup B$ cuts $\Pi_A\cup\Pi_B$ into
$\Sigma=Y\cup Y'$, glued along $\partial_2\Pi\cup\partial_3\Pi$, and its
complement $\Sigma'$; both are two-holed tori.

\vspace*{1pt}
\emph{The projection is a $\pi_1$-isomorphism on $\Sigma$.}  Choose a base
point $\ast\in\partial_2\Pi$ and an arc $\omega\subset Y$ from $\ast$ to
$\partial_3\Pi$ crossing $\delta$ once.  In $\Sigma$ we have the loops
$\partial_2\Pi$ and $\omega\,\partial_3\Pi\,\omega^{-1}$ in $Y$, and
$\omega\cdot\tau_\delta(\omega)^{-1}$, which runs to $\partial_3\Pi$ in $Y$ and
back in $Y'$.  Their images under $\pr$ are loops around $\partial_2\Pi$ and
around $\partial_3\Pi$, and, as $\tau_\delta(\omega)$ differs from $\omega$ by
a loop around $\delta$, a loop around $\delta$, that is, around
$\partial_1\Pi$ and $\partial_2\Pi$.  These generate
$\pi_1(\Pi,\ast)\cong F_3$.  So $(\pr|_\Sigma)_*$ is a surjection between free
groups of rank $3$, hence an isomorphism, free groups being Hopfian.

\vspace*{1pt}
\emph{Products.}  Let $\mathcal H_0=\mathcal H\setminus\nu(A\cup B)$, and
similarly $\mathcal H_0'$, $\Sigma_0$, and $\Sigma_0'$.  Then $\mathcal
H_0\cong\mathcal H$ is irreducible, and $\pi_1(\Sigma_0)\to\pi_1(\mathcal
H_0)$ is an isomorphism.  By the product theorem
\cite[Thm.~10.2]{Hempel-76}, applied to $F=\Sigma_0\subset\partial\mathcal
H_0$, we get $\mathcal H_0\cong\Sigma_0\times[0,1]$ with
$\Sigma_0=\Sigma_0\times\{0\}$.  Hempel states this for the Poincar\'e 
associate $\mathcal P(\mathcal H_0)$ \cite[p.~88]{Hempel-76}, which is 
$\mathcal H_0$ itself, a handlebody.  The rest of 
$\partial\mathcal H_0$ is $\Sigma_0'$ and two annuli 
collaring its boundary, so after an isotopy in
$\partial\mathcal H_0$, $\Sigma_0'=\Sigma_0\times\{1\}$.  The same 
holds for $\mathcal H_0'$, since $\pr|_\Sigma$ is also the composite of 
$\Sigma\inj\mathcal H'$ with the homotopy equivalence $\mathcal H'\to\Pi$.  
So $W=\mathcal H_0\cup\mathcal H_0'$ is a bundle over $S^1$ with fiber
$\Sigma_0\cong\Sigma_{1,2}$ and monodromy $g'^{-1}g$, where
$g,g'\colon\Sigma_0\to\Sigma_0'$ are given by the product structures.

\vspace*{1pt}
\emph{Monodromy.}  The maps $g$ and $g'$ are homotopic, in $\mathcal H_0$ 
and in $\mathcal H_0'$ respectively, to the inclusion of $\Sigma_0$; so
$\pr\circ g$ and $\pr\circ g'$ are both homotopic to $\pr|_{\Sigma_0}$.  As
$(\pr|_{\Sigma_0'})_*$ is an isomorphism, $g_*$ and $g'_*$ agree up to an
inner automorphism, and the monodromy acts on $\pi_1(\Sigma_0)$ by an inner
automorphism.  As $\Sigma_0$ is aspherical, the monodromy is homotopic, hence
isotopic, to the identity \cite[Thm.~1.12]{Farb-Margalit-12}, and $W\cong\Sigma_0\times S^1$.
\end{proof}

\begin{theorem}
\label{thm:zero-surgery}
Let $M_n^0\coloneqq S^3_0(L_n)$ be the $0$-framed surgery on all three components of
$L_n$ (the $0$-framing is the framing induced by the fiber, since the pairwise linking 
numbers vanish).  Then:
\begin{enumerate}[label=\textup{(\roman*)}]
\item \label{i1}
$M_n^0$ is the mapping torus of the capped monodromy
  $\hat h_n$ on the closed surface $\Sigma_{2n-1}$, and $\hat h_n$ is
  isotopic to a \emph{periodic} map, of order $2n$ for $n\ge2$ \textup{(}for
  $n=1$, $\hat h_1$ is isotopic to the identity\textup{)}.
\item \label{i2}
$M_n^0$ is the geometric Seifert fibered space
  \[
     M_n^0 = \mathrm{SFS}\bigl(T^2;\,(n,1),(n,-1)\bigr), \qquad e=0,
  \]
  over the torus with two cone points of order $n$ and Euler number $0$; its
  geometry is $\H^2\times\R$ for $n\ge2$ and Euclidean
  ($M_1^0\cong T^3$) for $n=1$.
\item \label{i3}
$M_n^0$ is an integral homology $3$-torus with
  $H_1(M_n^0)\cong\Z^3$ and
  $\gr_2\bigl(\pi_1 M_n^0\bigr)\cong(\Z/n)^3$, the latter
  governed by the triple cup product on $H^1(M_n^0;\Z)$, which is
  $\pm n$ times a generator of $H^3(M_n^0;\Z)$, where
  $n=\bar\mu_{123}(L_n)$.  Hence the
  $M_n^0$ are pairwise non-homeomorphic, and $M_n^0\cong T^3$ iff $n=1$.
\item \label{i4}
 The classifying map of the abelianization induces an isomorphism
 $H^*(T^3;\Q)\cong H^*(M_n^0;\Q)$; hence $M_n^0$ has the Sullivan minimal
 model of $T^3$, and it is formal.
\end{enumerate}
\end{theorem}

\begin{proof}
\ref{i1} $L_n$ is fibered with fiber $\Sigma_{2n-1,3}$
(Corollary~\ref{cor:fibered}), and the $0$-framing is the one induced by the
fiber, so the surgery caps each
boundary circle of $\Sigma_{2n-1,3}$ with a disk and yields the mapping torus of
$\hat h_n$.  That $\hat h_n$ is isotopic to a periodic map is shown at the
end of the proof of~\ref{i2}.

\ref{i2} We use the surgery description of Proposition~\ref{prop:dehnfill}.
Write its slopes as $s_A(n)=-\mu_A+n\lambda_A$ and $s_B(n)=\mu_B+n\lambda_B$,
where $\mu_A,\mu_B$ are the meridians of $A$ and $B$, and $\lambda_A,\lambda_B$
are their longitudes, which bound the crossing disks.  Each crossing disk meets $K_2$
and $K_3$ once, and the twists along the two disks have opposite directions; so
the twists preserve the $0$-framings of $K_1,K_2,K_3$.  As $A$ and $B$ are
disjoint from the surgery solid tori, the description passes to the
$0$-surgery: with $W$ as in Lemma~\ref{lem:W},
$M_n^0=W(s_A(n),s_B(n))$.  This holds for every integer $n$, if $M_n^0$ denotes
the $0$-surgery on $\widehat{\beta_n}$; in particular,
$M_0^0=S^3_0(U)=\#^3(S^2\times S^1)$.
By Lemma~\ref{lem:W}, $W\cong\Sigma_{1,2}\times
S^1$, a circle bundle (Seifert fibration) over the twice-punctured torus.
Since $\chi(\Sigma_{1,2})<0$ this fibration is unique up to isotopy.  Let $h_A$,
$h_B$ be the slopes of the regular fiber on the boundary tori of $A$ and
$B$.

\emph{Claim: the fiber slopes are the meridians,} $h_A=\pm\mu_A$ and
$h_B=\pm\mu_B$.  Write
$h_A=\alpha\mu_A+\beta\lambda_A$ and $h_B=\alpha'\mu_B+\beta'\lambda_B$.  In
$H_1(W)$, killing the longitudes of $K_2,K_3$ (class $a+b$) gives
$H_1(W)=\Z\langle x_1,x_2,x_3,a\rangle$ with $b=-a$, and
$[\lambda_A]=[\lambda_B]=x_2+x_3$, where $x_i$, $a$, $b$ are the classes of the
meridians of $K_i$, $A$, $B$.  Regular fibers are homologous, so
$[h_A]=[h_B]$, which forces $\beta'=\beta$ and $\alpha'=-\alpha$.  If $\beta$
were nonzero, both $n=0$ fillings would be along non-fiber slopes; then
$M_0^0$ would be Seifert fibered over $T^2$, and its fundamental group would
contain the fiber as a nontrivial cyclic normal subgroup, which is impossible
for the free group $\pi_1(M_0^0)=F_3$.  So $\beta=0$, and primitivity
gives $\alpha=\pm1$.

\emph{Consequences.}  For every $n$, the slopes $s_A(n)$ and $h_A$ intersect $|n|$
times, and so do $s_B(n)$ and $h_B$.  In particular the filling slopes are
non-fiber slopes for $n\ge1$.  By \cite[Prop.~2(a)]{Heil-ymj74} each filling is again
Seifert fibered, capping a puncture of the base $\Sigma_{1,2}$ with a cone
point of order $n$.  The base becomes the torus with two cone points of
order $n$.

\emph{Seifert invariants.}  Orient the fiber so that its class $h$ is $\mu_A$ in
the boundary torus of $A$, and hence $\mu_B^{-1}$ in that of $B$, as $b=-a$.
Then the filling relations $s_A(n)=1$ and $s_B(n)=1$ read
$\lambda_A^{\,n}=h$ and $\lambda_B^{\,n}=h$.  The coherently oriented
boundary sections are $\lambda_A$ and $\lambda_B^{-1}$, because
$[\lambda_A]=[\lambda_B]$ while the boundary circles of the base cancel in
homology.  So the Seifert pairs are $(n,-1)$ and $(n,1)$ in the convention
$q^{\alpha}h^{\beta}=1$.  The Euler number is
$e=\tfrac1n-\tfrac1n=0$.  A Seifert space over $T^2$ with two order-$n$ cone
points has hyperbolic base orbifold for $n\ge2$
(orbifold Euler characteristic $\chi^{\orb}=-2(1-\tfrac1n)<0$), and
$e=0$ selects the geometry $\H^2\times\R$; for $n=1$ there are no
cone points, and the filling is the flat $T^3$.  For $n\ge2$ the class
$h=\lambda_A^{\,n}$ of the regular fiber is central in $\pi_1(M_n^0)$, since
$M_n^0$ and the base are orientable, and the class $\eta=(1,1,1)\in H^1(M_n^0;\Z)$
of the fibration with fiber $\Sigma_{2n-1}$ takes the value $2n$ on it, as
$[\lambda_A^{\,n}]=(0,n,n)$.  So if $t\in\pi_1(M_n^0)$ has $\eta(t)=1$, then
$t^{2n}h^{-1}$ lies in $\ker\eta=\pi_1(\Sigma_{2n-1})$.  The automorphism of
$\pi_1(\Sigma_{2n-1})$ induced by $\hat h_n^{\,2n}$ agrees, up to an inner
automorphism, with conjugation by $t^{\pm2n}$, hence with conjugation by
$(t^{2n}h^{-1})^{\pm1}$, and so it is inner.  As $\Sigma_{2n-1}$ is aspherical,
$\hat h_n^{\,2n}$ is homotopic, hence isotopic, to the identity
\cite[Thm.~1.12]{Farb-Margalit-12}.  As $(\hat h_n)_*$ has order $2n$
\textup{(}Corollary~\ref{cor:hom-monodromy}\textup{)}, the mapping class of
$\hat h_n$ has order exactly $2n$, and by a theorem of Fenchel and Nielsen
\cite[Thm.~7.1]{Farb-Margalit-12} it is represented by a homeomorphism of order
$2n$ \textup{(}compare \cite[VI.26 and Lemma~VI.31]{Jaco-80}\textup{)}.
For $n=1$, $\hat h_1$ acts trivially on $H_1(T^2)$
\textup{(}Corollary~\ref{cor:hom-monodromy}\textup{)} and is therefore
isotopic to the identity.

\ref{i3}  By \ref{i2}, $\pi_1(M_n^0)$ has the Seifert presentation
\[
  \bigl\langle\, x,y,q_1,q_2,h \;\big|\;
     [h,x]=[h,y]=[h,q_1]=[h,q_2]=1,\;
     q_1^{\,n}=h,\; q_2^{\,n}=h^{-1},\; q_1q_2=[y,x] \,\bigr\rangle,
\]
with $h$ central (the regular fiber, $h=\lambda_A^{\,n}$) and $x,y$ the base
generators; the two exceptional fibers of order $n$ are the cores of the
solid tori filling the boundary tori of $A$ and $B$.  Eliminating
$h=q_1^{\,n}$ and $q_2=q_1^{-1}[y,x]$ gives the three-generator form
\[
  \bigl\langle\, x,y,q \;\big|\;
     [q^{\,n},x]=1,\; [q^{\,n},y]=1,\;
     \bigl(q^{-1}[x,y]^{-1}\bigr)^{n}=q^{-n} \,\bigr\rangle .
\]
In the free nilpotent group of class $2$ on $x,y,q$, where commutators are
central and bilinear, these relations become $[q,x]^n=[q,y]^n=[x,y]^n=1$.
So $H_1(M_n^0)\cong\Z^3$ and $\gr_2(\pi_1M_n^0)=\gamma_2/\gamma_3\cong(\Z/n)^3$.
Now let $m\ge0$ be such that the triple cup product of a basis of
$H^1(M_n^0;\Z)$ is $\pm m$ times a generator of $H^3(M_n^0;\Z)$.  
By Poincar\'e duality, the cup product
$\Lambda^2H^1(M_n^0;\Z)\to H^2(M_n^0;\Z)$ is $m$ times an isomorphism.  Its
dual is the map $H_2(M_n^0;\Z)\to H_2(\Z^3;\Z)=\Lambda^2H_1(M_n^0;\Z)$ induced
by the classifying map of the abelianization, and the cokernel of this map is
$\gr_2(\pi_1M_n^0)$ \cite[(8.6)]{Porter-Suciu-arx26}.  So
$\gr_2(\pi_1M_n^0)\cong(\Z/m)^3$, and $m=n$.  Since $\gr_2$ determines $n$,
the $M_n^0$ are pairwise
non-homeomorphic, and $\gr_2=0$ if and only if $n=1$; by \ref{i2},
$M_n^0\cong T^3$ exactly in that case.

\ref{i4}  The classifying map $M_n^0\to T^3$ of the abelianization is an
isomorphism on $H^1$, and pulls back the fundamental class of $T^3$, the
triple product of the dual basis, to $\pm n$ times a generator of
$H^3(M_n^0;\Z)$, by~\ref{i3}.  By Poincar\'e duality it is therefore an
isomorphism on rational cohomology, so $M_n^0$ has the minimal model of
$T^3$ and is formal.
\end{proof}

\subsection*{Acknowledgments}
An early version of this work was presented at the conference Topological
Methods and Invariants of Curves and Surfaces, held at the University of
Bayreuth, Germany, in July 2026; I thank the organizers for the opportunity to
present it.  This work was partially supported by the project ``Singularities
and Applications'' -- CF 132/31.07.2023 funded by the European Union --
\mbox{NextGenerationEU} -- through Romania's National Recovery and Resilience Plan.

\subsection*{AI use disclosure}
Parts of this work were carried out with the assistance of Claude
(Anthropic), an AI system, used in several successive versions of its
Sonnet and Opus models for exact computer checks of braid identities, 
Alexander polynomials, and the explicit polynomials, for checking citations 
against the original sources, for suggestions on the exposition, and for 
producing the code of the figures.  All mathematical arguments and 
computations have been independently verified by the author, who 
takes full responsibility for the contents of this paper.

\renewcommand{\MR}[1]
{\href{http://www.ams.org/mathscinet-getitem?mr=#1}{MR#1}}

\newcommand{\DOIhref}[2]{\href{https://doi.org/#1}{#2}}

\end{document}